\documentclass[12pt,letterpaper,leqno]{amsart}
\usepackage[T1]{fontenc}
\usepackage{lmodern,amsmath,amssymb,tikz}
\usepackage[expansion=false]{microtype}
\usepackage{amssymb,mathtools,enumitem,booktabs,tabularx,array}
\usepackage{tikz,needspace,float,capt-of}
\usepackage[colorlinks=true,linkcolor=blue,citecolor=red,urlcolor=blue]{hyperref}
\hypersetup{
  pdftitle={Complete Classification of Exponents for Mixed Local-Nonlocal Lane-Emden System},
  pdfauthor={Xifeng Su, Yuanhong Wei, Shasha Xu},
  pdfkeywords={mixed local-nonlocal operator, Lane--Emden system, critical exponents, integrable solutions, finite-energy solutions}
}
\definecolor{LEred}{HTML}{AC3146}
\definecolor{LErose}{HTML}{FBE1E2}
\definecolor{LEgreen}{HTML}{00745B}
\definecolor{LEmint}{HTML}{BFEAD9}
\definecolor{LEblue}{HTML}{205C99}
\definecolor{LEsky}{HTML}{C7E0F9}
\definecolor{LEgold}{HTML}{AD580C}
\definecolor{LEapricot}{HTML}{FFD195}
\numberwithin{equation}{section}
\newtheorem{theorem}{Theorem}[section]
\newtheorem{proposition}[theorem]{Proposition}
\newtheorem{lemma}[theorem]{Lemma}

\theoremstyle{definition}\newtheorem{definition}[theorem]{Definition}
\newtheoremstyle{boldremark}
  {.5\topsep}{.5\topsep}{\normalfont}{}{\bfseries}{.}{5pt plus 1pt minus 1pt}{}
\theoremstyle{boldremark}\newtheorem{remark}[theorem]{Remark}
\newcommand{\R}{\mathbb R}

\newcommand{\B}{\mathcal B}

\newcommand{\av}{\mathcal A_e}
\newcolumntype{Y}{>{\raggedright\arraybackslash}X}

\newcommand{\supp}{\operatorname{supp}}

\title[Complete Classification of Mixed lane-emden system]{Complete Classification of Exponents for Mixed Local-Nonlocal Lane-Emden System}

\author{Xifeng Su}
\address{School of Mathematical Sciences, Beijing Normal University,\newline
  No.~19, XinJieKouWai St., HaiDian District, Beijing 100875, P.~R. China}
\email{xfsu@bnu.edu.cn, billy3492@gmail.com}

\author{Yuanhong Wei}
\address{School of Mathematics, Jilin University,\newline
  No.~2699, Qianjin St., Changchun 130012, P.~R. China}
\email{weiyuanhong@jlu.edu.cn}

\author{Shasha Xu}
\address{School of Mathematical Sciences, Beijing Normal University,\newline
  No.~19, XinJieKouWai St., HaiDian District, Beijing 100875, P.~R. China\newline
  Department of Mathematics \& MoD,
  Friedrich-Alexander-Universit\"at\newline
  Erlangen-N\"urnberg (FAU),
  Cauerstra\ss e~11, 91058 Erlangen, Germany}
\email{ssxu@mail.bnu.edu.cn, lucky.xu@fau.de}


\begin{document}
\begin{abstract}
We study the existence and nonexistence of the Lane-Emden system driven by a mixed local-nonlocal operator
\[
 \left\{\begin{aligned}
  -\Delta u+(-\Delta)^s u&=v^p &&\quad\text{in }\R^n,\\
  -\Delta v+(-\Delta)^s v&=u^q &&\quad\text{in }\R^n,
 \end{aligned}\right.
\]
where $n\geqslant3$ and $0<s<1$ are fixed and $p,q>0$ are parameters. We investigate how the parameter pair $(p,q)$ affects the existence and nonexistence. 

We prove that the curve $\frac{1}{p+1}+\frac{1}{q+1}=\frac{n-2s}{n}$ is the sharp threshold separating the existence
and nonexistence regions of  the first quadrant of the $(p,q)$-plane. We further prove that the curve $\frac{1}{p+1}+\frac{1}{q+1}=\frac{n-2}{n}$ provides a second sharp threshold for the existence of the integrable solutions, such solutions exist if and only if $  \frac{n-2}{n} <\frac{1}{p+1}+\frac{1}{q+1} <\frac{n-2s}{n}.$ Within this range, we establish a third sharp threshold for finite energy. Namely, the system admits a positive classical solution with finite energy if and only if $ \min\{p,q\}>\frac{n+2s}{2(n-2s)}.$
\end{abstract}
\maketitle

\flushbottom
\setcounter{tocdepth}{2}
\begingroup
\color{blue}
\hypersetup{linkcolor=blue,linktoc=all}
\makeatletter
\renewcommand{\l@section}{\@tocline{1}{5pt}{0pt}{1.8em}{\bfseries}}
\renewcommand{\l@subsection}{\@tocline{2}{0pt}{1.8em}{2.4em}{}}
\renewcommand{\tocsection}[3]{\makebox[1.8em][l]{\@ifnotempty{#2}{#2.}}#3}
\renewcommand{\tocsubsection}[3]{\makebox[2.4em][l]{#2.}#3}
\makeatother
\addtolength{\baselineskip}{1.5pt}
\tableofcontents
\par\removelastskip
\endgroup
\clearpage
\makeatletter
\@secpenalty=-50\relax
\makeatother
\section{Introduction}
In this paper, we investigate the Lane-Emden system driven by the mixed local-nonlocal operator in the whole space 
\begin{equation}\label{eq:system}
\begin{cases}
-\Delta u+(-\Delta)^s u=v^p, & \text{in }\mathbb{R}^n,\\[4pt]
-\Delta v+(-\Delta)^s v=u^q, & \text{in }\mathbb{R}^n,
\end{cases}
\end{equation}
where $n\geqslant 3$, $0<s<1$ and $p,q>0$.  Here, the fractional Laplacian is defined as
\[
(-\Delta)^s u(x)
=c_{n,s}\,\mathrm{P.V.}\int_{\mathbb R^n}
\frac{u(x)-u(y)}{|x-y|^{n+2s}}\,dy,
\]
where $\mathrm{P.V.}$ denotes the Cauchy principal value and $c_{n,s}=\frac{4^s s\,\Gamma\left(\frac n2+s\right)}{\pi^{n/2}\Gamma(1-s)}$ is the normalization constant. 

Note that if one neglects the nonlocal terms $(-\Delta)^s u$ and $(-\Delta)^s v$, one can obtain the classical Lane-Emden system 
\begin{equation}
\begin{cases}
-\Delta u = v^{p}, & \text{in } \mathbb{R}^{n}, \\[4pt]
-\Delta v = u^{q}, & \text{in } \mathbb{R}^{n}.
\end{cases}
\label{eq:LE}
\end{equation}
 Serrin and Zou~\cite{SZ98} established the existence of positive
radial solutions of \eqref{eq:LE} for $\frac{1}{p+1}+\frac{1}{q+1}\leqslant\frac{n-2}{n}$. Mitidieri~\cite{Mit93} established the nonexistence of positive radial solutions for $p,q>1$ satisfying  $\frac{1}{p+1}+\frac{1}{q+1}>\frac{n-2}{n}.$ De~Figueiredo and Felmer~\cite{dFF94} proposed the Lane-Emden conjecture, that is,  system \eqref{eq:LE}
admits no positive classical solution $(u,v)\in C^2(\R^n)\times C^2(\R^n)$ in the region 
\begin{equation}
\left\{(p,q)\in \R_+^2\,:  \, \frac{1}{p+1}+\frac{1}{q+1}>\frac{n-2}{n}\right\}.
\end{equation}
  The conjecture was proved for $n=3$ by Pol\'a\v{c}ik,
Quittner and Souplet~\cite{PQS07} and for $n=4$
by Souplet~\cite{Souplet}.
For $n\geqslant5$ and $p,q\geqslant1$, Li, Li and Wei~\cite{LLW25}
proved nonexistence for
$\frac{1}{p+1}+\frac{1}{q+1}\geqslant\frac{n-2}{n}+\frac{4}{n^2}$.
Recently, the  Lane-Emden conjecture was solved by OpenAI, also by  Mitidieri~\cite{Mit26} with an alternative proof.

When the local terms $-\Delta u$ and $-\Delta v$ are omitted in \eqref{eq:system}, one can obtain the  fractional Lane-Emden system
\begin{equation}\label{frac}
\begin{cases}
(-\Delta)^s u=v^p &\text{in }\R^n,\\
(-\Delta)^s v=u^q &\text{in }\R^n.
\end{cases}
\end{equation}
A classical solution $(u,v)$ of \eqref{frac} is a pair $(u,v)$ satisfying  $ u,v\in C_{loc}^{1,1}(\R^n)\cap \mathcal L_{s}(\R^n)$, where $$\mathcal L_s(\R^n):=\left\{u\in L_{loc}^1(\R^n):\int_{\R^n}\frac{|u(x)|}{1+|x|^{n+2s}}dx<\infty\right\}. $$
Cheng, Gui and Hu~\cite{CGH19} study the existence of bounded positive radial classical solutions for $p,q>1$ and $\frac{1}{p+1}+\frac{1}{q+1}<\frac{n-2s}{n}$. Li, Lu and Zhang~\cite{LLZ} considered that for $\frac12\leqslant s<1$,
a positive classical solution exists if and only if $\frac{1}{p+1}+\frac{1}{q+1}\leqslant\frac{n-2s}{n}$. For $0<s<\frac12$, they established existence when $1-2s<\frac{1}{p+1}+\frac{1}{q+1}\leqslant\frac{n-2s}{n}$.
Quaas and Xia~\cite{QX16} obtained the nonexistence of positive classical solutions for $pq>1$ and
$\frac{n-2s}{2}\leqslant\frac{2s(p+1)}{pq-1}<n-2s,\,\frac{n-2s}{2}\leqslant\frac{2s(q+1)}{pq-1}<n-2s,\,
(p,q)\neq\left(\frac{n+2s}{n-2s},\frac{n+2s}{n-2s}\right).$
Recently, Mei and Wei~\cite{MW} proved a Liouville theorem for the nonexistence of positive classical solutions for $n\geqslant2$ and
$p,q>0$ satisfying $\frac{1}{p+1}+\frac{1}{q+1}>\frac{n-2s}{n}$.

Now we come back to the mixed Lane-Emden system \eqref{eq:system}. We call $(u,v)$ a \emph{positive classical solution} of \eqref{eq:system} if $u,v\in C^2(\R^n)\cap\mathcal L_s$ are positive and satisfy \eqref{eq:system} pointwise in $\R^n$.  The mixed local and nonlocal operators make it complicated. For the single equation \begin{equation}\label{eq:scalar}
 -\Delta u+(-\Delta)^s u=u^p\qquad\text{in }\R^n.
\end{equation} the authors of this paper establish the  threshold result on the existence and nonexistence in~\cite{SWWX}. 
The aim of this paper is to explore how the parameter pair $(p,q)$ affects the existence and nonexistence.  We are concerned with a complete classification of the $(p,q)$-plane. 
\begin{theorem}\label{thm:strict-nonexistence}
If $\frac{1}{p+1}+\frac{1}{q+1}>\frac{n-2s}{n}$,
then \eqref{eq:system} has no positive classical solution.
\end{theorem}

It is naturally  to ask what would happen on the boundary curve of the nonexistence region. In fact, we show

\begin{theorem}\label{thm:critical-nonexistence}
If $\frac{1}{p+1}+\frac{1}{q+1}=\frac{n-2s}{n}$,
then \eqref{eq:system} has no positive classical solution.
\end{theorem}

We thus obtained the nonexistence region of $(p,q)$-plane and the next theorem provides the existence region. 
\begin{theorem}\label{thm:system-existence}
If $\frac{1}{p+1}+\frac{1}{q+1}<\frac{n-2s}{n}$, then \eqref{eq:system} admits a positive
classical solution. Moreover, both components are bounded, radial and nonincreasing in $|x|$.
\end{theorem}
Combining Theorems~\ref{thm:strict-nonexistence}-\ref{thm:system-existence}, we establish the complete classification for  the first quadrant of the \((p,q)\)-plane according to  the existence/nonexistence of positive classical solutions.
Obviously, the curve $$\Gamma_E: \frac{1}{p+1}+\frac{1}{q+1}=\frac{n-2s}{n}$$ is the sharp threshold.

\begingroup
\setlength{\abovedisplayskip}{5pt plus 1pt minus 1pt}
\setlength{\belowdisplayskip}{5pt plus 1pt minus 1pt}
\setlength{\abovedisplayshortskip}{2pt plus 1pt}
\setlength{\belowdisplayshortskip}{4pt plus 1pt minus 1pt}

Furthermore, we will study more delicate classification in the existence region obtained in Theorem \ref{thm:system-existence}. Namely, we seek to characterize the existence regions for classical solutions with different properties: integrable solution and finite energy solution.
  
A classical solution pair $(u,v)$ of \eqref{eq:system} is an \emph{integrable solution} if
\[
 u\in L^{q+1}(\R^n) \,\text{and}\, v\in L^{p+1}(\R^n).
\]
The following theorem gives the sharp range of $(p,q)$ for which such solutions exist.

\begin{theorem}\label{thm:system-integrability}
The mixed Lane-Emden system \eqref{eq:system} admits a positive integrable solution if and only if $\frac{n-2}{n}<\frac{1}{p+1}+\frac{1}{q+1}<\frac{n-2s}{n}$.
\end{theorem}
We remark that the curve $$\Gamma_I:\frac{1}{p+1}+\frac{1}{q+1}=\frac{n-2}{n}$$ is the sharp threshold for the existence/nonexistence of integrable solutions.

Let $\mathcal D=\dot H^1(\R^n)\cap\dot H^s(\R^n)$ be the completion
of $C_c^\infty(\R^n)$ with the norm
\[
 \|u\|_{\mathcal D}^2
 :=\|\nabla u\|_{L^2(\R^n)}^2
 +\|(-\Delta)^{s/2}u\|_{L^2(\R^n)}^2.
\]
A classical solution pair $(u,v)$ of \eqref{eq:system} is said to
have \emph{finite energy} if $u,v\in\mathcal D$.
The following theorem precisely characterizes the exponent pairs $(p,q)$ for which such solutions exist.
\begin{theorem}\label{thm:system-energy}
Let $(u,v)$ be a positive integrable solution of
\eqref{eq:system}. Then $(u,v)$ has finite energy
if and only if
$
 \min\{p,q\}>\frac{n+2s}{2(n-2s)}.
$
\end{theorem}
We note that the curve 
$$\Gamma_F:\min\{p,q\}=\frac{n+2s}{2(n-2s)}$$
is the sharp threshold for the existence/nonexistence of integrable solutions with finite energy solutions.

To sum up, due to Theorems~\ref{thm:strict-nonexistence}-\ref{thm:system-energy},
we obtain a complete classification of the parameter pairs $(p,q)$
for the existence of positive classical solutions, integrable
solutions and finite energy solutions, which characterize by the above three curve $\Gamma_E, \Gamma_I,\Gamma_F.$
To illustrate the relationship among these three existence regions,
we introduce the coordinates
\[
 x=\frac{1}{p+1},\qquad y=\frac{1}{q+1}.
\]
then the classical and fractional threshold curves become the lines $x+y=\frac{n-2}{n}$ and
$x+y=\frac{n-2s}{n}$, respectively.
Figure~\ref{fig:system-regions-example} illustrates these regions
for $n=3$ and $s=\frac12$.

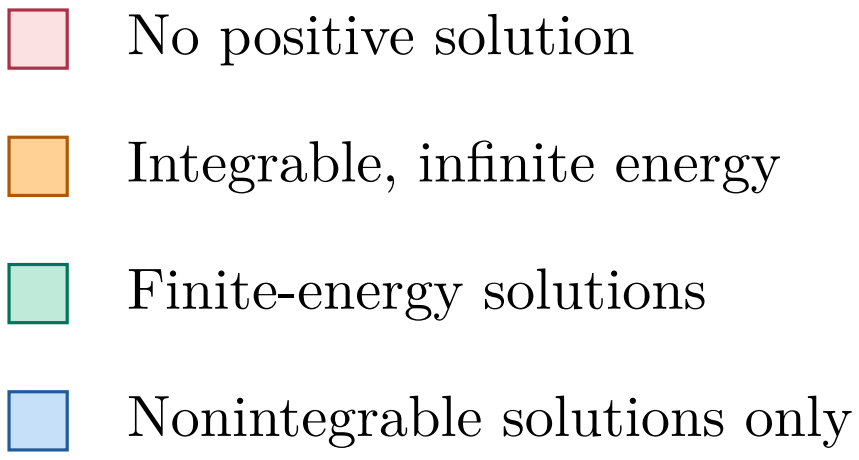
\enlargethispage{\baselineskip}
\begin{figure}[H]
\centering

\begin{minipage}[c]{.54\linewidth}
\centering
\resizebox{\linewidth}{!}{%
\begin{tikzpicture}[x=8cm,y=8cm,>=latex,font=\small]

\fill[LErose]
  (0,0) rectangle (1,1);

\fill[LEmint]
  (0,0)--(2/3,0)--(0,2/3)--cycle;

\fill[LEsky]
  (0,0)--(1/3,0)--(0,1/3)--cycle;

\fill[LEapricot]
  (1/2,0)--(2/3,0)--(1/2,1/6)--cycle;

\fill[LEapricot]
  (0,1/2)--(0,2/3)--(1/6,1/2)--cycle;

\draw[gray,dashed,thin]
  (0,1)--(1,1)--(1,0);

\draw[LEgold,thick]
  (0,1/2)--(1/6,1/2)
  node[midway,below=2pt] {$\Gamma_F$};

\draw[LEgold,thick]
  (1/2,0)--(1/2,1/6)
  node[midway,left=2pt] {$\Gamma_F$};

\draw[LEblue,thick,dashed]
  (0,1/3)--(1/3,0)
  node[midway,sloped,above=2pt,font=\footnotesize]
  {$\Gamma_I\colon x+y=\frac13$};

\draw[LEred,very thick]
  (0,2/3)--(2/3,0)
  node[midway,sloped,above=2pt,font=\footnotesize]
  {$\Gamma_E\colon x+y=\frac23$};

\node[font=\small]
  at (.54,.835) {Nonexistence};

\node[rotate=-45]
  at (.26,.26) {Finite energy};

\node[rotate=-45,font=\footnotesize]
  at (.125,.125) {Nonintegrable};

\node[draw=LEgold,fill=white,
      rounded corners=2pt,
      align=center,font=\scriptsize,
      inner xsep=5pt,inner ysep=3pt]
  (orange) at (.665,.665)
  {Integrable\\Infinite energy};

\draw[LEgold,thin,->]
  (orange.west)--(.165,.665)--(.055,.555);

\draw[LEgold,thin,->]
  (orange.south)--(.665,.165)--(.555,.055);

\draw[->,semithick]
  (0,0)--(1.075,0) node[right] {$x$};

\draw[->,semithick]
  (0,0)--(0,1.075) node[above] {$y$};

\foreach \t/\lab in {
  0.33333/{\frac13},
  0.5/{\frac12},
  0.66667/{\frac23},
  1/1}{
  \draw (\t,0)--(\t,-.012)
    node[below] {$\lab$};
  \draw (0,\t)--(-.012,\t)
    node[left] {$\lab$};
}

\filldraw[fill=white,draw=black,line width=.8pt]
  (0,0) circle (2.5pt)
  (1,1) circle (2.5pt);

\end{tikzpicture}%
}
\end{minipage}\hfill
\begin{minipage}[c]{.435\linewidth}
\centering

\setlength{\captionindent}{0pt}
\setlength{\abovecaptionskip}{0pt}

\caption{$n=3,\ s=\frac12$}
\label{fig:system-regions-example}

\medskip

\newcommand{\LEbox}[2]{%
  \tikz[baseline=.24em]
  \draw[fill=#1,draw=#2,line width=.6pt]
  (0,0) rectangle (1em,1em);}

\small
\begin{tabular}{@{}c@{\quad}l@{}}
  \LEbox{LErose}{LEred}
    & No positive solution \\[1em]
  \LEbox{LEapricot}{LEgold}
    & Integrable, infinite energy \\[1em]
  \LEbox{LEmint}{LEgreen}
    & Finite-energy solutions \\[1em]
  \LEbox{LEsky}{LEblue}
    & Nonintegrable solutions only
\end{tabular}

\end{minipage}
\end{figure}
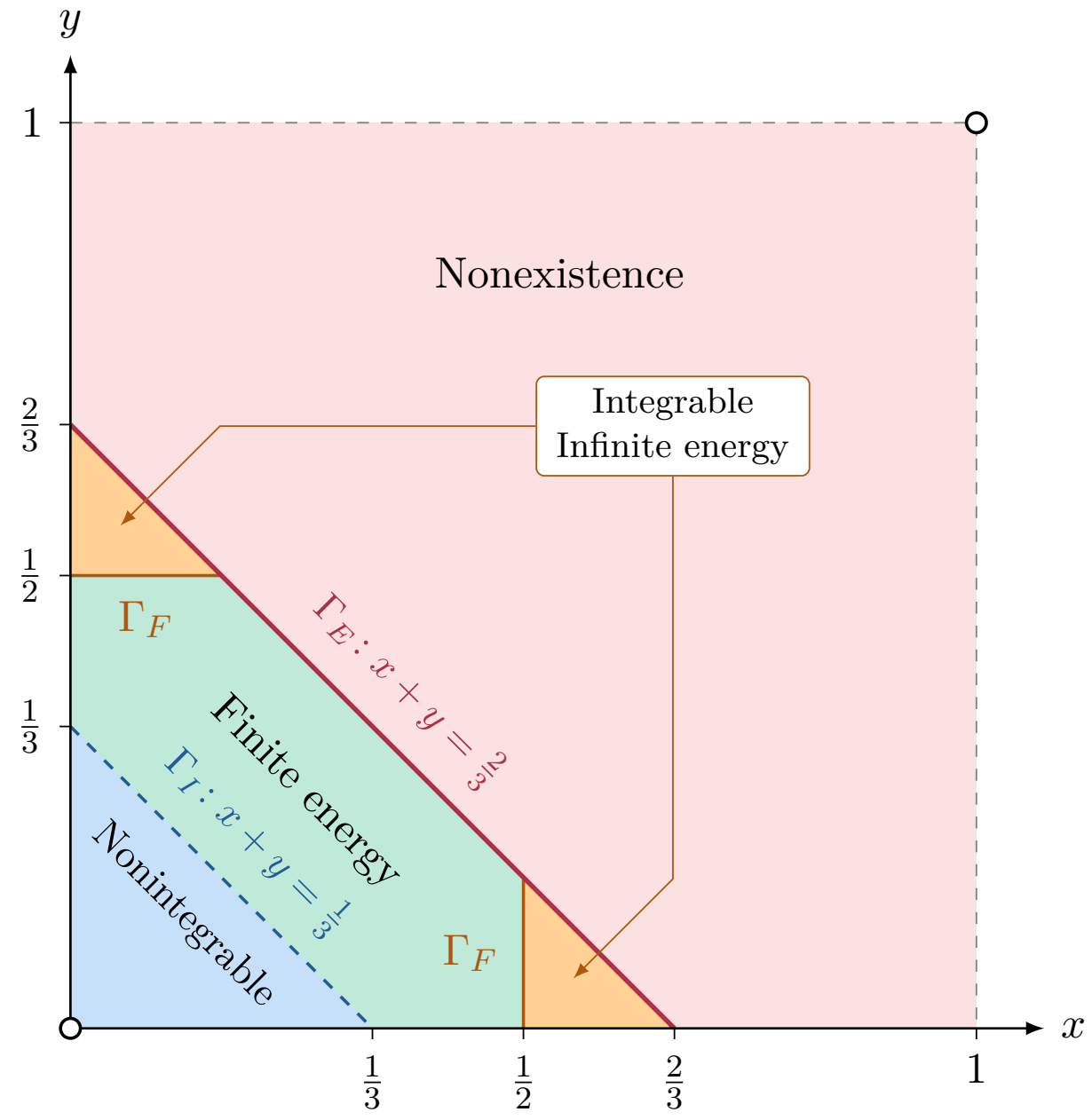

\phantomsection
When $p=q$, our results for \eqref{eq:system} cover the complete classification of exponents established by the authors in~\cite{SWWX} for the scalar equation \eqref{eq:scalar}.

\begin{theorem}\label{thm:map}
Let $p=q>0$. A pair $(u,v)$ is a positive classical
solution of \eqref{eq:system} if and only if $u=v$
and $u$ is a positive classical solution of \eqref{eq:scalar}.
\end{theorem}

\begin{remark}
For the scalar equation \eqref{eq:scalar}, finite energy
is equivalent to $L^{p+1}$ integrability. For system \eqref{eq:system}, integrability alone does not guarantee finite energy. By Theorem~\ref{thm:system-energy}, the additional condition
$
 \min\{p,q\}>\frac{n+2s}{2(n-2s)}
$
is necessary and sufficient.
\end{remark}

To illustrate the results of Theorems~\ref{thm:strict-nonexistence}-\ref{thm:map}, we set
\[
 x=\frac{1}{p+1},\qquad y=\frac{1}{q+1},\qquad
 T=\frac{2(n-2s)}{3n-2s}.
\]
Figure~\ref{fig:system-regions} illustrates the case $\frac{n-2}{n}<T$ in the $(x,y)$-plane.

\begin{figure}[H]
\centering

\begin{minipage}[c]{.57066\linewidth}
\centering
\resizebox{\linewidth}{!}{%
\begin{tikzpicture}[x=8cm,y=8cm,>=latex,font=\small]

\fill[LErose]
  (0,0) rectangle (1,1);

\fill[LEmint]
  (0,0)--(2/3,0)--(0,2/3)--cycle;

\fill[LEsky]
  (0,0)--(1/3,0)--(0,1/3)--cycle;

\fill[LEapricot]
  (1/2,0)--(2/3,0)--(1/2,1/6)--cycle;

\fill[LEapricot]
  (0,1/2)--(0,2/3)--(1/6,1/2)--cycle;

\draw[gray,dashed,thin]
  (0,1)--(1,1)--(1,0);

\draw[LEgold,thick]
  (0,1/2)--(1/6,1/2)
  node[midway,below=2pt] {$\Gamma_F$};

\draw[LEgold,thick]
  (1/2,0)--(1/2,1/6)
  node[midway,left=2pt] {$\Gamma_F$};

\draw[LEblue,thick,dashed]
  (0,1/3)--(1/3,0)
  node[pos=.265,below left=-1pt]
  {$\Gamma_I$};

\draw[LEred,very thick]
  (0,2/3)--(2/3,0)
  node[pos=.76,above right=1pt]
  {$\Gamma_E$};

\node[font=\footnotesize]
  at (.691,.457) {Nonexistence};

\node[font=\scriptsize,align=center]
  at (.145,.355) {Finite\\energy};

\node at (1/6,.035)
  {\resizebox{1.6cm}{!}{Nonintegrable}};

\node[draw=LEgold,fill=white,
      rounded corners=2pt,
      align=center,font=\scriptsize,
      inner xsep=5pt,inner ysep=3pt]
  (orange) at (.345,.840)
  {Integrable\\Infinite energy};

\draw[LEgold,thin,->]
  (orange.west)--(.055,.840)--(.055,.553);

\draw[LEgold,thin,->]
  (orange.east)--(.935,.445)
  --(.935,.055)--(.553,.055);

\coordinate (A) at (1/6,1/6);
\coordinate (B) at (1/3,1/3);

\draw[white,line width=3pt]
  (0,0)--(1,1);

\draw[LEblue,line width=1.6pt]
  (0,0)--(A);

\draw[LEgreen,line width=1.6pt]
  (A)--(B);

\draw[LEred,line width=1.6pt]
  (B)--(1,1)
  node[pos=.74,sloped,above=3pt,black]
  {$p=q$};

\filldraw[fill=LEblue,draw=white,line width=.85pt]
  (A) circle (3.2pt)
  node[right=6pt,yshift=-1pt,
       text=LEblue,font=\scriptsize]
  {$p=\frac{n+2}{n-2}$};

\filldraw[fill=LEred,draw=white,line width=.85pt]
  (B) circle (3.2pt)
  node[right=4pt,yshift=4pt,
       text=LEred,font=\scriptsize]
  {$p=\frac{n+2s}{n-2s}$};

\draw[->,semithick]
  (0,0)--(1.075,0) node[right] {$x$};

\draw[->,semithick]
  (0,0)--(0,1.075) node[above] {$y$};

\foreach \t/\lab in {
  0.33333/{\frac{n-2}{n}},
  0.5/T,
  0.66667/{\frac{n-2s}{n}},
  1/1}{
  \draw (\t,0)--(\t,-.012)
    node[below] {$\lab$};
  \draw (0,\t)--(-.012,\t)
    node[left] {$\lab$};
}

\filldraw[fill=white,draw=black,line width=.8pt]
  (0,0) circle (2.5pt)
  (1,1) circle (2.5pt);

\end{tikzpicture}%
}
\end{minipage}\hfill
\begin{minipage}[c]{.425\linewidth}
\centering

\setlength{\captionindent}{0pt}
\setlength{\abovecaptionskip}{0pt}

\caption{$\frac{n-2}{n}<T$}
\label{fig:system-regions}

\medskip

\newcommand{\LEbox}[2]{%
  \tikz[baseline=.24em]
  \draw[fill=#1,draw=#2,line width=.6pt]
  (0,0) rectangle (1em,1em);}

\small
\begin{tabular}{@{}c@{\quad}l@{}}
  \LEbox{LErose}{LEred}
    & No positive solution \\[1em]
  \LEbox{LEapricot}{LEgold}
    & Integrable, infinite energy \\[1em]
  \LEbox{LEmint}{LEgreen}
    & Finite-energy solutions \\[1em]
  \LEbox{LEsky}{LEblue}
    & Nonintegrable solutions only
\end{tabular}

\end{minipage}
\end{figure}
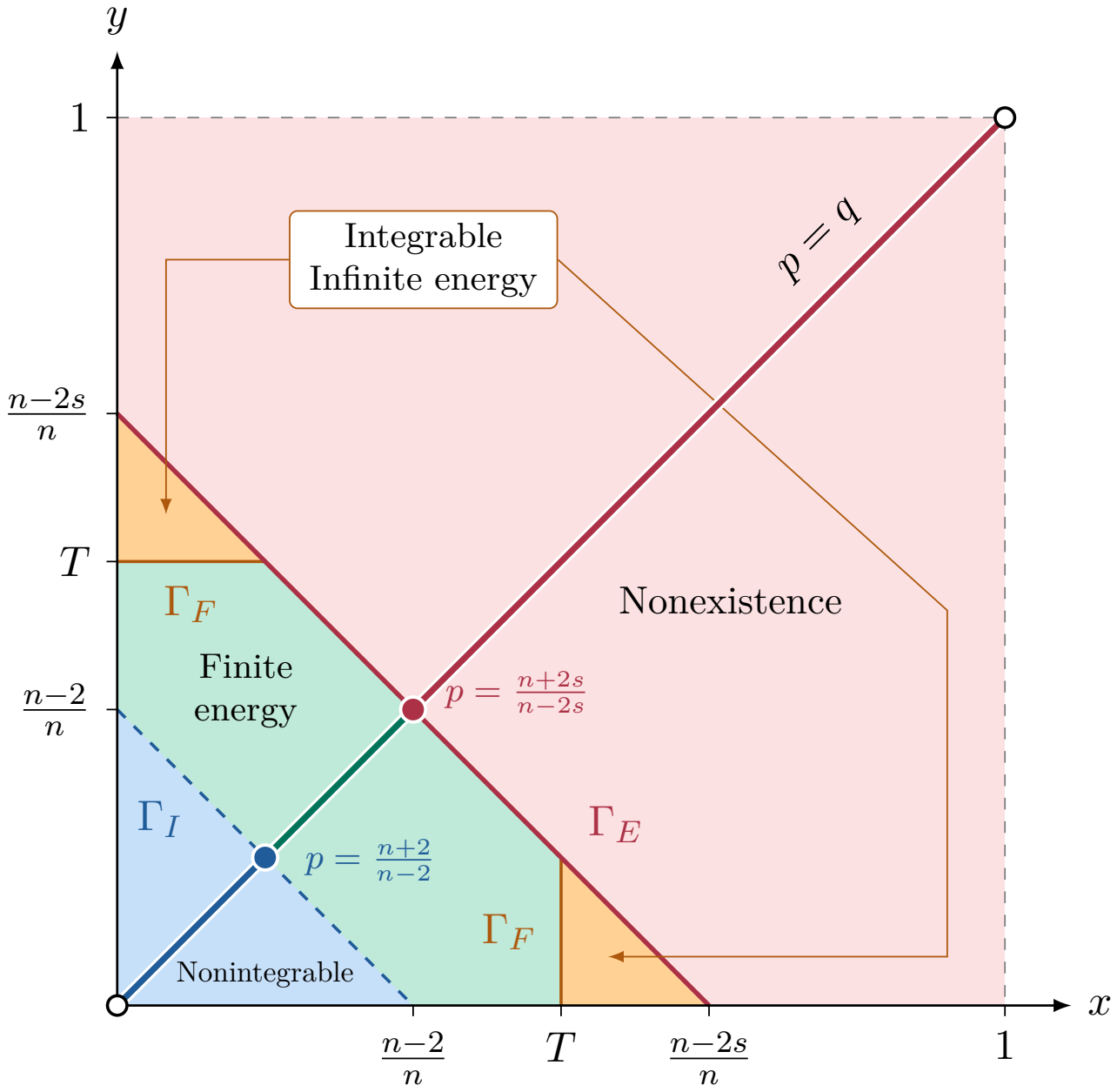

By Theorem~\ref{thm:map}, system \eqref{eq:system} reduces to the scalar
equation \eqref{eq:scalar} on the diagonal $p=q$.
This diagonal does not intersect the orange region, where integrable
solutions exist but none has finite energy.

We now briefly describe the main ideas of the proofs. When $(x,y)$ lies above $\Gamma_E$, nonexistence follows from the localized Pohozaev estimate (see Lemma~\ref{lem:localized-pohozaev}).  The above estimate no longer provides a uniform bound for $\int_{B_R}(u^{q+1}+v^{p+1})\,dx$ as $R\to+\infty$ when $(x,y)$ lies on $\Gamma_E$. To overcome this difficulty, we make use of a nonnegative term involving the midpoints of the superlevel intervals. Then, by combining a suitable rescaling argument (see Lemma~\ref{prop:exterior}) with a covering argument and iteration, we obtain the radial symmetry of $(u,v)$ (see Lemma~\ref{lem:sublinear-symmetry}). This gives a contradiction to Lemma~\ref{prop:radial-coupled}. Finally, when $(x,y)$ lies below $\Gamma_E$, we establish the existence of solutions by variational methods and Leray--Schauder degree theory.

The rest of the paper is organized as follows. In Section~\ref{sec:kernel}, we derive an integral representation of positive classical solutions and establish some preliminary results. 
Section~\ref{sec:main-proofs} is devoted to the proofs of Theorems~\ref{thm:strict-nonexistence} and~\ref{thm:critical-nonexistence}. In Section~\ref{sec:existence-integrability}, we prove Theorem~\ref{thm:system-existence}.
Finally, in Section~\ref{sec:existence-criteria}, we establish  the existence of integrable solutions and  finite energy solutions (Theorems~\ref{thm:system-integrability} and~\ref{thm:system-energy}) and also establish the equivalence between the system and the scalar equation for $p=q$ (Theorem~\ref{thm:map}).

\section{Preliminaries}\label{sec:kernel}
Lemmas~\ref{lem:system-representation} and~\ref{lem:ball-estimates} give an integral representation of \eqref{eq:system} and estimates on balls. We then prove that the supremum in \eqref{eq:maximum} is attained and establish two boundary inequalities for Theorem~\ref{thm:critical-nonexistence}.

\subsection{Integral Representation and Estimates on Balls}
We first recall the definition of a distributional solution.

\begin{definition}
A pair of nonnegative functions $(u,v)$ is called a
\emph{distributional solution} of \eqref{eq:system} if
$u,v\in\mathcal L_s(\mathbb R^n)$,
$v^p,u^q\in L^1_{\mathrm{loc}}(\mathbb R^n)$ and
\begin{equation}
 \int_{\mathbb R^n}u\,\mathcal L\phi\,dx =\int_{\mathbb R^n}v^p\phi\,dx,\quad \int_{\mathbb R^n}v\,\mathcal L\phi\,dx =\int_{\mathbb R^n}u^q\phi\,dx
\end{equation}
for any $\phi\in C_c^\infty(\mathbb R^n)$.
\end{definition}

Denote by $G$ the fundamental solution of $\mathcal L=-\Delta+(-\Delta)^s$, i.e., $\widehat G(\xi)=\frac{1}{|\xi|^2+|\xi|^{2s}}$.

\begin{lemma}\label{lem:heat-representations}
Let $n\geqslant3$ and $0<s<1$. Then $G$ is positive, radial and smooth in $\mathbb R^n\setminus\{0\}$, with $G'(r)<0$ for $r>0$. Moreover, $G(x)\asymp\min\{|x|^{2-n},|x|^{2s-n}\}$ and, for every integer $j\geqslant1$,
\begin{equation}\label{estimate}
 |D^jG(x)|\leqslant C_j|x|^{-j}G(x),
 \quad x\in\mathbb R^n\setminus\{0\}.
\end{equation}
\end{lemma}

\begin{proof}
By \cite[Theorem~2.6]{SuXu} and \cite[Proposition~2.1]{GLX}, $G$ is positive, radial and nonincreasing, with the stated two-sided bound. For \eqref{estimate} with $j=1,2$, see \cite[Lemma~2.2]{SWWX}. In general, $m=\widehat G$ satisfies $|\partial_\xi^\alpha m(\xi)|\leqslant C_\alpha|\xi|^{-|\alpha|}m(\xi)$ for $\xi\ne0$. Taking $\chi\in C_c^\infty(B_2)$ equal to one on $B_1$ and applying \cite[Lemma~C.1]{LWX} to $\chi m$ and $(1-\chi)m$ gives smoothness off the origin and $|D^jG(x)|\leqslant C_j|x|^{-j}\min\{|x|^{2-n},|x|^{2s-n}\}$.
Since $1-|\xi|^2m(\xi)=\frac1{1+|\xi|^{2-2s}}$, \cite[Lemma~C.1(i)]{FLS} yields $\Delta G(r)>0$ for $r>0$. Hence
\[
 r^{n-1}G'(r)=R^{n-1}G'(R)-\int_r^R t^{n-1}\Delta G(t)\,dt<0,\quad 0<r<R.\qedhere
\]
\end{proof}

We now derive the integral representation of solutions.

\begin{lemma}\label{lem:system-representation}
Let $p,q>0$ and let $(u,v)$ be a positive classical solution
of \eqref{eq:system}. Then
\[
 u(x)=\int_{\mathbb R^n}G(x-y)v^p(y)\,dy,\quad
 v(x)=\int_{\mathbb R^n}G(x-y)u^q(y)\,dy
\]
for all $x\in\mathbb R^n$.
\end{lemma}

\begin{proof}
By \cite[Lemma~2.3]{SWWX}, $0\leqslant U:=G*v^p\leqslant u$ and $0\leqslant V:=G*u^q\leqslant v$.
For $\phi\in C_c^\infty(\R^n)$, $U|\mathcal L\phi|\leqslant C_\phi\frac{u}{1+|x|^{n+2s}}\in L^1(\R^n)$. The Fubini theorem and $\mathcal LG=\delta_0$ (see \cite[Proposition~2.1]{GLX}) yield
\[
 \begin{aligned}
 \int_{\mathbb R^n}U\mathcal L\phi\,dx
 &=\int_{\mathbb R^n}v^p(G*\mathcal L\phi)\,dx=\int_{\mathbb R^n}v^p\phi\,dx
 =\int_{\mathbb R^n}u\mathcal L\phi\,dx.
 \end{aligned}
\]
Thus $h=u-U\geqslant0$ belongs to $\mathcal L_s(\R^n)$ and $\mathcal Lh=0$ in $\mathcal D'(\R^n)$. By \cite[Corollary~1.3]{FW}, $h$ is affine a.e. Since $h\geqslant0$, we have $h=c$ a.e. for some $c\geqslant0$. Thus $u\geqslant c$ a.e. and Lemma~\ref{lem:heat-representations} gives
\[
 v(0)\geqslant V(0)\geqslant c^q\int_{B_R}G(y)\,dy\geqslant Cc^q R^{2s},\quad R\geqslant2.
\]
Letting $R\to\infty$ gives $c=0$. For fixed $R>0$ and $T>2R+2$, $U_T=G*(v^p\mathbf1_{B_T})$ is continuous and, by Lemma~\ref{lem:heat-representations},
\[
 \sup_{x\in B_R}|U(x)-U_T(x)|
 \leqslant C\int_{|y|>T}G(y)v^p(y)\,dy
 \to0\quad\text{as }T\to\infty,
\]
since $\int_{\mathbb R^n}G(y)v^p(y)\,dy=U(0)\leqslant u(0)<\infty$.
Thus $U$ is continuous and $u=U$ everywhere. Likewise, $v=V$.
\end{proof}

In the next lemma we use $\alpha_s,\beta_s$ only when $pq>1$. For convenience, let $d=n-2s,$
\begin{equation}\label{eq:alpha-beta}
 \alpha_s=\frac{2s(p+1)}{pq-1},\quad
 \beta_s=\frac{2s(q+1)}{pq-1}.
\end{equation}

\begin{lemma}\label{lem:ball-estimates}
Let $p,q>0$ and let $(u,v)$ be a positive classical solution
of \eqref{eq:system}. 
Then, for any $R\geqslant1$, we have
\[
\begin{aligned}
 cR^{n-qd}\left(\int_{B_R}v^p\,dx\right)^q
 &\leqslant\int_{B_R}u^q\,dx
 \leqslant Cv(0)R^d,\\
 cR^{n-pd}\left(\int_{B_R}u^q\,dx\right)^p
 &\leqslant\int_{B_R}v^p\,dx
 \leqslant Cu(0)R^d.
\end{aligned}
\]
If $pq>1$, then also
\[
 \int_{B_R}u^q\,dx\leqslant CR^{d-\beta_s},\quad \int_{B_R}v^p\,dx\leqslant CR^{d-\alpha_s},
\]
where $c,C>0$ depend only on $n,s,p,q$.
\end{lemma}

\begin{proof}
Put $A(R)=\int_{B_R}v^p\,dx$, $B(R)=\int_{B_R}u^q\,dx$. Lemma~\ref{lem:system-representation} gives
\begin{equation}\label{eq:system-lower}
 u(x)\geqslant\int_{B_R}G(x-y)v^p(y)\,dy,\quad
 v(x)\geqslant\int_{B_R}G(x-y)u^q(y)\,dy.
\end{equation}
By Lemma~\ref{lem:heat-representations},
\begin{equation}\label{eq:ball-kernel-lower}
 G(z)\geqslant cR^{-d},\quad 0<|z|\leqslant2R,
\end{equation}
for $R\geqslant1$. Thus \eqref{eq:system-lower} and \eqref{eq:ball-kernel-lower} give $u\geqslant cR^{-d}A(R)$ and $v\geqslant cR^{-d}B(R)$ in $B_R$. Taking powers and integrating, we find
\begin{equation}\label{bounde}
 B(R)\geqslant cR^{n-qd}A(R)^q,\quad
 A(R)\geqslant cR^{n-pd}B(R)^p.
\end{equation}
Taking $x=0$ in the pointwise bounds gives
\begin{equation}\label{eq:A-coarse}
 B(R)\leqslant Cv(0)R^d,\quad
 A(R)\leqslant Cu(0)R^d.
\end{equation}

Suppose now that $pq>1$.
By \eqref{bounde}, we obtain
\begin{equation}\label{eq:A-relation}
 A(R)\geqslant cR^{n-pd}
 \left(R^{n-qd}A(R)^q\right)^p
 =cR^{n(p+1)-pd(q+1)}A(R)^{pq}.
\end{equation}
By \eqref{eq:alpha-beta},
\begin{equation}\label{eq:exponent-relations}
 p\beta_s=\alpha_s+2s,\quad q\alpha_s=\beta_s+2s.
\end{equation}
Dividing \eqref{eq:A-relation} by $A(R)>0$ yields $A(R)^{pq-1}\leqslant CR^{(pq-1)(d-\alpha_s)}$, as desired. The bound for $B(R)$ follows by symmetry.
\end{proof}

\subsection{Regularity and Compactness Estimates}
\label{sec:dirichlet-inverse}

For the proof of Theorem~\ref{thm:system-existence}, we recall some properties of the Dirichlet problem.
Fix $R\in\mathbb N$. For $w,\phi\in H_0^1(B_R)$, define
\[
 \mathcal E(w,\phi)
 =\int_{\mathbb R^n}\nabla w\cdot\nabla\phi\,dx
 +\frac{c_{n,s}}{2}
 \iint_{\mathbb R^n\times\mathbb R^n}
 \frac{(w(x)-w(y))(\phi(x)-\phi(y))}
 {|x-y|^{n+2s}}\,dx\,dy.
\]
For $g\in C(\overline B_R)$, denote by $T_Rg$ the weak solution of $\mathcal Lw=g$ in $B_R$ with $w=0$ outside $B_R$. By the Lax--Milgram theorem, $T_Rg\in H^1_0(B_R)$ is uniquely determined by $\mathcal E(T_Rg,\phi)=\int_{B_R}g\phi\,dx$ for every $\phi\in H^1_0(B_R)$. By \cite[Theorem~1.3]{SVWZ} and \cite[Section~4, p.~33]{SWWX},
\[
 \|T_Rg\|_{C^{1,\gamma}(\overline B_R)}\leqslant C_{R,\gamma}\|g\|_\infty,\quad 0<\gamma<\min\{1,2-2s\}.
\]
Let $X_R=\{w\in C(\overline B_R):w|_{\partial B_R}=0\}$, $\|w\|_{X_R}=\max_{\overline B_R}|w|$.
By the Arzel\`a--Ascoli theorem, $T_R:C(\overline B_R)\to X_R$ is compact.

By \cite[Theorem~1.1]{CKSV}, the Green function $G_{B_R}$ of $\mathcal L$ is positive off the diagonal. Hence
\[
 \text{if }g\geqslant0\text{ and }g\not\equiv0,\quad\text{then } T_Rg(x)=\int_{B_R}G_{B_R}(x,y)g(y)\,dy>0,\quad x\in B_R.
\]

By \cite[Theorem~B.1(a),(f)]{SVWZ}, the first Dirichlet eigenvalue of $\mathcal L$ in $B_R$ is
\[
 \lambda_1(R)=\min_{0\ne w\in H_0^1(B_R)}
 \frac{\mathcal E(w,w)}{\|w\|_{L^2(B_R)}^2}>0.
\]
For a positive eigenfunction $\phi_R\in H^1_0(B_R)$ with $\|\phi_R\|_2=1$, we have $\mathcal E(\phi_R,\phi)=\lambda_1(R)\int_{B_R}\phi_R\phi\,dx$ for all $\phi\in H_0^1(B_R)$.

We next consider the variational problem for \eqref{eq:system}. For $p,q>0$ with $\frac{n-2}{n}<\frac1{p+1}+\frac1{q+1}<\frac{n-2s}{n}$, set
\begin{equation}
 a=\frac{q+1}{q},\quad b=\frac{p+1}{p},\quad
 m=\frac{(p+1)(q+1)}{p+q+2}.
\end{equation}
Since $\frac{n}{n-2s}<m<\frac{n}{n-2}$, Lemma~\ref{lem:heat-representations} gives $G\in L^m(\R^n)$. Moreover,
\begin{equation}
 a'=q+1,\quad b'=p+1,\quad
 \frac1a+\frac1b+\frac1m=2,
\end{equation}
where $a'$ and $b'$ are the conjugate exponents of $a$
and $b$, respectively.

For $f\in L^a(\mathbb R^n)$ and $g\in L^b(\mathbb R^n)$, put $\mathcal B(f,g)=\int_{\mathbb R^n}f(x)(G*g)(x)\,dx$.
By the H\"older and Young inequalities, we have
\begin{equation}\label{eq:bilinear-bound}
 |\mathcal B(f,g)|
 \leqslant\|f\|_a\|G*g\|_{a'}
 \leqslant\|G\|_m\|f\|_a\|g\|_b.
\end{equation}
We define
\begin{equation}\label{eq:maximum}
 M=\sup_{\|f\|_a=\|g\|_b=1}\mathcal B(f,g).
\end{equation}
In view of \eqref{eq:bilinear-bound} and the positivity of $G$,
we have $0<M\leqslant\|G\|_m$.
The following lemma shows that $M$ is attained.

\begin{lemma}\label{prop:attainment}
The supremum in \eqref{eq:maximum} is attained by a pair
of nonnegative functions $(f,g)$ which are radially symmetric
and nonincreasing about the origin.
\end{lemma}

\begin{proof}
By \cite[Theorem~1]{KS}, there exists $g\in L^b$, $\|g\|_b=1$, such that
$\|G*g\|_{a'}=\sup_{\|w\|_b=1}\|G*w\|_{a'}=M$.
Let $H=G*g$ and $f=M^{1-a'}|H|^{a'-1}\operatorname{sgn}H$.
Since $a(a'-1)=a'$, we have
\[
 \|f\|_a^a=M^{-a'}\|H\|_{a'}^{a'}=1,\quad
 \mathcal B(f,g)=M^{1-a'}\|H\|_{a'}^{a'}=M.
\]
For the Schwarz rearrangements $f^*,g^*$ of $|f|,|g|$, we have $\|f^*\|_a=\|g^*\|_b=1$. Lemma~\ref{lem:heat-representations} and the Riesz rearrangement inequality \cite{Lieb,LL} yield
\[
 M=\mathcal B(f,g)
 \leqslant\mathcal B(|f|,|g|)
 \leqslant\mathcal B(f^*,g^*)
 \leqslant M.
\]
Thus $(f^*,g^*)$ is a maximizing pair for \eqref{eq:maximum}.
\end{proof}

We next establish the boundedness of integrable solutions
of the corresponding integral system.

\begin{proposition}\label{prop:boundedness}
Let $p,q>0$ satisfy $\frac{n-2}{n}<\frac{1}{p+1}+\frac{1}{q+1}<\frac{n-2s}{n}$.
Assume that $(u,v)\in L^{q+1}(\mathbb R^n)\times L^{p+1}(\mathbb R^n)$, $u,v\geqslant0$, and that $u=G*v^p$, $v=G*u^q$ a.e. in $\mathbb R^n$.
Then $u,v\in L^\infty(\mathbb R^n)$.
\end{proposition}

\begin{proof}
Let $x_0=\frac1{q+1}$ and $y_0=\frac1{p+1}$. Choose $h>1$ such that
\[
 \max\left\{\frac{n-2}{n},x_0,y_0\right\}
 <\frac1h<x_0+y_0<\frac{n-2s}{n}.
\]
By Lemma~\ref{lem:heat-representations}, we have
$G\in L^h(\mathbb R^n)$.
It follows from the H\"older inequality that
\begin{equation}\label{eq:far-bounded}
 \|G*w\|_\infty\leqslant\|G\|_h\|w\|_{h'}
 \quad\text{for all }w\in L^{h'}(\mathbb R^n),
\end{equation}
where $h'=\frac{h}{h-1}$.

Define two sequences $\{x_j\}$ and $\{y_j\}$ by
\begin{equation}\label{eq:recurrence}
 x_{j+1}=py_j-\frac1{h'},\quad
 y_{j+1}=qx_j-\frac1{h'},\quad j\geqslant0.
\end{equation}
For $d_j=x_j-x_{j+1}$ and $e_j=y_j-y_{j+1}$, we have
\[
 d_0=e_0=x_0+y_0-\frac1h>0,\quad d_{j+1}=pe_j,\quad e_{j+1}=qd_j.
\]
Since $x_0+y_0<1$, we have $pq>1$. Thus $d_{2j}=e_{2j}=(pq)^jd_0\to\infty$,
so both $x_j$ and $y_j$ decrease to $-\infty$.
Let $k=\min\{j\geqslant0:\min\{x_{j+1},y_{j+1}\}\leqslant0\}$. For $0\leqslant j<k$, $0<py_j,qx_j<1$. By the Young inequality and \eqref{eq:recurrence},
\[
 \|u\|_{\frac1{x_{j+1}}} \leqslant\|G\|_h\|v\|_{\frac1{y_j}}^p,\quad \|v\|_{\frac1{y_{j+1}}} \leqslant\|G\|_h\|u\|_{\frac1{x_j}}^q.
\]
By iteration, $u\in L^{q+1}\cap L^{\frac{1}{x_k}}$ and $v\in L^{p+1}\cap L^{\frac{1}{y_k}}$.
We may assume $x_{k+1}\leqslant0$. Since $py_k\leqslant\frac1{h'}<py_0$, we have $p+1<ph'\leqslant\frac1{y_k}$.
By interpolation, $v^p\in L^{h'}$. Thus \eqref{eq:far-bounded} gives $u\in L^\infty$.
As $qh'>q+1$, we also have $u^q\in L^{h'}$ and hence $v\in L^\infty$.
\end{proof}

\subsection{Radial Kernels and Boundary Inequalities}
\label{sec:radial-kernel}

For the proofs of Lemmas~\ref{prop:radial-coupled} and~\ref{lem:riesz-decay}, we use the variable $t=\log r$.
Let $d=n-2s$, $a=\frac d2$ and $e_1=(1,0,\ldots,0)$. For $t,l\in\R$, set
\[
 K(t,l)=e^{a(t+l)}\int_{\mathbb S^{n-1}}G(|e^te_1-e^l\omega|)\,d\omega.
\]
Set $h=|t-l|$ and $\rho=|e^te_1-e^l\omega|$. If $h\geqslant1$, then $\rho\asymp e^{\max\{t,l\}}$ and $|\partial_t\rho|\leqslant e^t$.
Since $G(\rho)+\rho|G'(\rho)|\leqslant C\rho^{-d}$ by Lemma~\ref{lem:heat-representations}, it follows that
$K(t,l)+|\partial_tK(t,l)|\leqslant Ce^{a(t+l)-d\max\{t,l\}}=Ce^{-ah}$.

For $0<h<1$ and $\theta=\arccos\omega_1$,
$\rho^2=(e^t-e^l)^2+2e^{t+l}(1-\cos\theta)\asymp e^{t+l}(h^2+\theta^2)$.
In polar coordinates this gives
\[
 \begin{aligned}
 K(t,l)
 &\leqslant C\int_0^\pi
 \frac{\sin^{n-2}\theta}
 {(h^2+\theta^2)^{\frac d2}}\,d\theta\leqslant C\int_0^\pi
 (h+\theta)^{2s-2}\,d\theta\leqslant C
 \begin{cases}
 h^{2s-1},&0<s<\frac12,\\
 1+|\log h|,&s=\frac12,\\
 1,&\frac12<s<1.
 \end{cases}
 \end{aligned}
\]
Since $e^t\asymp e^{\frac{t+l}{2}}$, differentiation under the integral gives
\[
 |\partial_tK|\leqslant aK+Ce^{a(t+l)+t}
 \int_{\mathbb S^{n-1}}\rho^{-d-1}\,d\omega
 \leqslant aK+C\int_0^\pi(h+\theta)^{2s-3}\,d\theta
 \leqslant Ch^{2s-2}.
\]
In particular, $K(t,l)\leqslant C_\delta h^{\delta-1}$ for $0<h<1$ and $0<\delta<\min\{1,2s\}$.
Using $\int_{-\infty}^0\int_0^\infty F(l-t)\,dl\,dt=\int_0^\infty hF(h)\,dh$ for measurable $F\geqslant0$ and the integrability of $h^{\delta-1}$ and $h^{2s-1}$ on $(0,1)$, we obtain
\[
 \sup_{t\in\mathbb R}
 \int_{\mathbb R}K(t+T,l+T)\,dl
 +\int_{-\infty}^0\int_0^\infty
 |\partial_tK(t+T,l+T)|\,dl\,dt
 \leqslant C,
\]
where $C$ is independent of $T\geqslant0$.

For $G_R^*(x)=R^dG(Rx)$, Lemma~\ref{lem:heat-representations} gives
$|D^jG_R^*(x)|\leqslant C_j|x|^{-d-j}$, $x\ne0$, $j=0,1,2$, uniformly in $R\geqslant1$.
Since $r^dG(r)\to c_{n,s}'>0$ by \cite[Theorem~1.1(2)]{LWX},
the Arzel\`a--Ascoli theorem gives
\[
 G_R^*(x)\to c_{n,s}'|x|^{-d}\quad\text{in }
 C^1_{\rm loc}(\R^n\setminus\{0\})\quad\text{as }R\to\infty.
\]
In particular, for $R=e^T$,
\[
 K(t+T,l+T)=e^{a(t+l)}
 \int_{\mathbb S^{n-1}}G_R^*(e^te_1-e^l\omega)\,d\omega
 \to K_0(t-l)
\]
in $C^1_{\mathrm{loc}}(\{t\ne l\})$ as $T\to\infty$, where
\[
 K_0(z)=c_{n,s}'e^{-a|z|}
 \int_{\mathbb S^{n-1}}
 (1-2e^{-|z|}\omega_1+e^{-2|z|})^{-a}\,d\omega.
\]

Let $(b)_0=1$ and $(b)_j=b(b+1)\cdots(b+j-1)$
for $j\geqslant1$.
It follows from \cite{MRST} that
\begin{equation}\label{eq:radial-critical-kernel-series}
 K_0(z)=\sum_{j=0}^\infty c_je^{-\gamma_j|z|},
 \quad \gamma_j=a+2j,\quad z\ne0,
\end{equation}
where
\[
 c_j=c_{n,s}'|\mathbb S^{n-1}|
 \frac{(a)_j(1-s)_j}
 {\left(\frac n2\right)_j\,j!}>0.
\]
By the bounds on $K$ and the Tonelli theorem, $\sum_{j=0}^\infty\frac{c_j}{\gamma_j}=\int_0^\infty K_0(z)\,dz<\infty$.

Recalling \eqref{eq:alpha-beta}, we have
$\alpha_s+\beta_s=d$ on the curve $\Gamma_E$.
Thus, by \eqref{eq:radial-critical-kernel-series},
\[
 e^{\frac{\beta_s-\alpha_s}{2}z}K_0(z)
 =
 \begin{cases}
 \displaystyle\sum_{j=0}^\infty
 c_je^{-(\alpha_s+2j)z},&z>0,\\[6pt]
 \displaystyle\sum_{j=0}^\infty
 c_je^{(\beta_s+2j)z},&z<0.
 \end{cases}
\]
The following lemma enables us to estimate the two
one-sided integrals separately at a minimum point
of the potential.

\begin{lemma}\label{lem:boundary-minimum}
Let $a_0,b_0>0$, $a_j=a_0+2j$ and $b_j=b_0+2j$ for $j\geqslant0$.
Assume that $c_j>0$ and $\sum_{j=0}^\infty c_j\left(\frac1{a_j}+\frac1{b_j}\right)<\infty$.
For $f\in C(\mathbb R)\cap L^\infty(\mathbb R)$ and $\lambda>0$, write
\[
 L_\lambda(f)(t)
 =\int_{-\infty}^t e^{-\lambda(t-y)}f(y)\,dy,
 \quad
 R_\lambda(f)(t)
 =\int_t^\infty e^{-\lambda(y-t)}f(y)\,dy.
\]
Let $W(t)=\sum_{j=0}^\infty c_j\bigl(L_{a_j}(f)(t)+R_{b_j}(f)(t)\bigr)$.
If $W(0)=\min_{\mathbb R}W$, then for every $h>0$ we have
\begin{align}
 \sum_{j=0}^\infty c_je^{-a_jh}
 \bigl(a_jL_{a_j}(f)(0)-f(0)\bigr)
 &\geqslant0,\label{eq:past-boundary}\\
 \sum_{j=0}^\infty c_je^{-b_jh}
 \bigl(b_jR_{b_j}(f)(0)-f(0)\bigr)
 &\geqslant0.\label{eq:future-boundary}
\end{align}
\end{lemma}

\begin{proof}
We first deal with finite sums.

\medskip
\noindent\emph{Step 1.}
For any $N\geqslant1$, let
\[
 \varphi_j=L_{a_j}(f),\quad \psi_j=R_{b_j}(f)\quad\text{and}\quad W_N=K_Nf:=\sum_{j=0}^N c_j(\varphi_j+\psi_j).
\]
Here we allow $f\in C(\mathbb R)$ with $|f(t)|\leqslant C(1+t^2)$.
Put $x_j=a_j\varphi_j(0)-f(0)$ and $y_j=b_j\psi_j(0)-f(0)$.
We claim that if $W_N(0)=\min_{\mathbb R}W_N$, then
\[
 A_k:=\sum_{j=0}^k c_jx_j\geqslant0,\quad
 B_k:=\sum_{j=0}^k c_jy_j\geqslant0,\quad 0\leqslant k\leqslant N.
\]
We use the summation by parts formula
\begin{equation}\label{eq:rational-cut}
 \sum_{j=0}^N c_jp_jx_j
 =p_NA_N+\sum_{j=0}^{N-1}(p_j-p_{j+1})A_j
\end{equation}
for any sequence $\{p_j\}_{j=0}^N$.
A similar identity holds for $B_j$.

Suppose by contradiction that $m:=\min_{0\leqslant j\leqslant N}\{A_j,B_j\}<0$.
Since $\varphi_j'+a_j\varphi_j=f$ and $-\psi_j'+b_j\psi_j=f$, we have $(\varphi_j+\psi_j)'=b_j\psi_j-a_j\varphi_j$.
Thus $W_N\in C^2(\mathbb R)$ and
\[
 \begin{aligned}
 0=W_N'(0)=B_N-A_N,\quad 0\leqslant W_N''(0)
 =\sum_{j=0}^N c_j(a_jx_j+b_jy_j).
 \end{aligned}
\]

If $m=A_N=B_N$, then by \eqref{eq:rational-cut},
\[
 \medmuskip=2.5mu \thickmuskip=3mu 0\leqslant W_N''(0)=a_NA_N+b_NB_N -2\sum_{j=0}^{N-1}(A_j+B_j)\leqslant(a_N+b_N)m-4Nm=(a_0+b_0)m<0,
\]
a contradiction.

Replacing $f(t)$ by $f(-t)$ and interchanging $a_j,b_j$ if necessary, we may assume $m=A_k$, $k<N$.
For $r>0$ put $I_r(g)=\int_{-\infty}^0e^{rt}g(t)\,dt$. Since $W_N\geqslant W_N(0)$,
$rI_r(W_N)\geqslant W_N(0)$. Integration by parts gives
\[
 (r-a_j)I_r(\varphi_j)=\varphi_j(0)-I_r(f),\quad (r+b_j)I_r(\psi_j)=\psi_j(0)+I_r(f).
\]
Here $e^{rt}(|\varphi_j|+|\psi_j|)\leqslant C_je^{rt}(1+t^2)\to0$ as $t\to-\infty$.
To eliminate $I_r(f)$, take $a_k<r<a_{k+1}$ with
\[
 P(r):=\sum_{j=0}^N c_j\left(\frac1{r-a_j}-\frac1{r+b_j}\right)=0.
\]
Such an $r$ exists by continuity since $P(a_k+0)=+\infty$ and $P(a_{k+1}-0)=-\infty$.
With $p_j=\frac1{r-a_j}$ and $q_j=-\frac1{r+b_j}$, we get
\[
 \begin{aligned}
 0&\leqslant rI_r(W_N)-W_N(0)=\sum_{j=0}^N c_j
 \left(\frac{a_j\varphi_j(0)}{r-a_j}
 -\frac{b_j\psi_j(0)}{r+b_j}\right)=\sum_{j=0}^N c_j(p_jx_j+q_jy_j).
 \end{aligned}
\]

Since $a_k<r<a_{k+1}$, $p_N,q_N<0$ and $q_j-q_{j+1}<0$ for $0\leqslant j<N$.
Moreover, $p_j-p_{j+1}=\frac{-2}{(r-a_j)(r-a_{j+1})}$ is positive for $j=k$ and negative otherwise.
Thus $A_k=m$, $A_j,B_j\geqslant m$ and \eqref{eq:rational-cut} give
\[
 \begin{aligned}
 \sum_{j=0}^N c_j(p_jx_j+q_jy_j)
 &=p_NA_N+q_NB_N+\sum_{j=0}^{N-1}(p_j-p_{j+1})A_j
 +\sum_{j=0}^{N-1}(q_j-q_{j+1})B_j\\
 &\leqslant(p_0+q_0)m=\left(\frac1{r-a_0}-\frac1{r+b_0}\right)m<0.
 \end{aligned}
\]
This contradicts $rI_r(W_N)\geqslant W_N(0)$ and proves the claim.

\medskip
\noindent\emph{Step 2.}
Since $f\in L^\infty(\mathbb R)$,
\[
 \delta_N:=\|W_N-W\|_\infty
 \leqslant\|f\|_\infty\sum_{j>N}c_j\left(\frac1{a_j}+\frac1{b_j}\right)\to0.
\]
Let
\[
 M_N=\sum_{j=0}^N c_j
 \left(\frac1{a_j}+\frac1{b_j}\right),\quad
 \mu_N=\frac1{M_N}\sum_{j=0}^N c_j
 \left(\frac1{b_j^2}-\frac1{a_j^2}\right)
\]
and put $\varepsilon_N=\sqrt{\delta_N}+\frac1N$, $f_N(t)=f(t)+\varepsilon_N(t-\mu_N)^2$.
Then $M_N\geqslant\frac{c_0}{a_0}$ and $|\mu_N|\leqslant\max\left\{\frac1{a_0},\frac1{b_0}\right\}$.
The linear term vanishes, so
\[
 K_Nf_N(t)=W_N(t)+\varepsilon_NM_Nt^2+C_N\to+\infty\quad\text{as }|t|\to\infty,
\]
where $C_N$ is independent of $t$. Take $t_N$ such that
$K_Nf_N(t_N)=\min_{\mathbb R}K_Nf_N$. Then
\[
 \varepsilon_NM_Nt_N^2\leqslant W_N(0)-W_N(t_N)
 \leqslant W(0)-W(t_N)+2\delta_N\leqslant2\delta_N.
\]
Hence $t_N^2\leqslant \frac{2a_0\sqrt{\delta_N}}{c_0}\to0$.

Fix $k\geqslant0$. For $N\geqslant\max\{1,k\}$, apply Step~1 to $f_N(\cdot+t_N)$.
Since $f_N(t_N\pm y)\to f(\pm y)$ and $|f_N(t_N\pm y)|\leqslant C(1+y^2)$, letting $N\to\infty$ by the dominated convergence theorem yields $A_k,B_k\geqslant0$ for $f$.

For $h>0$, applying \eqref{eq:rational-cut} with $p_j=e^{-a_jh}$ gives
\[
 \sum_{j=0}^N c_je^{-a_jh}x_j=e^{-a_Nh}A_N+\sum_{j=0}^{N-1}(e^{-a_jh}-e^{-a_{j+1}h})A_j\geqslant0.
\]
Since $|x_j|\leqslant2\|f\|_\infty$ and $\sum_{j=0}^\infty c_je^{-a_jh}<\infty$, letting $N\to\infty$ yields \eqref{eq:past-boundary}. The same argument for $B_j$ gives \eqref{eq:future-boundary}.
\end{proof}

\section{Nonexistence of positive classical solutions}
\label{sec:main-proofs}

We prove Theorems~\ref{thm:strict-nonexistence} and~\ref{thm:critical-nonexistence}.
On $\Gamma_E$ the coefficient of $E$ in \eqref{eq:critical-remainder} vanishes.
Retaining the term involving the midpoints of the superlevel intervals, we prove
$\liminf_{R\to\infty}\frac1R\int_{B_R}(u^{q+1}+v^{p+1})\,dx=0$.
Lemma~\ref{lem:sublinear-symmetry} yields radial symmetry and monotonicity,
contrary to Lemma~\ref{prop:radial-coupled}.

\subsection{Liouville theorem in the subcritical case}

Following Mei and Wei~\cite{MW}, we derive a localized Pohozaev estimate for
\eqref{eq:system}. We first compute $dK+x\cdot\nabla K$ for $K(x)=R^dG(Rx)$, $d=n-2s$.

\begin{lemma}\label{lem:kernel-dilation}
Let $n\geqslant3$, $0<s<1$ and $R\geqslant1$. Set $d=n-2s$, $a=R^{2s-2}$,
$K(x)=R^dG(Rx)$ and $H(x)=dK(x)+x\cdot\nabla K(x)$.
Let $P_a$ be the fundamental solution of $\mathrm{Id}+a(-\Delta)^{1-s}$,
i.e., $\widehat{P_a}(\xi)=\frac{1}{1+a|\xi|^{2-2s}}$. Then
\begin{equation}\label{eq:resolvent-dilation}
 H(x)=(2-2s)\bigl(K(x)-(P_a*K)(x)\bigr),
 \quad x\in\mathbb R^n\setminus\{0\}.
\end{equation}
\end{lemma}

\begin{proof}
By \cite[Lemma~C.1]{FLS}, $P_a$ is positive, radial and strictly decreasing in $|x|$.
Moreover, $P_a(x)=\ell^nP_1(\ell x)$ with $\ell=a^{-\frac1{2-2s}}$,
$\int_{\mathbb R^n}P_a\,dx=1$ and $P_1(x)\asymp |x|^{-n-2+2s}$ for $|x|\geqslant1$.

Let $K_\lambda(x)=\lambda^dK(\lambda x)$, $\lambda>0$.
By scaling and \cite[Proposition~B.1]{LWX},
\[
 \widehat K_\lambda(\xi)=\frac{1}{a\lambda^{2s-2}|\xi|^2+|\xi|^{2s}},\quad
 K_\lambda+a\lambda^{2s-2}(-\Delta)^{1-s}K_\lambda=c'_{n,s}|x|^{-d}.
\]
By Lemma~\ref{lem:heat-representations},
\[
 \partial_\lambda K_\lambda(x)=\lambda^{d-1}H(\lambda x),\quad
 |K_\lambda(x)|+|\partial_\lambda K_\lambda(x)|\leqslant CK(x)
 \quad\left(\frac{1}{2}<\lambda<2\right).
\]
Differentiating at $\lambda=1$ in $\mathcal D'(\R^n)$ gives $H+a(-\Delta)^{1-s}H=(2-2s)a(-\Delta)^{1-s}K$. Hence
\[
 (\mathrm{Id}+a(-\Delta)^{1-s})\left(K-\frac{H}{2-2s}\right)=K.
\]
Thus $w=K-\frac{H}{2-2s}-P_a*K$ satisfies $w+a(-\Delta)^{1-s}w=0$.
By Lemma~\ref{lem:heat-representations}, $K(x)+|H(x)|\leqslant C|x|^{-d}$.
Hence $K\in L^1+L^\infty$ and $P_a*K\in L^1_{\rm loc}$.
For $r=|x|\geqslant2$ we split at $|y|=\frac r2$ to obtain
\[
 (P_a*K)(x)\leqslant Cr^{-d}\|P_a\|_1
 +Cr^{-n-2+2s}\int_{B_{\frac{r}{2}}}K(y)\,dy\leqslant Cr^{-d}.
\]
Each mollification $w_\varepsilon=w*\rho_\varepsilon$ satisfies the same equation
and tends to zero at infinity. The maximum principle gives $w_\varepsilon\equiv0$.
Letting $\varepsilon\to0$ yields \eqref{eq:resolvent-dilation} by continuity off the origin.
\end{proof}

Let $(u,v)$ be a positive classical solution of \eqref{eq:system} with $pq>1$.
For $R\geqslant1$, let $K,H,a,d$ be as in Lemma~\ref{lem:kernel-dilation}. Put $\alpha=\alpha_s$, $\beta=\beta_s$ and
\[
 U(x)=R^\alpha u(Rx),\quad V(x)=R^\beta v(Rx),\quad f=U^q,\quad g=V^p.
\]
By \eqref{eq:exponent-relations} and
Lemma~\ref{lem:system-representation}, we have in $\mathbb R^n$
\[
 -a\Delta U+(-\Delta)^s U=g,\quad -a\Delta V+(-\Delta)^s V=f,\quad U=K*g,\quad V=K*f.
\]
By Lemma~\ref{lem:heat-representations}, $J(r):=-rK'(r)=dK(r)-H(r)$ satisfies
$0<J(r)\leqslant CK(r)\leqslant Cr^{-d}$ and $|H(r)|\leqslant CK(r)$
for $r>0$, uniformly in $R$.
By Lemma~\ref{lem:ball-estimates} and \eqref{eq:exponent-relations},
for $R,T\geqslant1$ and $z\in\mathbb R^n$,
\[
 \int_{B_T(z)}f\,dx=R^{q\alpha-n}\int_{B_{RT}(Rz)}u^q\,dx\leqslant CT^{d-\beta},
 \quad \int_{B_T(z)}g\,dx\leqslant CT^{d-\alpha}.
\]
It follows that, for $x\in\mathbb R^n$ and $0<h\leqslant1$,
\begin{equation}\label{eq:uniform-tail}
 \begin{aligned}
 \int_{|x-y|>h}K(x-y)(f+g)(y)\,dy
 \leqslant Ch^{-d},\,
 \int_{B_T(z)}(U+V)\,dx
 \leqslant C\bigl(T^{n-\alpha}+T^{n-\beta}\bigr).
 \end{aligned}
\end{equation}
For $t\geqslant1$, summation over dyadic annuli gives
\[
 \begin{aligned}
 \int_{|x-y|>t}K(x-y)g(y)\,dy
 &\leqslant C\sum_{j=0}^\infty(2^jt)^{-d}
 \int_{B_{2^{j+1}t}(x)}g(y)\,dy\leqslant C\sum_{j=0}^\infty(2^jt)^{-\alpha}
 \leqslant Ct^{-\alpha}.
 \end{aligned}
\]
Likewise, $\int_{|x-y|>t}K(x-y)f(y)\,dy\leqslant Ct^{-\beta}$.
For $h<|x-y|\leqslant1$, use $K(x-y)\leqslant Ch^{-d}$ and $\int_{B_1(x)}(f+g)\,dy\leqslant C$.
This proves the first bound in \eqref{eq:uniform-tail}.
For $x\in B_T(z)$ and $y\notin B_{2T}(z)$, $|x-y|>T$. Hence the Fubini theorem and the estimate with $t=T$ give
\[
 \int_{B_T(z)}U\,dx\leqslant
 \int_{B_{3T}}K\,dx\int_{B_{2T}(z)}g\,dy+CT^{n-\alpha}
 \leqslant CT^{2s+d-\alpha}+CT^{n-\alpha}\leqslant CT^{n-\alpha}.
\]
Similarly, $\int_{B_T(z)}V\,dx\leqslant CT^{n-\beta}$.

For $b(x)=\min\{1,(2-|x|)_+\}$ and an integer $N>n+1$, take a radially nonincreasing
$\eta\in C_c^2(\R^n)$ with $\eta=1$ in $B_1$, $\eta\asymp b^N$, $|\nabla\eta|\leqslant Cb^{N-1}$.
Let $E_u=\int_{\R^n}\eta U^{q+1}\,dx$, $E_v=\int_{\R^n}\eta V^{p+1}\,dx$, $E=E_u+E_v$ and
\[
 d\pi=f(x)K(x-y)g(y)\,dx\,dy,\quad
 d\mu=f(x)J(|x-y|)g(y)\,dx\,dy.
\]
By symmetry, $E_u=\iint\eta(x)\,d\pi$ and $E_v=\iint\eta(y)\,d\pi$, where double integrals are over $\R^{2n}$ unless otherwise indicated. Hence
\begin{equation}\label{eq:loc-cross}
 |E_u-E_v|\leqslant
 \mathcal T:=\iint|\eta(x)-\eta(y)|\,d\pi.
\end{equation}

By \eqref{eq:resolvent-dilation}, $P_a*K=K-\frac{H}{2-2s}\leqslant CK$, so $P_a*U\leqslant CU$.
Since $J=dK-H$ and $\int_{\R^n}P_a\,dx=1$,
\[
 \begin{aligned}
 \frac{1}{2-2s}\left(dE_u-\iint\eta(x)\,d\mu\right)
 &=\int_{\mathbb R^n}\eta f\bigl(U-P_a*U\bigr)\,dx\\
 &=\iint\eta(x)f(x)P_a(x-y)
 \bigl(U(x)-U(y)\bigr)\,dx\,dy.
 \end{aligned}
\]
Write $\eta(x)=\min\{\eta(x),\eta(y)\}+(\eta(x)-\eta(y))_+$.
Symmetrizing the first term in $x,y$ and using $U(x)-U(y)\geqslant-U(y)$ in the second, we get
\begin{equation}\label{eq:positive-local}
 \iint\eta(x)\,d\mu
 \leqslant dE_u-(2-2s)\mathcal{D}_\eta
 +(2-2s)\mathcal P,
\end{equation}
where
\[
 \begin{aligned}
 \mathcal{D}_\eta
 &=\frac12\iint\min\{\eta(x),\eta(y)\}P_a(x-y)\times
 \bigl(U^q(x)-U^q(y)\bigr)
 \bigl(U(x)-U(y)\bigr)\,dx\,dy,\\
 \mathcal P
 &=\iint(\eta(x)-\eta(y))_+f(x)P_a(x-y)U(y)\,dx\,dy.
 \end{aligned}
\]
Here $\mathcal D_\eta\geqslant0$ by monotonicity of $t^q$. We next derive a Pohozaev identity.

\begin{lemma}\label{lem:system-pohozaev}
Let $U$ and $V$ be as above. Then, for any
$X\in C_c^1(\mathbb R^n;\mathbb R^n)$, we have
\begin{equation}\label{eq:mixed-vir}
 \int_{\mathbb R^n}
 \left(\frac{U^{q+1}}{q+1}+\frac{V^{p+1}}{p+1}\right)
 \operatorname{div}X\,dx
 =\iint\Phi_X(x,y)\,d\mu,
\end{equation}
where $\Phi_X(x,y)=\frac{(X(x)-X(y))\cdot(x-y)}{|x-y|^2}$ for $x\ne y$.
\end{lemma}

\begin{proof}
Fix $R$ and take $B_M\supset\supp X$.
By Lemma~\ref{lem:heat-representations}, we have
$|\nabla K(z)|\leqslant C_R|z|^{1-n}$ for $0<|z|\leqslant1$ and
$|\nabla K(z)|\leqslant CK(z)$ for $|z|>1$.
It follows from \eqref{eq:uniform-tail} that
\[
 \sup_{x\in B_M}\int_{\mathbb R^n}|\nabla K(x-y)|g(y)\,dy
 \leqslant C_R\|g\|_{L^\infty(B_{M+1})}\int_{B_1}|z|^{1-n}\,dz+C<\infty.
\]
The same holds for $f$. Since $K(z)\leqslant C_R|z|^{2-n}$ near $0$, the boundary terms
on $|x-y|=\varepsilon$ are $O_{R,M}(\varepsilon^{2-n}\varepsilon^{n-1})=O_{R,M}(\varepsilon)$.
Using $U=K*g$, $V=K*f$, integrating by parts and letting $\varepsilon\to0$, we obtain
\[
 \begin{aligned}
 \int_{\mathbb R^n}\frac{U^{q+1}}{q+1}\operatorname{div}X\,dx
 &=-\iint f(x)g(y)X(x)\cdot\nabla K(x-y)\,dx\,dy,\\
 \int_{\mathbb R^n}\frac{V^{p+1}}{p+1}\operatorname{div}X\,dy
 &=\iint f(x)g(y)X(y)\cdot\nabla K(x-y)\,dx\,dy.
 \end{aligned}
\]
Adding and using $\nabla K(x-y)=-J(|x-y|)\frac{x-y}{|x-y|^2}$ gives \eqref{eq:mixed-vir}.
\end{proof}

Following Mei and Wei~\cite{MW}, we now integrate by parts on the superlevel
intervals of $U^q$ and $V^p$.

\begin{lemma}\label{lem:localized-pohozaev}
Let $U,V$ be as above. If $\frac{1}{p+1}+\frac{1}{q+1}\geqslant\frac{n-2s}{n}$,
then for each $\varepsilon>0$ there exists $C_\varepsilon>0$, independent of $R\geqslant1$, such that
\[
 (2-2s)\mathcal{D}_\eta
 +\frac12\left(\frac{n}{p+1}+\frac{n}{q+1}-d\right)E
 +|E_u-E_v|
 \leqslant\varepsilon E+C_\varepsilon.
\]
\end{lemma}

\begin{proof}
\emph{Step 1.} For $e\in\mathbb S^{n-1}$ and $z,z'\in e^\perp$, $z\ne z'$, write
$x=z+te$, $y=z'+t'e$, $r=|x-y|$ and $D_e=\frac{(t-t')^2}{r^2}$.
Given $\lambda,\lambda'>0$, let $I$ and $I'$ be connected components of
$\{t:f(z+te)>\lambda\}$ and $\{t':g(z'+t'e)>\lambda'\}$, respectively. Set
\[
 c_I=\inf_{t\in I}\eta(z+te),\quad
 c_{I'}=\inf_{t'\in I'}\eta(z'+t'e),\quad
 c=\min\{c_I,c_{I'}\}.
\]
Enumerate $\mathbb Q=\{r_k:k\geqslant1\}$ and assign to $I$ the index
$\min\{k:r_k\in I\}$. To see that the index is measurable, note that for $t\in I$,
\[
 r_k\in I\quad\text{if and only if}\quad
 \min_{0\leqslant\theta\leqslant1}f\bigl(z+((1-\theta)t+\theta r_k)e\bigr)>\lambda.
\]
The same holds for $I'$.

Suppose that $I=(t_-,t_+)$ and $I'=(t'_-,t'_+)$ are bounded.
Let $m_I=\frac{t_-+t_+}{2}$ and $m_{I'}=\frac{t'_-+t'_+}{2}$.
Since $J(r)=-rK'(r)$, a direct computation gives
\[
 \begin{aligned}
 &\partial_t\bigl((t-m_I)K(r)\bigr)
 +\partial_{t'}\bigl((t'-m_{I'})K(r)\bigr)=2K(r)-D_eJ(r)
 -(m_I-m_{I'})\partial_t K(r).
 \end{aligned}
\]
Integrating over $I\times I'$ gives
\[
 \begin{aligned}
 &2\iint_{I\times I'}K(r)\,dt\,dt'
 +(m_I-m_{I'})Q_K(I,I')\\
 &=\frac{|I|}{2}\sum_{\pm}\int_{I'}K(z+t_\pm e-y)\,dt'+\frac{|I'|}{2}\sum_{\pm}\int_I K(x-z'-t'_\pm e)\,dt+\iint_{I\times I'}D_eJ(r)\,dt\,dt',
 \end{aligned}
\]
where
\[
 \begin{aligned}
 Q_K(I,I')
 :=-\iint_{I\times I'}\partial_t K(r)\,dt\,dt'=\int_{I'}\bigl(K(z+t_-e-y)-K(z+t_+e-y)\bigr)\,dt'.
 \end{aligned}
\]
Let $k(t')=K(z+t_-e-y)-K(z+t_+e-y)$.
By the strict radial monotonicity of $K$, $k(m_I-h)=-k(m_I+h)>0$ for $h>0$.
Integrating $k$ over $I'$, we get
\[
 \operatorname{sgn}Q_K(I,I')=\operatorname{sgn}(m_I-m_{I'}),\quad
 (m_I-m_{I'})Q_K(I,I')\geqslant0.
\]

\medskip
\noindent
\emph{Step 2.} Multiply the identity on $I\times I'$ by $c$, sum over $I,I'$ and integrate in $z,z',\lambda,\lambda'$.
Only bounded intervals contribute since $\eta=0$ outside $B_2$.
For fixed $I$, $c\leqslant c_I$ and $U=K*g$ give
\[
 \int_{e^\perp}\int_0^\infty\sum_{I'}c\int_{I'}K(z+t_\pm e-y)\,dt'\,d\lambda'\,dz'
 \leqslant c_IU(z+t_\pm e)=c_I\lambda^{\frac{1}{q}}.
\]
By $c_I|I|\leqslant\int_I\eta(z+te)\,dt$ and the Tonelli theorem, the first boundary term is at most
\[
 \int_{e^\perp}\int_0^\infty\sum_{I\ {\rm bounded}}
 c_I|I|\lambda^{\frac{1}{q}}\,d\lambda\,dz
 \leqslant\int_{\mathbb R^n}\eta(x)\int_0^{f(x)}\lambda^{\frac{1}{q}}\,d\lambda\,dx
 =\frac{q}{q+1}E_u.
\]
The second is at most $\frac{p}{p+1}E_v$. Since $c\leqslant\eta(x)$, the remaining integral is bounded by $\iint\eta(x)D_e\,d\mu$.

On the other hand, it follows from
$2c=c_I+c_{I'}-|c_I-c_{I'}|$ that
\[
 \begin{aligned}
 2c\geqslant{}&\eta(x)+\eta(y)-|\eta(x)-\eta(y)|-2\bigl(\eta(x)-c_I\bigr)
 -2\bigl(\eta(y)-c_{I'}\bigr).
 \end{aligned}
\]
Set
\[
 L_f(e)=\int_{B_2}U(x)\int_0^{f(x)} \bigl(\eta(x)-c_I\bigr)\,d\lambda\,dx,\quad L_g(e)=\int_{B_2}V(y)\int_0^{g(y)} \bigl(\eta(y)-c_{I'}\bigr)\,d\lambda'\,dy,
\]
where $t\in I$ and $t'\in I'$.
Using the lower bound for $2c$ and dropping the nonnegative term
$c(m_I-m_{I'})Q_K(I,I')$, we get
\[
 E-\mathcal T-2L_f(e)-2L_g(e)
 \leqslant\frac{q}{q+1}E_u+\frac{p}{p+1}E_v
 +\iint\eta(x)D_e\,d\mu.
\]
Taking the average $\av$ over $e\in\mathbb S^{n-1}$ and recalling that
$E=E_u+E_v$ and $\av D_e=\av\frac{|(x-y)\cdot e|^2}{|x-y|^2}=\frac1n$, we find
\begin{equation}\label{eq:mix-pressure}
 \frac{E_u}{q+1}+\frac{E_v}{p+1}
 \leqslant\frac1n\iint\eta(x)\,d\mu
 +\mathcal T+2\av(L_f+L_g).
\end{equation}
By \eqref{eq:loc-cross}, $|E_u-\frac E2|=|E_v-\frac E2|\leqslant\frac12\mathcal T$.
Combining this with \eqref{eq:positive-local} and \eqref{eq:mix-pressure} gives
\begin{equation}\label{eq:critical-remainder}
 (2-2s)\mathcal{D}_\eta
 +\frac12\left(\frac{n}{p+1}+\frac{n}{q+1}-d\right)E
 \leqslant C\bigl[\mathcal T+\mathcal P+\av(L_f+L_g)\bigr].
\end{equation}

\medskip
\noindent
\emph{Step 3.} Let $\rho(x)=\min\{1,|x|^n\}$. Since $|\nabla(\eta^{\frac1n})|\leqslant Cb^{\frac Nn-1}\leqslant C$, $\eta^{\frac1n}$ is Lipschitz.
By the mean value theorem and the Young inequality, for $0<\delta<1$,
\[
 (\eta(x)-\eta(y))_+\leqslant C\eta(x)^{1-\frac1n}\min\{1,|x-y|\}
 \leqslant\delta\eta(x)+C\delta^{1-n}\rho(x-y).
\]

By radial monotonicity, $|B_{|x|}|P_a(x)\leqslant\int_{B_{|x|}}P_a\,dy\leqslant1$.
Using $K(x)\leqslant C|x|^{-d}$ and \eqref{eq:uniform-tail}, we claim that
\[
 \int_{\mathbb R^n}\rho(x-y)
 \bigl[K(x-y)(f+g)(y)+P_a(x-y)U(y)\bigr]\,dy
 \leqslant C.
\]
Indeed, both $\rho K$ and $\rho P_a$ are bounded in $B_1$.
Moreover, by \eqref{eq:uniform-tail},
\[
 \begin{aligned}
 \int_{|x-y|>1}P_a(x-y)U(y)\,dy
 &\leqslant C\sum_{j=0}^\infty 2^{-jn}
 \int_{B_{2^{j+1}}(x)}U(y)\,dy\leqslant C\sum_{j=0}^\infty2^{-j\alpha}
 \leqslant C.
 \end{aligned}
\]

Interchanging $x$ and $y$ on the set $\{\eta(x)<\eta(y)\}$,
we have
\[
 \mathcal T=\iint(\eta(x)-\eta(y))_+K(x-y)
 \bigl(f(x)g(y)+g(x)f(y)\bigr)\,dx\,dy.
\]
In view of $U=K*g$, $V=K*f$ and $P_a*U\leqslant CU$,
the above estimates yield
\[
 \begin{aligned}
 \mathcal T+\mathcal P
 &\leqslant C\delta E
 +C\delta^{1-n}\int_{B_2}(f+g)\,dx\leqslant C\delta E+C\delta^{1-n}.
 \end{aligned}
\]

It remains to estimate $\av L_f$ and $\av L_g$.
By the same cut-off estimate, we have $\eta(x)-c_I \leqslant\delta\eta(x) +C\delta^{1-n}\min\{1,|I|^n\}$.
Set $l=\tfrac12\min\{1,|I|\}$. Since $t\in I$, there exists $\sigma\in\{-1,1\}$
such that $t+\sigma(0,l)\subset I$. Hence
\[
 \int_{-1}^1\mathbf1_{\{f(x+\tau e)>\lambda\}}|\tau|^{n-1}\,d\tau
 \geqslant\int_0^l\tau^{n-1}\,d\tau
 =\frac{\min\{1,|I|^n\}}{n2^n}.
\]
Integrating over $0<\lambda<f(x)$, averaging in $e$ and passing to polar coordinates, we obtain
\[
 \begin{aligned}
 \av\int_0^{f(x)}\min\{1,|I|^n\}\,d\lambda
 &\leqslant C\av\int_{-1}^1
 f(x+\tau e)|\tau|^{n-1}\,d\tau\leqslant C\int_{B_1(x)}f(y)\,dy
 \leqslant C.
 \end{aligned}
\]
Consequently, by \eqref{eq:uniform-tail},
\[
 \begin{aligned}
 \av L_f
 &\leqslant\delta\int_{B_2}\eta U^{q+1}\,dx
 +C\delta^{1-n}\int_{B_2}U\,dx\leqslant\delta E_u+C\delta^{1-n}.
 \end{aligned}
\]
Similarly, $\av L_g\leqslant\delta E_v+C\delta^{1-n}$.
We thus obtain
\begin{equation}\label{eq:pressure-small-error}
 \mathcal T+\mathcal P+\av(L_f+L_g)
 \leqslant C\bigl(\delta E+\delta^{1-n}\bigr).
\end{equation}
The conclusion follows from \eqref{eq:loc-cross}, \eqref{eq:critical-remainder}
and \eqref{eq:pressure-small-error} by choosing $C\delta\leqslant\varepsilon$.
\end{proof}

\begin{proof}[Proof of Theorem~\ref{thm:strict-nonexistence}]
Suppose that $(u,v)$ is a positive classical solution of \eqref{eq:system}.
For $R\geqslant1$ set $M(R)=R^{-d}\int_{B_R}v^p\,dx$, where $d=n-2s$.
Applying the two lower bounds in \eqref{bounde} successively and using \eqref{eq:A-coarse}, we get
\[
 cR^{2s(p+1)}M(R)^{pq}\leqslant M(R)\leqslant Cu(0).
\]
Thus $pq>1$, since otherwise $cR^{2s(p+1)}\leqslant M(R)^{1-pq}\leqslant (Cu(0))^{1-pq}$
for all $R\geqslant1$, which is impossible as $R\to\infty$.

Set $\sigma=\frac n{p+1}+\frac n{q+1}-d>0$.
Taking $\varepsilon=\frac{\sigma}{4}$ in Lemma~\ref{lem:localized-pohozaev}
gives $\frac{\sigma}{4}E\leqslant C_{\frac{\sigma}{4}}$.
By \eqref{eq:alpha-beta}, $\gamma:=\alpha_s(q+1)-n=\beta_s(p+1)-n
=\frac{(p+1)(q+1)}{pq-1}\sigma>0$. Since $\eta=1$ in $B_1$,
\[
 \int_{B_R}(u^{q+1}+v^{p+1})\,dx
 =R^{-\gamma}\int_{B_1}(U^{q+1}+V^{p+1})\,dx\leqslant R^{-\gamma}E\to0
 \quad\text{as }R\to\infty,
\]
contrary to the positivity of $u$ and $v$.
\end{proof}

\subsection{Liouville theorem in the critical case}

Throughout this subsection, we assume that $(x,y)$ lies on $\Gamma_E$.
By symmetry, we may assume that $q\geqslant p$. Then $pq>1$, $q>1$ and
\[
 \alpha=\alpha_s=\frac{n}{q+1}\leqslant
 \beta=\beta_s=\frac{n}{p+1},\quad
 \alpha+\beta=d=n-2s.
\]
Since $\frac{n}{p+1}+\frac{n}{q+1}-d=0$, Lemma~\ref{lem:localized-pohozaev} no longer yields the bound $E\leqslant C$
used in the proof of Theorem~\ref{thm:strict-nonexistence}.
We first rule out radially nonincreasing solutions. We then prove that every positive classical solution
has this property by retaining the midpoint term in the proof of \eqref{eq:mix-pressure}.

\begin{lemma}\label{prop:radial-coupled}
Suppose that
$\frac{1}{p+1}+\frac{1}{q+1}=\frac{n-2s}{n}$.
Then \eqref{eq:system} has no positive classical solution
whose components are radially nonincreasing.
\end{lemma}

\begin{proof}
Suppose that $(u,v)$ is such a solution, with $u,v$ nonincreasing in $|x|$ after translation.
By Lemma~\ref{lem:ball-estimates}, for $r\geqslant1$,
\[
 r^n u(r)^q \leqslant C\int_{B_r}u^q\,dx \leqslant Cr^{d-\beta}=Cr^\alpha,\quad r^n v(r)^p \leqslant C\int_{B_r}v^p\,dx \leqslant Cr^{d-\alpha}=Cr^\beta.
\]
Since $\alpha(q+1)=\beta(p+1)=n$ and $u,v$ are bounded in $B_1$,
it follows that $u(r)\leqslant Cr^{-\alpha}$ and $v(r)\leqslant Cr^{-\beta}$ for $r>0$.
Hence the functions $U(t)=e^{\alpha t}u(e^t)$ and $V(t)=e^{\beta t}v(e^t)$
are bounded on $\mathbb R$ and tend to zero as $t\to-\infty$.
Set $F=U^q$ and $B=V^p$.
Writing the integral equations in
Lemma~\ref{lem:system-representation} in polar coordinates
and using $n-p\beta=\beta$ and $n-q\alpha=\alpha$, we obtain
\[
 U(t)=\int_{\mathbb R}K_{\alpha\beta}(t,l)B(l)\,dl,\quad
 V(t)=\int_{\mathbb R}K_{\beta\alpha}(t,l)F(l)\,dl,
\]
where
\[
 \begin{aligned}
 K_{\alpha\beta}(t,l)=K_{\beta\alpha}(l,t)=e^{\alpha t+\beta l}
 \int_{\mathbb S^{n-1}}
 G(|e^te_1-e^l\omega|)\,d\omega=e^{\frac{\alpha-\beta}{2}(t-l)}K(t,l)
 \end{aligned}
\]
and $K$ is given in Section~\ref{sec:radial-kernel}.

Fix $T\in\mathbb R$ and put $R=e^T$, $h_R=u^q\mathbf1_{B_R}$, $j_R=v^p\mathbf1_{B_R}$ and $H(r)=dG(r)+rG'(r)$.
To derive the Pohozaev identity on $(-\infty,T)$, set
\[
 \begin{aligned}
 I_T=\iint_{t<T<l}\big[
 F(t)B(l)\partial_t K_{\alpha\beta}(t,l)+B(t)F(l)\partial_t K_{\beta\alpha}(t,l)
 \big]\,dl\,dt.
 \end{aligned}
\]
Differentiate the two equations with respect to $t$, multiply by $F$ and $B$, respectively, and integrate over $(-\infty,T)$.
Interchanging $t$ and $l$ in the second integral over $(-\infty,T)^2$, we obtain
\[
 \int_{-\infty}^T(FU'+BV')\,dt-I_T=\iint_{t,l<T}F(t)B(l) (\partial_t+\partial_l)K_{\alpha\beta}(t,l)\,dl\,dt.
\]
Indeed, for $0<|z|\leqslant1$ we have $G(z)+|\nabla G(z)|\leqslant C|z|^{1-n}$,
whereas $|\nabla G|\leqslant CG$ on $B_1^c$. Hence
\[
 \iint_{B_R\times\mathbb R^n}u^q(x)v^p(y)(G+|\nabla G|)(x-y)\,dx\,dy
 \leqslant C_R\int_{B_1}|z|^{1-n}\,dz+C\int_{B_R}u^{q+1}\,dx<\infty.
\]
The same bound holds with $(u,q)$ and $(v,p)$ interchanged.
This justifies weak differentiation and the use of the Fubini theorem.
Since $\alpha+\beta=d$, differentiating $K_{\alpha\beta}(t+\tau,l+\tau)$ at $\tau=0$ gives, for $t\ne l$,
\[
 (\partial_t+\partial_l)K_{\alpha\beta}(t,l)=e^{\alpha t+\beta l} \int_{\mathbb S^{n-1}} H(|e^te_1-e^l\omega|)\,d\omega.
\]
Since $U(t),V(t)\to0$ as $t\to-\infty$, returning to the variables $x,y$ gives
\begin{equation}\label{eq:coupled-cylinder}
 \frac{U(T)^{q+1}}{q+1}
 +\frac{V(T)^{p+1}}{p+1}-I_T
 =\frac{1}{|\mathbb S^{n-1}|}
 \int_{\mathbb R^n}h_R(H*j_R)\,dx.
\end{equation}

We claim that the right hand side of
\eqref{eq:coupled-cylinder} is bounded away from zero
for all sufficiently large $R$.
To see this, set $w_R=G*j_R$.
Since $G$ and $j_R$ are nonnegative and radially nonincreasing,
so is $w_R$.
Indeed, given $|x|<|y|$, let $\Sigma=\{z\in\mathbb R^n:|x-z|<|y-z|\}$
and let $z'$ be the reflection of $z$ across $\partial\Sigma$.
Since $0\in\Sigma$, we have $|z|\leqslant|z'|$ for $z\in\Sigma$.
Consequently,
\[
 w_R(x)-w_R(y)=\int_\Sigma \bigl(G(x-z)-G(y-z)\bigr) \bigl(j_R(z)-j_R(z')\bigr)\,dz\geqslant0.
\]
Applying \eqref{eq:resolvent-dilation} with the scale equal to one
and using the evenness of $P_1$ and
$\int_{\mathbb R^n}P_1\,dx=1$, we get
\[
 \begin{aligned}
 &\frac{1}{2-2s}\int_{\mathbb R^n}h_R(H*j_R)\,dx=\int_{\mathbb R^n}h_R(w_R-P_1*w_R)\,dx\\
 &\quad=\frac12\iint_{\mathbb R^n\times\mathbb R^n} P_1(x-y)\bigl(h_R(x)-h_R(y)\bigr) \bigl(w_R(x)-w_R(y)\bigr)\,dx\,dy.
 \end{aligned}
\]
All integrals are finite since $h_R\in L^1$ and $0\leqslant w_R\leqslant u(0)$.
By radial monotonicity the integrand is nonnegative. As $(h_R,w_R)\to(u^q,u)$ pointwise,
$P_1>0$ and $u$ is nonconstant, the Fatou lemma yields
$\liminf_{R\to\infty}\int_{\R^n}h_R(H*j_R)\,dx>0$.

To estimate $I_T$, set $a_j=\alpha+2j$ and $b_j=\beta+2j$ for $j\geqslant0$.
By Section~\ref{sec:radial-kernel} and \eqref{eq:radial-critical-kernel-series},
$(K_{\alpha\beta},K_{\beta\alpha})(t,t+h)\to(k_U,k_V)(h)$ in $L^1(\mathbb R,dh)$
as $t\to\infty$, where for $h>0$,
\[
 k_U(h)=k_V(-h)=\sum_{j=0}^\infty c_je^{-a_jh},\quad k_V(h)=k_U(-h)=\sum_{j=0}^\infty c_je^{-b_jh}.
\]
Indeed, for $0<\delta<\min\{1,2s\}$ and $h\ne0$, we have
\[
 K_{\alpha\beta}(t,t+h)+K_{\beta\alpha}(t,t+h)
 \leqslant C_\delta\bigl(|h|^{\delta-1}\mathbf1_{\{0<|h|<1\}}+e^{-\alpha|h|}\bigr).
\]
This gives the $L^1$ convergence by the dominated convergence theorem. As $F,B\in L^\infty(\mathbb R)$,
\[
 U(t)=\int_{\mathbb R}k_U(h)B(t+h)\,dh+o(1),\quad V(t)=\int_{\mathbb R}k_V(h)F(t+h)\,dh+o(1)\enspace\text{as }t\to\infty.
\]
Take $T_i\to\infty$ with $V(T_i)\to m:=\liminf_{t\to\infty}V(t)$.
For $k=k_U,k_V$, $\|k(\cdot-\tau)-k\|_1\to0$ as $\tau\to0$, so both integrals are uniformly continuous in $t$.
The remainders at $T_i+t$ tend to zero locally uniformly in $t$.
By the Arzel\`a--Ascoli theorem, up to a subsequence,
\[
 (U,V)(T_i+\cdot)\to(U_*,V_*)
 \quad\text{in }C_{\mathrm{loc}}(\mathbb R),
 \quad V_*(0)=\min_{\mathbb R}V_*=m.
\]
Set $F_*=U_*^q$, $B_*=V_*^p$. By dominated convergence, in the notation of
Lemma~\ref{lem:boundary-minimum},
\[
 \begin{aligned}
 U_*(t)&=\int_{\mathbb R}k_U(h)B_*(t+h)\,dh,\\
 V_*(t)&=\int_{\mathbb R}k_V(h)F_*(t+h)\,dh=\sum_{j=0}^\infty c_j \bigl(L_{a_j}(F_*)(t)+R_{b_j}(F_*)(t)\bigr).
 \end{aligned}
\]

In $I_{T_i}$, replace $(t,l)$ by $(t+T_i,l+T_i)$. For $t<0<l$, put $h=l-t$.
By the $C^1_{\rm loc}$ convergence off the diagonal in Section~\ref{sec:radial-kernel},
\[
 \begin{aligned}
 \partial_t K_{\alpha\beta}(t+T_i,l+T_i)
 &\to-k_U'(h)
 =\sum_{j=0}^\infty c_ja_je^{-a_jh},\\
 \partial_t K_{\beta\alpha}(t+T_i,l+T_i)
 &\to-k_V'(h)
 =\sum_{j=0}^\infty c_jb_je^{-b_jh}.
 \end{aligned}
\]
Since $\sum_j c_j(a_j^{-1}+b_j^{-1})<\infty$, we may differentiate the series term by term for $h>0$.
By the estimates for $K$ and $\partial_t K$ obtained there,
the absolute values of both derivatives are bounded, uniformly in $i$, by
$W(h)=C(h^{2s-2}\mathbf1_{\{0<h<1\}}+e^{-\alpha h})$.
Since $\iint_{t<0<l}W(l-t)\,dl\,dt=\int_0^\infty hW(h)\,dh<\infty$,
the dominated convergence theorem and the Tonelli theorem give
\begin{equation}\label{eq:cylinder-endpoint}
 I_*:=\lim_{i\to\infty}I_{T_i}=\sum_{j=0}^\infty c_j\big[ a_jL_{a_j}(F_*)(0)R_{a_j}(B_*)(0)+b_jR_{b_j}(F_*)(0)L_{b_j}(B_*)(0)\big].
\end{equation}
Since $B_*\geqslant m^p$, we have $a_jR_{a_j}(B_*)(0)\geqslant m^p$ and $b_jL_{b_j}(B_*)(0)\geqslant m^p$. Hence
\[
 I_* \geqslant m^p\sum_{j=0}^\infty c_j \bigl(L_{a_j}(F_*)(0)+R_{b_j}(F_*)(0)\bigr)=m^pV_*(0)=V_*(0)^{p+1}.
\]
On the other hand, $V_*(0)=\min_{\mathbb R}V_*$. Applying Lemma~\ref{lem:boundary-minimum} to $F_*$,
we multiply \eqref{eq:past-boundary} by $B_*(h)$ and \eqref{eq:future-boundary} by $B_*(-h)$.
Adding and integrating over $h>0$, we deduce from \eqref{eq:cylinder-endpoint} that
\[
 I_* \geqslant F_*(0)\int_0^\infty \bigl(k_U(h)B_*(h)+k_U(-h)B_*(-h)\bigr)\,dh=F_*(0)U_*(0)=U_*(0)^{q+1}.
\]
The interchange of sum and integral follows from the boundedness of $F_*,B_*$
and $\sum_j c_j(a_j^{-1}+b_j^{-1})<\infty$.
Letting $T=T_i\to\infty$ in \eqref{eq:coupled-cylinder} now gives
\[
 0<\frac{U_*(0)^{q+1}}{q+1} +\frac{V_*(0)^{p+1}}{p+1}-I_*\leqslant \left(\frac1{q+1}+\frac1{p+1}-1\right)I_*=-\frac{2s}{n}I_*\leqslant0,
\]
a contradiction.
\end{proof}

We return to the term $(m_I-m_{I'})Q_K(I,I')$ omitted in the proof of \eqref{eq:mix-pressure}.
For any measurable set $A\subset\mathbb R^n$, put $\mathcal M(A)=\int_A\bigl(u^{q+1}+v^{p+1}\bigr)\,dx$.
Fix $e\in\mathbb S^{n-1}$ and let $f>0$ be continuous in $\mathbb R^n$.
For $z\in e^\perp$ and $a>0$, denote by $\mathcal I_f(z,a)$ the family of connected
components of $\{t\in\mathbb R:f(z+te)>a\}$. Write
\[
 \int\varphi(I)\,d\nu_f(I)
 =\int_{e^\perp}\int_0^\infty
 \sum_{I\in\mathcal I_f(z,a)}\varphi(I)\,da\,dz.
\]
Here $I$ also denotes $z+Ie$, with $(z,a)$ understood in $d\nu_f$.
With $\mathbb Q=\{r_k:k\geqslant1\}$ as in Lemma~\ref{lem:localized-pohozaev}, set
\[
 E_N=\{I:|z|\leqslant N,\ 0<a\leqslant N,\ I\cap\{r_1,\ldots,r_N\}\ne\varnothing\}.
\]
Since $\mathbb Q$ is dense, the sets $E_N$ cover all such intervals. Moreover, $\nu_f(E_N)\leqslant CN^{n+1}$. Thus $\nu_f$ is $\sigma$-finite.

Let $K\in C^1(\mathbb R^n\setminus\{0\})$ be positive and radially decreasing.
For bounded $I,I'$ with $z\ne z'$, set
\[
 Q_K(I,I')
 =-\iint_{I\times I'}
 \partial_tK\bigl(z-z'+(t-t')e\bigr)\,dt\,dt'.
\]
Given positive continuous functions $U,V$, put
$\nu=\nu_{U^q}$ and $\nu'=\nu_{V^p}$. For each open ball $B$, define
\begin{equation}\label{eq:defect}
 \mathcal F_K(U,V;B)
 =\av\iint_{\overline I,\overline{I'}\subset B}
 (m_I-m_{I'})Q_K(I,I')\,d\nu(I)\,d\nu'(I'),
\end{equation}
where $m_I,m_{I'}$ are the midpoints of $I,I'$, respectively.
The set $\{z=z'\}$ has measure zero.
By Step~1 of the proof of Lemma~\ref{lem:localized-pohozaev},
$(m_I-m_{I'})Q_K(I,I')\geqslant0$.
Hence, writing $\mathcal F(B)=\mathcal F_G(u,v;B)$, we have
$\sum_i\mathcal F(B_i)\leqslant\mathcal F(B)$ whenever $B_i\subset B$ and $B_i\cap B_j=\varnothing$ for $i\ne j$.

For $x_0\in\mathbb R^n$ and $\lambda>0$, let
\[
 U(x)=\lambda^\alpha u(x_0+\lambda x),\quad V(x)=\lambda^\beta v(x_0+\lambda x),\quad K_\lambda(x)=\lambda^dG(\lambda x).
\]
A change of variables gives $U=K_\lambda*V^p$, $V=K_\lambda*U^q$.
Set $\widetilde I=x_0+\lambda I$, $\widetilde I'=x_0+\lambda I'$. The relations $n-q\alpha=\alpha$, $n-p\beta=\beta$ give
\[
 d\nu_{u^q}(\widetilde I)=\lambda^{n-1-q\alpha}d\nu(I)=\lambda^{\alpha-1}d\nu(I),\quad
 d\nu_{v^p}(\widetilde I')=\lambda^{\beta-1}d\nu'(I'),
\]
while
\[
 m_{\widetilde I}-m_{\widetilde I'}=\lambda(m_I-m_{I'}),\quad
 Q_G(\widetilde I,\widetilde I')=\lambda^{1-d}Q_{K_\lambda}(I,I').
\]
Since $\lambda^{\alpha-1+\beta-1+1+1-d}=1$, \eqref{eq:defect} gives
\begin{equation}\label{eq:scale-F}
 \mathcal F(B_{\lambda r}(x_0))
 =\mathcal F_{K_\lambda}(U,V;B_r),
 \quad r>0.
\end{equation}
Let $\delta=2-2s$, $K_\infty(x)=c'_{n,s}|x|^{-d}$ and
$\Pi_\lambda(x)=\lambda^nP_1(\lambda x)=P_{\lambda^{2s-2}}(x)$.
Lemma~\ref{lem:heat-representations}, Section~\ref{sec:radial-kernel} and
\eqref{eq:resolvent-dilation} give
\begin{equation}\label{eq:scaled-kernels}
 \begin{gathered}
 0<K_\lambda(x)\leqslant CK_\infty(x),\quad |D^jK_\lambda(x)| \leqslant C_j|x|^{-j}K_\lambda(x), \quad j\geqslant1,\\
 dK_\lambda+rK_\lambda'=\delta(K_\lambda-\Pi_\lambda*K_\lambda),\quad K_\lambda\to K_\infty \enspace\text{in }C^1_{\rm loc} (\mathbb R^n\setminus\{0\}) \enspace\text{as }\lambda\to\infty.
 \end{gathered}
\end{equation}

The next lemma controls the tails of the rescaled potentials at both small and large scales.

\begin{lemma}\label{lem:scaled-compactness}
Let $K_j\in C^2(\mathbb R^n\setminus\{0\})$ be positive and radial. Assume that, uniformly in $j$,
\[
 K_j(x)\leqslant C|x|^{-d}, \enspace 0<|x|\leqslant1,\quad\text{and}\quad |D^lK_j(x)|\leqslant C_l|x|^{-l}K_j(x), \enspace x\ne0,\quad l=1,2.
\]

\emph{(i)}
Let $\Omega\subset\mathbb R^n$ be open, $w_{i,j}=K_j*F_{i,j}$ and $F_{i,j}\geqslant0$, $1\leqslant i\leqslant m$.
If $\sup_j\bigl(\|w_{i,j}\|_{L^\infty(D)}+\|F_{i,j}\|_{L^\infty(D)}\bigr)<\infty$ for every $D\Subset\Omega$ and every $i$, then $\{w_{i,j}\}_j$ is locally equicontinuous in $\Omega$.
Suppose in addition that
\[
 F_{i,j}=\sum_{k=1}^{N_i}
 a_{ik,j}w_{\ell_{ik},j}^{p_{ik}},
 \quad
 1\leqslant\ell_{ik}\leqslant m,\quad p_{ik}>0,
\]
where, for every $D\Subset\Omega$, $\sup_j\|a_{ik,j}\|_{C^1(D)}<\infty$ and $\inf_j\inf_D w_{\ell_{ik},j}>0$.
Then $\{w_{i,j}\}_j$ is relatively compact in $C^1_{\rm loc}(\Omega)$.

\emph{(ii)}
Suppose that $K_j\to K>0$ in $L^1_{\rm loc}(\mathbb R^n)$,
$\int_{\mathbb R^n}K\,dx=\infty$ and
\[
 U_j=K_j*V_j^p,\quad
 V_j=K_j*U_j^q,\quad U_j,V_j\geqslant0.
\]
Assume $U_j(0)+V_j(0)\geqslant c>0$ and $\sup_{B_j}(U_j+V_j)\leqslant C$.
Then a subsequence of $(U_j,V_j)$ converges in $C^1_{\rm loc}(\mathbb R^n)$ to a pair $(U,V)$ satisfying
\[
 U=K*V^p,\quad V=K*U^q,\quad
 0<U,V\leqslant C.
\]
\end{lemma}

\begin{proof}
\emph{(i)}
Fix $B=B_r(x_0)$ with $2B\Subset\Omega$, $0<r<1$, and write $w=K_j*F$.
Let $H=\zeta K_j$, where $\zeta\in C_c^\infty(B_r)$ equals one on $B_{\frac r2}$.
For $|z|\geqslant\frac r4$ and $|h|<\frac r8$, the estimate $|\nabla\log K_j(z)|\leqslant C|z|^{-1}$ gives
$K_j(z+h)\leqslant e^{C_r|h|}K_j(z)$.
As $|D^l(K_j-H)|\leqslant C_rK_j$ for $0\leqslant l\leqslant2$ and $F\geqslant0$, differentiation under the integral sign yields $\|(K_j-H)*F\|_{C^2(B)}\leqslant C_r\|w\|_{L^\infty(B)}$.

Assume $|F(x)-F(y)|\leqslant C|x-y|^\gamma$ in $2B$, $0\leqslant\gamma<1$, with $\gamma=0$ if $F$ is merely bounded.
For $x,x+h\in B$ and $0<|h|<\frac{r}{4}$, we have
\[
 (H*F)(x+h)-(H*F)(x)=\int_{\mathbb R^n} \bigl(H(z+h)-H(z)\bigr) \bigl(F(x-z)-F(x)\bigr)\,dz.
\]
On $|z|>2|h|$, $|H(z+h)-H(z)|\leqslant C_r|h||z|^{-d-1}$.
Estimating the integral over $B_{2|h|}$ directly, we find
\[
 |(H*F)(x+h)-(H*F)(x)| \leqslant C|h|^{2s+\gamma} +C_r|h|\int_{2|h|}^{2r}t^{2s+\gamma-2}\,dt\leqslant C_{r,\theta}|h|^\theta
\]
for $0<\theta<\min\{1,2s+\gamma\}$. With $\gamma=0$ this proves the first assertion.

For the second assertion, the local positive lower bounds and the Lipschitz continuity of
$t^{p_{ik}}$ on $[c,C]\subset(0,\infty)$ give the same local $C^\theta$ bounds for $F_{i,j}$.
Iterating with $\gamma_0=0$ and $\gamma_{k+1}=\min\{\gamma_k+s,1-\frac{s}{2}\}$
on smaller balls, we reach $2s+\gamma_k>1$. For $\gamma=\gamma_k$, we have
\[
 \nabla(H*F)(x)
 =\int_{\mathbb R^n}\nabla H(z)
 \bigl(F(x-z)-F(x)\bigr)\,dz.
\]
Indeed, in the difference quotient the integral over $B_{2|h|}$ is $O(|h|^{2s+\gamma-1})$. On its complement the integrand is bounded near $0$ by $C_r|z|^{-d-1+\gamma}\in L^1(B_1)$. In particular,
\[
 \int_{B_\varepsilon}|\nabla H(z)|
 |F(x-z)-F(x)|\,dz
 \leqslant C\varepsilon^{2s+\gamma-1}
\]
uniformly in $j$. For $|z|\geqslant\varepsilon$ we use the uniform $C^\gamma$ bound on $F$. Thus $\{\nabla w_{i,j}\}_j$ is locally equicontinuous, and we conclude by the Arzel\`a--Ascoli theorem.

\medskip
\noindent
\emph{(ii)}
By (i), we may assume that $(U_j,V_j)\to(U,V)$ in $C_{\rm loc}(\mathbb R^n)$.
Restricting both convolutions to $B_T$ and letting first $j\to\infty$ and then $T\to\infty$ gives $U\geqslant K*V^p$, $V\geqslant K*U^q$.
For $|x|\leqslant A$ and $|y|>T>2A$,
\[
 \left|\log\frac{K_j(x-y)}{K_j(y)}\right|
 \leqslant\int_0^1\frac{C|x|}{|y-tx|}\,dt
 \leqslant\frac{2CA}{T}.
\]
Thus,
\[
 \int_{|y|>T}|K_j(x-y)-K_j(y)| (V_j^p+U_j^q)(y)\,dy\leqslant \frac{CA}{T}\bigl(U_j(0)+V_j(0)\bigr).
\]
Subtracting the equations at $0$ from those at $x$ and letting $j\to\infty$, then $T\to\infty$, we get
$U-K*V^p\equiv c_1\geqslant0$, $V-K*U^q\equiv c_2\geqslant0$.
If $c_1>0$, then $V\geqslant c_1^q\int_{\R^n}K\,dx=\infty$. Thus $c_1=c_2=0$ by symmetry.
Since $K>0$ and $U(0)+V(0)>0$, we have $U,V>0$.
Hence $\inf_D\min\{U_j,V_j\}\geqslant c_D>0$ for $D\Subset\R^n$ and $j$ large.
Part (i) now gives convergence in $C^1_{\rm loc}$.
\end{proof}

Since $\frac{n-2s}{n}>\frac{n-2}{n}$, we can exclude blow-up at small scales on $\Gamma_E$.

\begin{lemma}\label{prop:critical-bounded}
Every positive classical solution of \eqref{eq:system}
on the curve $\Gamma_E$ is bounded.
\end{lemma}

\begin{proof}
Set $d_1=n-2$, $N(x)=\frac{|x|^{2-n}}{(n-2)|\mathbb S^{n-1}|}$,
$A=\frac{\alpha}{s}$ and $B=\frac{\beta}{s}$.
Suppose $\sup_{\mathbb R^n}m_1=\infty$, where $m_1=u^{\frac1A}+v^{\frac1B}$. Take $m_1(y_j)>2j$ and set
\[
 d_j(x)=1-|x-y_j|,\quad d_j(x_j)m_1(x_j)=\max_{\overline B_1(y_j)}d_jm_1,\quad
 \rho_j=m_1(x_j)^{-1}.
\]
As $d_j(y_j)=1$, we have $d_j(x_j)>2j\rho_j$. Hence, for $x\in B_{j\rho_j}(x_j)$,
\[
 d_j(x)\geqslant d_j(x_j)-j\rho_j>\tfrac12d_j(x_j),\quad
 m_1(x)\leqslant\frac{d_j(x_j)}{d_j(x)}m_1(x_j)\leqslant2m_1(x_j).
\]

Let
\[
 U_j(x)=\rho_j^Au(x_j+\rho_jx),\quad V_j(x)=\rho_j^Bv(x_j+\rho_jx),\quad N_j(x)=\rho_j^{d_1}G(\rho_jx).
\]
Since $pB=A+2$ and $qA=B+2$,
Lemma~\ref{lem:system-representation} gives $U_j=N_j*V_j^p$ and $V_j=N_j*U_j^q$.
Moreover,
\[
 U_j(0)^{\frac{1}{A}}+V_j(0)^{\frac{1}{B}}=1,\quad
 U_j^{\frac{1}{A}}+V_j^{\frac{1}{B}}\leqslant2
 \quad\text{in }B_j.
\]
Since $\rho_j<\frac1{2j}$, Lemma~\ref{lem:heat-representations}, \cite[Theorem~1.1(1)]{LWX} and dominated convergence give
\[
 N_j(x)\leqslant C|x|^{-d_1},\quad |D^lN_j(x)|\leqslant C_l|x|^{-l}N_j(x), \enspace l=1,2,\enspace\text{and}\enspace N_j\to N \enspace\text{in }L^1_{\rm loc}(\mathbb R^n)
\]
as $j\to\infty$. Since $d_1<d$, we may apply Lemma~\ref{lem:scaled-compactness}(ii) to obtain a bounded positive solution $(U,V)$ of $U=N*V^p$, $V=N*U^q$ in $\mathbb R^n$.

We exclude this pair as in Lemma~\ref{lem:localized-pohozaev} (see also \cite{OAI}).
For $R\geqslant1$, set $U_R=R^AU(R\,\cdot)$, $V_R=R^BV(R\,\cdot)$, $f_R=U_R^q$
and $g_R=V_R^p$. As $pB=A+2$ and $qA=B+2$, we have $U_R=N*g_R$ and $V_R=N*f_R$.
Using $N(x)\geqslant cT^{-d_1}$ for $0<|x|\leqslant2T$ as in
Lemma~\ref{lem:ball-estimates}, we obtain, for $T\geqslant1$,
\[
 \int_{B_T(z)}f_R\,dx\leqslant CT^{d_1-B},\quad
 \int_{B_T(z)}g_R\,dx\leqslant CT^{d_1-A}.
\]
Arguing as in \eqref{eq:uniform-tail} with $(K,d,\alpha,\beta)$ replaced by $(N,d_1,A,B)$, we get $\sup_{R\geqslant1}\int_{B_2}(U_R+V_R)\,dx<\infty$.
Since $|x|^nN(x)\leqslant C$ in $B_1$ and $-rN'(r)=d_1N(r)$, the proof of Lemma~\ref{lem:localized-pohozaev} gives \eqref{eq:pressure-small-error} with $\mathcal P=0$.
Thus \eqref{eq:mix-pressure} and \eqref{eq:loc-cross} yield
\[
 (1-s)E=\frac{d-d_1}{2}E\leqslant C\bigl[\mathcal T+\av(L_{f_R}+L_{g_R})\bigr]
 \leqslant C\bigl(\tau E+\tau^{1-n}\bigr),\quad 0<\tau<1,
\]
where $E=\int_{\R^n}\eta(U_R^{q+1}+V_R^{p+1})\,dx$.
Choosing $\tau$ so that $C\tau<\frac{1-s}{2}$, we obtain $E\leqslant C$ independently of $R$. On the other hand,
\[
 E \geqslant R^{A(q+1)-n}\int_{B_1}U^{q+1}\,dx=R^{\frac{n(1-s)}{s}}\int_{B_1}U^{q+1}\,dx \to\infty.
\]
This contradiction proves the lemma.
\end{proof}

We next deduce radial symmetry from $\mathcal M(B_{R_j})=o(R_j)$ along some sequence $R_j\to\infty$.

\begin{lemma}\label{lem:sublinear-symmetry}
Let $(u,v)$ be a positive classical solution of \eqref{eq:system}.
If $\liminf_{R\to\infty}\frac{\mathcal M(B_R)}{R}=0$,
then $u$ and $v$ are radially nonincreasing.
\end{lemma}

\begin{proof}
Choose $R_j\to\infty$ such that $\mathcal M(B_{R_j})=o(R_j)$. Fix $e\in\mathbb S^{n-1}$ and write $f=u^q$, $g=v^p$, $W=u^{q+1}+v^{p+1}$.
By the Fubini theorem and the Fatou lemma, for a.e. $z\in e^\perp$,
\[
 \liminf_{j\to\infty}\frac1{R_j}\int_{\{t:\,z+te\in B_{R_j}\}}W(z+te)\,dt=0.
\]
An unbounded $I\in\mathcal I_f(z,a)$ would give the lower bound
$a^{1+\frac1q}\lim_{j\to\infty}\frac{|(z+Ie)\cap B_{R_j}|}{R_j}\geqslant a^{1+\frac1q}>0$.
Likewise, every $I'\in\mathcal I_g(z,b)$ is bounded.

Let $\nu=\nu_f$, $\nu'=\nu_g$ and $Q=Q_G$.
For $I=(t_-,t_+)$ and $I'$ on distinct lines, Step~1 of Lemma~\ref{lem:localized-pohozaev} applies since $G'<0$ by Lemma~\ref{lem:heat-representations}. Thus
\begin{equation}\label{eq:midpoint-sign}
 \operatorname{sgn}Q(I,I')
 =\operatorname{sgn}(m_I-m_{I'}).
\end{equation}
For $I\in\mathcal I_f(z,a)$, $u(z+t_\pm e)=a^{\frac{1}{q}}$. Since $u=G*g$,
\[
 \int Q\,d\nu'
 =u(z+t_-e)-u(z+t_+e)=0,
 \quad
 \int|Q|\,d\nu'\leqslant2a^{\frac{1}{q}}.
\]
For $I'\in\mathcal I_g(z',b)$, $v=G*f$ gives $\int Q\,d\nu=0$ and $\int|Q|\,d\nu\leqslant2b^{\frac1p}$.

To use these cancellations, take
\[
 \chi(x)=\left(1-\frac{|x|}{R}\right)_+,\quad
 \chi_I=\inf_{x\in I}\chi(x),\quad
 \psi_I=\frac{m_I}{1+|m_I|},
\]
and likewise for $I'$. As $\chi_I=0$ unless $I\subset B_R$, we obtain
\[
 \iint\chi_I|Q|\,d\nu\,d\nu'
 \leqslant\int_{B_R}f\bigl(|\nabla G|*g\bigr)\,dx
 <\infty.
\]
Indeed, $|\nabla G(x)|\leqslant C|x|^{1-n}$ for $0<|x|\leqslant1$,
and $|\nabla G|\leqslant CG$ outside $B_1$.
The same argument applies to $\chi_{I'}$.
The Fubini theorem therefore gives $\iint(\chi_I\psi_I-\chi_{I'}\psi_{I'}) Q\,d\nu\,d\nu'=0$.
Subtracting the common factor $\min\{\chi_I,\chi_{I'}\}$
from the two cut-off functions and using
\eqref{eq:midpoint-sign}, we get
\[
 0 \leqslant\iint\min\{\chi_I,\chi_{I'}\} (\psi_I-\psi_{I'})Q\,d\nu\,d\nu'\leqslant\iint|\chi_I-\chi_{I'}| |Q|\,d\nu\,d\nu'.
\]

Let $\ell=\operatorname{dist}(I,I')$. Since $|\nabla\chi|\leqslant R^{-1}\mathbf1_{B_R}$ a.e.,
$R\operatorname{osc}_J\chi\leqslant |J\cap B_R|$ for $J=I,I'$.
Taking $x\in\overline I$, $y\in\overline{I'}$ with $|x-y|=\ell$, we obtain
\[
 R|\chi_I-\chi_{I'}| \leqslant \ell\bigl(\mathbf1_{\{\chi_I>0\}} +\mathbf1_{\{\chi_{I'}>0\}}\bigr)+|I\cap B_R|+|I'\cap B_R|.
\]
Since $\ell|\nabla G(x-y)|\leqslant |x-y||\nabla G(x-y)|\leqslant CG(x-y)$ on $I\times I'$,
\[
 \iint_{\chi_I>0}\ell|Q|\,d\nu\,d\nu' \leqslant C\int_{B_R}f(G*g)\,dx=C\int_{B_R}u^{q+1}\,dx.
\]
Since $\int |Q|\,d\nu'\leqslant2a^{\frac1q}$, we also have
\[
 \iint|I\cap B_R|\,|Q|\,d\nu\,d\nu' \leqslant2\int_{B_R}\int_0^{f(x)} a^{\frac{1}{q}}\,da\,dx=\frac{2q}{q+1}\int_{B_R}u^{q+1}\,dx.
\]
The two terms with $I'$ are bounded by $C\int_{B_R}v^{p+1}\,dx$. Hence
\[
 \iint|\chi_I-\chi_{I'}|\,|Q|\,d\nu\,d\nu'
 \leqslant\frac{C}{R}\mathcal M(B_R).
\]
Taking $R=R_j$ and using the Fatou lemma, we obtain
\[
 0 \leqslant\iint(\psi_I-\psi_{I'})Q\,d\nu\,d\nu'\leqslant C\lim_{j\to\infty} \frac{\mathcal M(B_{R_j})}{R_j}=0.
\]
By \eqref{eq:midpoint-sign} and the strict monotonicity of $t\mapsto\frac{t}{1+|t|}$, we have $m_I=m_{I'}$ for $\nu\times\nu'$-a.e. $(I,I')$.
By the Fubini theorem, there exists $c_e\in\mathbb R$ such that
\[
 m_I=c_e\quad\text{for }\nu\text{-a.e. }I,\quad m_{I'}=c_e\quad\text{for }\nu'\text{-a.e. }I'.
\]
For $w=f,g$ and a.e. $(z,a)\in e^\perp\times(0,\infty)$, the components are disjoint. Hence
\[
 \{t:w(z+te)>a\}=(c_e-r,c_e+r),\quad r=r(w,z,a)\geqslant0,
\]
where $r=0$ corresponds to the empty set. Integrating in $a$ and using continuity, we get, for $w=u,v$,
\[
 w(z+(c_e-t)e)=w(z+(c_e+t)e)\leqslant w(z+(c_e+r)e),\quad z\in e^\perp,\quad 0\leqslant r\leqslant t.
\]

Write $S_ex=x+2(c_e-x\cdot e)e$ and $c=\sum_{i=1}^n c_{e_i}e_i$.
Then $w\circ S_e=w$ for $w=u,v$, and
\[
 J_c x:=S_{e_1}\cdots S_{e_n}x=2c-x,\quad (J_c S_e)^2x=x+4(c\cdot e-c_e)e.
\]
Thus $h=4(c\cdot e-c_e)e$ is a common period. If $h\ne0$, put $r=\frac{|h|}{3}$.
The balls $B_r(kh)$ are disjoint, so for $R\geqslant2|h|$,
\[
 \mathcal M(B_R)\geqslant\sum_{k=0}^{\left\lfloor\frac{R}{2|h|}\right\rfloor}\mathcal M(B_r(kh))\geqslant\frac{R}{2|h|}\mathcal M(B_r),
\]
contrary to $\mathcal M(B_{R_j})=o(R_j)$. Thus $c_e=c\cdot e$ for every $e$. By reflection, $w(x)=w(y)$ for $|x-c|=|y-c|$ and $w(c+te)\leqslant w(c+re)$ for $0\leqslant r\leqslant t$.
\end{proof}

We next estimate the decay and the dilation derivatives of radial solutions of the limiting Riesz system.

\begin{lemma}\label{lem:riesz-decay}
Let $q\geqslant p>0$ with $\frac1{p+1}+\frac1{q+1}=\frac{n-2s}{n}$.
Let $(U,V)$ be a bounded positive solution of
\[
 U=K_\infty*V^p,\quad V=K_\infty*U^q\quad\text{in }\R^n.
\]
If $U,V$ are radially nonincreasing about the origin, then
$(U,V)\in L^{q+1}(\R^n)\times L^{p+1}(\R^n)$ and, for some $\tau>0$,
\begin{equation}\label{eq:riesz-tail}
 U(x)^q\leqslant C(1+|x|)^{-n-\tau},\quad K_\infty*(U^q\mathbf1_{B_R^c}) \leqslant CR^{-\tau}V,\quad R\geqslant1.
\end{equation}
Let $\ell=\min\{d,pd-2s\}$ and set $L(r)=\log r$ if $pd=n$ and $L(r)=1$ otherwise.
Then there exist $c_U,c_V>0$ such that
\begin{equation}\label{eq:riesz-asymptotics}
 U(r)\sim c_Ur^{-\ell}L(r),\quad
 V(r)\sim c_Vr^{-d},
 \quad r\to\infty.
\end{equation}
Furthermore, for $Z_\gamma w=\gamma w+x\cdot\nabla w$, we have
\begin{equation}\label{eq:riesz-dilation}
 \lim_{r\to\infty}\frac{Z_\alpha U(r)}{U(r)}=\alpha-\ell<0,\quad \lim_{r\to\infty}\frac{Z_\beta V(r)}{V(r)}=\beta-d<0.
\end{equation}
\end{lemma}

\begin{proof}
\emph{Step 1.}
For $|x|=r$ and $y\in B_r$, $K_\infty(x-y)\geqslant cr^{-d}$. By radial monotonicity,
\[
 U(r)\geqslant cr^{2s}V(r)^p,\quad V(r)\geqslant cr^{2s}U(r)^q.
\]
Hence $U(r)^{pq-1}\leqslant Cr^{-2s(p+1)}$ and $V(r)^{pq-1}\leqslant Cr^{-2s(q+1)}$.
By \eqref{eq:alpha-beta}, $A(t):=e^{\alpha t}U(e^t)$ and $B(t):=e^{\beta t}V(e^t)$ are bounded.
Let $F=A^q$, $Y=B^p$.
Taking $x=e^te_1$ and writing $|y|=e^{t+h}$ in polar coordinates, we obtain
\begin{equation}\label{eq:riesz-line}
 A(t)=\int_{\mathbb R}k_U(h)Y(t+h)\,dh,\quad B(t)=\int_{\mathbb R}k_V(h)F(t+h)\,dh,
\end{equation}
where $k_U(h)=k_V(-h)=e^{\frac{\beta-\alpha}{2}h}K_0(h)$.
By \eqref{eq:radial-critical-kernel-series}, with
$a_j=\alpha+2j$ and $b_j=\beta+2j$, we have
\[
 A=\sum_{j=0}^\infty c_j \bigl(R_{a_j}(Y)+L_{b_j}(Y)\bigr),\quad B=\sum_{j=0}^\infty c_j \bigl(L_{a_j}(F)+R_{b_j}(F)\bigr).
\]
Here $L_c$ and $R_c$ are as in
Lemma~\ref{lem:boundary-minimum}.

We claim that
\begin{equation}\label{eq:riesz-cross}
 I(t) :=\frac{A(t)^{q+1}}{q+1} +\frac{B(t)^{p+1}}{p+1}=\sum_{j=0}^\infty c_j \bigl[a_jL_{a_j}(F)R_{a_j}(Y) +b_jL_{b_j}(Y)R_{b_j}(F)\bigr](t).
\end{equation}
Indeed, by positivity and Lemma~\ref{lem:scaled-compactness},
$F,Y\in C^1_{\rm loc}(\R)\cap L^\infty(\R)$. Thus for $f=F,Y$,
$|f(t\pm h)-f(t)|\leqslant C_T h$ whenever $|t|\leqslant T$ and $h>0$.
Since $(L_c(f))'=f-cL_c(f)$ and $(R_c(f))'=cR_c(f)-f$, we have
\[
 |L_c(f)|+|R_c(f)| \leqslant\frac{2\|f\|_\infty}{c},\quad |(L_c(f))'|+|(R_c(f))'| \leqslant C_Tc\int_0^\infty he^{-ch}\,dh=\frac{C_T}{c}.
\]
As $\sum_{j=0}^\infty c_j(\frac1{a_j}+\frac1{b_j})<\infty$,
we may differentiate all three series term by term. Now
\[
 \bigl[cL_c(F)R_c(Y)\bigr]'=cFR_c(Y)-cYL_c(F)=F(R_c(Y))'+Y(L_c(F))'.
\]
Taking $c=a_j$ and then $c=b_j$ with $F,Y$ interchanged, we find that
the series in \eqref{eq:riesz-cross} has derivative $FA'+YB'=I'$.
Since $A,B\to0$ as $t\to-\infty$, dominated convergence gives zero for the constant
of integration, proving \eqref{eq:riesz-cross}.

\medskip
\noindent
\emph{Step 2.}
Take $T_i\to\infty$ such that $B(T_i)\to\liminf_{t\to\infty}B(t)$.
Since $k_U,k_V\in L^1(\R)$, \eqref{eq:riesz-line} gives the uniform continuity of $A$ and $B$. As in Lemma~\ref{prop:radial-coupled}, we may assume that $(A,B)(T_i+\cdot)\to(A_*,B_*)$ in $C_{\rm loc}(\R)$, with $B_*(0)=\min_{\R}B_*$.
By Step~1, we can pass to the limit in both \eqref{eq:riesz-line} and \eqref{eq:riesz-cross}.
Let $I_*=\lim_{i\to\infty} I(T_i)$. Using the two estimates following \eqref{eq:cylinder-endpoint} with $(F_*,B_*)$ replaced by $(A_*^q,B_*^p)$, we get
\[
 \max\{A_*(0)^{q+1},B_*(0)^{p+1}\}\leqslant I_*
 =\frac{A_*(0)^{q+1}}{q+1}+\frac{B_*(0)^{p+1}}{p+1}
 \leqslant\frac{n-2s}{n}I_*.
\]
As $d<n$, we have $I_*=0$. The positivity of $k_U,k_V$ in \eqref{eq:riesz-line} then gives $A_*=B_*\equiv0$.

\medskip
\noindent
\emph{Step 3.}
We claim that $\lim_{t\to\infty}(A+B)(t)=0$.
Fix $0<\eta<\frac{2s}{n}$ and set $\rho=\frac{\alpha}{\beta}$,
$a=(1-\eta)\alpha$, $b=(1-\eta)\beta$ and $w(t)=e^{-at}+e^{-b(D-t)}$.
We first prove that, for $\varepsilon>0$ small enough, $\sup_{[z,z+D]}(A+B)\leqslant\varepsilon$ with $D>0$ implies
\begin{equation}\label{eq:riesz-interval}
 A(z+t)\leqslant Cw(t)^\rho,\quad
 B(z+t)\leqslant Cw(t),\quad 0\leqslant t\leqslant D,
\end{equation}
where $C$ is independent of $z$ and $D$.

For $h\geqslant1$, the series for the kernels give $k_U(h)=k_V(-h)\leqslant Ce^{-\alpha h}$ and $k_V(h)=k_U(-h)\leqslant Ce^{-\beta h}$.
Since $w(t+h)\leqslant w(t)\max\{e^{-ah},e^{bh}\}$, $\rho a<\beta$, $\rho b<\alpha$, $a<\alpha$ and $b<\beta$, we obtain
\[
 \int_{\mathbb R}k_U(h)w(t+h)^\rho\,dh \leqslant Cw(t)^\rho,\quad \int_{\mathbb R}k_V(h)w(t+h)\,dh \leqslant Cw(t).
\]
Put $X=\sup_{0\leqslant t\leqslant D}\frac{A(z+t)+B(z+t)^\rho}{w(t)^\rho}$.
Since $p-\rho=\frac{2s}{\beta}>0$ and $q-\frac1\rho=\frac{2s}{\alpha}>0$,
we have $B^p\leqslant\varepsilon^{p-\rho}B^\rho$ and
$A^q\leqslant\varepsilon^{q-\frac1\rho}A^{\frac1\rho}$ on $[z,z+D]$.
Outside $[0,D]$ we use $w\geqslant1$ and the boundedness of $A,B$. Thus
\[
 \frac{Y(z+t)}{w(t)^\rho} \leqslant C+\varepsilon^{p-\rho}X,\quad \frac{F(z+t)}{w(t)} \leqslant C+\varepsilon^{q-\frac{1}{\rho}}X^{\frac{1}{\rho}}
\]
for all $t\in\R$. By \eqref{eq:riesz-line} and $0<\rho\leqslant1$,
$X\leqslant C+C(\varepsilon^{p-\rho}+\varepsilon^{\rho q-1})X$.
Choosing $\varepsilon$ so that $C(\varepsilon^{p-\rho}+\varepsilon^{\rho q-1})<\frac12$ gives \eqref{eq:riesz-interval}.

Suppose now that $\limsup_{t\to\infty}(A+B)(t)>\varepsilon$ for some such $\varepsilon>0$.
For $i$ large let $(x_i,y_i)$ be the component of $\{A+B<\varepsilon\}$ containing $T_i$. By Step~2, $x_i,y_i$ are finite, $(A+B)(x_i)=(A+B)(y_i)=\varepsilon$ and $\min\{T_i-x_i,y_i-T_i\}\to\infty$.
At each $\xi\in\{x_i,y_i\}$, either $A$ or $B$ is at least $\frac{\varepsilon}{2}$
and hence, by uniform continuity, at least $\frac{\varepsilon}{4}$ on
$[\xi-r_0,\xi+r_0]$ for some $r_0\in(0,1)$ independent of $i$.
Since $\inf_{0<|h|\leqslant2}\min\{k_U(h),k_V(h)\}>0$, \eqref{eq:riesz-line} gives, for $|t-\xi|\leqslant1$,
\[
 A(t)\geqslant c\int_{\xi-1}^{\xi+1}B(l)^p\,dl,\quad
 B(t)\geqslant c\int_{\xi-1}^{\xi+1}A(l)^q\,dl.
\]
Applying the two inequalities successively, we get
$\inf_{|t-\xi|\leqslant1}\min\{A(t),B(t)\}\geqslant c_\varepsilon>0$.
Let $D=D_i=y_i-x_i$ and $t_i=x_i+\frac{\beta}{d}D_i$.
In \eqref{eq:riesz-cross} retain $j=0$ and restrict $L_\alpha(F)$ to $[x_i,x_i+1]$,
$R_\alpha(Y)$ to $[y_i-1,y_i]$. By \eqref{eq:riesz-interval} and $\rho(q+1)=p+1=\frac{n}{\beta}$,
\[
 ce^{-\alpha D_i}\leqslant I(t_i)\leqslant Cw(t_i-x_i)^{p+1}
 \leqslant Ce^{-\frac{(1-\eta)n\alpha D_i}{d}}.
\]
Since $(1-\eta)n>d$, this contradicts $D_i\to\infty$. Hence $(A+B)(t)\to0$ as $t\to\infty$.

Choose $z$ with $\sup_{[z,\infty)}(A+B)\leqslant\varepsilon$.
Letting $D\to\infty$ in \eqref{eq:riesz-interval}, we find $A(z+t)\leqslant Ce^{-\rho at}$ for $t\geqslant0$. Returning to $r=e^{z+t}$ gives
\[
 U(r)^q\leqslant Cr^{-n-\tau}, \quad r\geqslant e^z,\quad\text{where}\quad \tau=q(\alpha+\rho a)-n =\rho(2s-\eta q\alpha)>0
\]
since $q\alpha<n$ and $\eta<\frac{2s}{n}$.

\medskip
\noindent
\emph{Step 4.}
Let $0\leqslant f(y)\leqslant C(1+|y|)^{-n-\nu}$ for some $\nu>0$. Put $D=R+|x|$, $R\geqslant1$. On $\{|y|\geqslant R,\ |x-y|<\frac D2\}$ we have $D\leqslant2|y|+|x-y|$, whence $|y|\geqslant\frac D4$. Splitting at $|x-y|=\frac D2$ gives
\[
 K_\infty*(f\mathbf1_{B_R^c})(x) \leqslant CD^{-n-\nu} \int_{B_{\frac{D}{2}}}|z|^{-d}\,dz +CD^{-d}\int_{B_R^c}f\,dy\leqslant CD^{-d}R^{-\nu}.
\]
With $f=U^q$, this bound and $V(x)\geqslant c(1+|x|)^{-d}$ yield \eqref{eq:riesz-tail}.
Since $r^dK_\infty(re_1-y)\to c_{n,s}'$ uniformly on $B_R$,
letting $r\to\infty$ and then $R\to\infty$ gives
$\lim_{r\to\infty}r^d(K_\infty*f)(re_1)=c_{n,s}'\int_{\R^n}f\,dy$.
In particular, $V(r)\sim c_Vr^{-d}$, where $c_V=c_{n,s}'\int_{\R^n}U^q\,dy$.
As $U\in L^\infty(\R^n)$, $U^q\in L^1(\R^n)$ and $d(p+1)>n$, we have $U^{q+1},V^{p+1}\in L^1(\R^n)$.

For $pd>n$, taking $f=V^p$ gives $U(r)\sim c_Ur^{-d}$, $c_U=c_{n,s}'\int_{\R^n}V^p\,dy$.
For $pd<n$, we have $r^{pd}V(rz)^p\leqslant C|z|^{-pd}$ for $z\ne0$ and $|e_1-z|^{-d}|z|^{-pd}\in L^1(\R^n)$ since $d,pd<n<d+pd$. Hence, by dominated convergence,
\[
 r^{pd-2s}U(r)=c_{n,s}'\int_{\R^n}\frac{r^{pd}V(rz)^p}{|e_1-z|^d}\,dz
 \to c_{n,s}'c_V^p\int_{\R^n}\frac{dz}{|e_1-z|^d|z|^{pd}}.
\]
Finally, if $pd=n$, the mean value theorem gives
$\bigl||e_1-\frac yr|^{-d}-1\bigr|\leqslant C\frac{|y|}r$ for $|y|<\frac r2$.
Splitting at $|y|=\frac r2$ and using $V(y)^p\leqslant C(1+|y|)^{-n}$, we get
\[
 \left|\frac{r^dU(r)}{c_{n,s}'} -\int_{B_{\frac{r}{2}}}V^p\,dy\right|\leqslant \frac Cr\int_{B_{\frac{r}{2}}}|y|V(y)^p\,dy +C\int_{|z|\geqslant\frac{1}{2}} \frac{dz}{|e_1-z|^d|z|^n}\leqslant C.
\]
Now $t^nV(t)^p\to c_V^p$, so $\int_{B_{\frac r2}}V^p\,dy\sim|\mathbb S^{n-1}|c_V^p\log r$. This proves \eqref{eq:riesz-asymptotics} also for $pd=n$.

For \eqref{eq:riesz-dilation}, put $U_R(x)=\frac{U(Rx)}{U(R)}$, $V_R(x)=\frac{V(Rx)}{V(R)}$.
By homogeneity,
\[
 U_R=\frac{R^{2s}V(R)^p}{U(R)}K_\infty*V_R^p,\quad V_R=\frac{R^{2s}U(R)^q}{V(R)}K_\infty*U_R^q.
\]
The first two inequalities in Step~1 bound both coefficients uniformly in $R$. For $0<a<b<\infty$, $\sup_{a\leqslant |x|\leqslant b}\left|\frac{L(R|x|)}{L(R)}-1\right|\to0$.
Thus \eqref{eq:riesz-asymptotics} and Lemma~\ref{lem:scaled-compactness} give
\[
 (U_R,V_R)\to(|x|^{-\ell},|x|^{-d})\quad\text{in }C^1_{\rm loc}(\mathbb R^n\setminus\{0\}).
\]
At $x=e_1$ this gives
$\frac{RU'(R)}{U(R)}\to-\ell$ and $\frac{RV'(R)}{V(R)}\to-d$.
As $pd-2s=(p+1)\alpha>\alpha$ and $d=\alpha+\beta$, we obtain \eqref{eq:riesz-dilation}.
\end{proof}

A Pohozaev identity now rules out $C^1_{\rm loc}$ convergence to a solution as in Lemma~\ref{lem:riesz-decay}.

\begin{lemma}\label{prop:exterior}
Let $q\geqslant p>0$ and
$\frac{1}{p+1}+\frac{1}{q+1}=\frac{n-2s}{n}$.
Let $\lambda_j\to\infty$ and, for each $j$, let $(u_j,v_j)$ be a
bounded positive solution of
\[
 u_j=K_{\lambda_j}*v_j^p,\quad
 v_j=K_{\lambda_j}*u_j^q
 \quad\text{in }\mathbb R^n.
\]
Then $(u_j,v_j)$ cannot converge in
$C^1_{\rm loc}(\mathbb R^n)$ to a bounded positive solution
$(U,V)$ of
\[
 U=K_\infty*V^p,\quad
 V=K_\infty*U^q
 \quad\text{in }\mathbb R^n
\]
whose components are radially nonincreasing about a common point.
\end{lemma}

\begin{proof}
Arguing by contradiction, assume that $(u_j,v_j)\to(U,V)$ in $C^1_{\rm loc}(\R^n)$,
with $U,V$ radial about $0$ after translation.
Write $K_j=K_{\lambda_j}$, $\Pi_j=\Pi_{\lambda_j}$.

\medskip
\noindent
\emph{Step 1.}
We construct a pair $(w_j,z_j)$ below $(u_j,v_j)$ which has
the same decay at infinity as $(U,V)$.

Fix $0<\rho<1$. By \eqref{eq:scaled-kernels} and the asymptotic behavior of $G$,
\[
 D_j(\rho) :=\sup_{r\geqslant\rho} \left|\frac{K_j(r)}{K_\infty(r)}-1\right|=\sup_{t\geqslant\lambda_j\rho} \left|\frac{t^dG(t)}{c'_{n,s}}-1\right| \to0
\]
as $j\to\infty$. Since $pd>\ell$ and $n+\tau>d$, it follows from
\eqref{eq:riesz-tail} and \eqref{eq:riesz-asymptotics} that
$V(x-h)^p\leqslant CU(x)$ and $U(x-h)^q\leqslant CV(x)$ for $|h|\leqslant1$.
Now $\int_{B_\rho}(K_j+K_\infty)\,dh\leqslant C\rho^{2s}$, whereas
$|K_j-K_\infty|\leqslant D_j(\rho)K_\infty$ in $B_\rho^c$.
Hence
\begin{equation}\label{eq:ext-relative}
 \left\|\frac{K_j*V^p}{U}-1\right\|_\infty
 +\left\|\frac{K_j*U^q}{V}-1\right\|_\infty
 \leqslant C\bigl(\rho^{2s}+D_j(\rho)\bigr).
\end{equation}
Letting first $j\to\infty$ and then $\rho\to0$, we see that
the left hand side tends to zero.

For $R\geqslant1$, let $\chi_R(x)=\chi\bigl(\frac{x}{R}\bigr)$, where
$\chi\in C_c^\infty(B_2)$, $0\leqslant\chi\leqslant1$ and $\chi\equiv1$ in $B_1$.
By \eqref{eq:riesz-tail},
\begin{equation}\label{eq:ext-tail}
 \varepsilon_R :=\left\| \frac{K_\infty*((1-\chi_R)U^q)}{V} \right\|_\infty \leqslant CR^{-\tau},\quad K_\infty*((1-\chi_R)V^p)\leqslant U.
\end{equation}

For fixed $R$, we keep the given right hand sides in $B_R$
and iterate the integral equations in the exterior region.
More precisely, let $T_j=(T_{j,1},T_{j,2})$ be given by
\[
 T_j(w,z)=
 \begin{pmatrix}
 K_j*\bigl(\chi_Rv_j^p+(1-\chi_R)z^p\bigr)\\
 K_j*\bigl(\chi_Ru_j^q+(1-\chi_R)w^q\bigr)
 \end{pmatrix}.
\]
Since $\frac{v_j^p}{V^p},\frac{u_j^q}{U^q}\to1$ uniformly on $B_{2R}$,
$|T_{j,1}(U,V)-K_j*V^p|\leqslant o_j(1)(K_j*V^p)$, and likewise for $T_{j,2}$.
Thus \eqref{eq:ext-relative} gives
\begin{equation}\label{eq:ext-error}
 \eta_j :=\left\|\frac{T_{j,1}(U,V)}{U}-1\right\|_\infty +\left\|\frac{T_{j,2}(U,V)}{V}-1\right\|_\infty\to0\quad\text{as }j\to\infty
\end{equation}
for each fixed $R$.

We claim that $(2U,(1+c)V)$ is a supersolution for some
$c\in(0,1)$, provided $R$ and then $j$ are sufficiently large.
In fact, by \eqref{eq:ext-tail} and
$K_j\leqslant CK_\infty$,
\[
 \begin{aligned}
 T_{j,1}(2U,(1+c)V)
 &\leqslant
 \bigl[1+\eta_j+C((1+c)^p-1)\bigr]U,\\
 T_{j,2}(2U,(1+c)V)
 &\leqslant
 \bigl[1+\eta_j+C(2^q-1)\varepsilon_R\bigr]V.
 \end{aligned}
\]
Choose $c$ sufficiently small such that $C((1+c)^p-1)\leqslant\frac12$.
Next choose $R_0$ sufficiently large that $C(2^q-1)\varepsilon_R\leqslant\frac c2$ for $R\geqslant R_0$.
For each such $R$, \eqref{eq:ext-error} gives $\eta_j\leqslant\frac c2$ for $j$ large, proving the claim.

Let $W_{j,0}=(0,0)$ and $W_{j,k+1}=(w_{j,k+1},z_{j,k+1})=T_j(W_{j,k})$.
Since $T_j$ is increasing and $T_j(u_j,v_j)=(u_j,v_j)$, by induction we have
\[
 (0,0)\leqslant W_{j,k}\leqslant W_{j,k+1}\leqslant
 \bigl(\min\{u_j,2U\},\min\{v_j,(1+c)V\}\bigr).
\]
Enlarging $R$ and then $j$ if necessary, we also have
\[
 \begin{aligned}
 z_{j,1}&=T_{j,2}(U,V)-K_j*((1-\chi_R)U^q)\geqslant(1-\eta_j-C\varepsilon_R)V \geqslant\frac12V,\\
 w_{j,2} &\geqslant2^{-p}T_{j,1}(U,V) \geqslant2^{-p-1}U.
 \end{aligned}
\]
Passing to the limit as $k\to\infty$ by the monotone convergence
theorem, we obtain a pair $(w_j,z_j)$ satisfying
\begin{equation}\label{eq:ext-bounds}
 (w_j,z_j)=T_j(w_j,z_j)\leqslant(u_j,v_j),\quad 2^{-p-1}U\leqslant w_j\leqslant2U,\quad \frac12V\leqslant z_j\leqslant(1+c)V.
\end{equation}

Set $X_j=\left\|\frac{w_j}{U}-1\right\|_\infty$ and $Y_j=\left\|\frac{z_j}{V}-1\right\|_\infty$.
By \eqref{eq:ext-bounds} and the mean value theorem,
\[
 |z_j^p-V^p|\leqslant CY_jV^p,\quad
 |w_j^q-U^q|\leqslant CX_jU^q.
\]
The first inequality holds also for $0<p<1$ since
$\frac{z_j}{V}\geqslant\frac{1}{2}$.
Subtracting $T_j(U,V)$ from $T_j(w_j,z_j)$ and using
\eqref{eq:ext-tail} and \eqref{eq:ext-error}, we get
\[
 X_j\leqslant\eta_j+CY_j,\quad
 Y_j\leqslant\eta_j+C\varepsilon_RX_j
\]
with $C$ independent of $R,j$. Increasing $R_0$ so that
$C^2\varepsilon_R\leqslant\frac12$ for $R\geqslant R_0$, we obtain
$X_j+Y_j\leqslant C'\eta_j\to0$. Thus $(w_j,z_j)\to(U,V)$ uniformly.
By \eqref{eq:ext-bounds} both components are locally bounded away from
zero uniformly in $j$. Lemma~\ref{lem:scaled-compactness} therefore gives
\begin{equation}\label{eq:ext-convergence}
 (w_j,z_j)\to(U,V)
 \quad\text{in }C^1_{\rm loc}(\mathbb R^n).
\end{equation}
Since $U\in C_0(\mathbb R^n)$ and
$\Pi_j(x)=\lambda_j^nP_1(\lambda_jx)$ is an approximate identity,
we also have
\begin{equation}\label{eq:ext-approx}
 e_j:=\delta\|w_j-\Pi_j*w_j\|_\infty\leqslant\delta\bigl( 2\|w_j-U\|_\infty+\|U-\Pi_j*U\|_\infty \bigr)\to0.
\end{equation}

\medskip
\noindent
\emph{Step 2.}
We derive a Pohozaev identity for $(w_j,z_j)$.
Set
\[
 a_j=\chi_R(u_j^q-w_j^q),\quad b_j=\chi_R(v_j^p-z_j^p),\quad f_j=w_j^q+a_j,\quad g_j=z_j^p+b_j.
\]
Then $a_j,b_j$ are nonnegative and supported in $B_{2R}$,
and $w_j=K_j*g_j,\quad z_j=K_j*f_j$.
By Lemma~\ref{lem:riesz-decay} and \eqref{eq:ext-bounds}, $w_j\in L^{q+1}(\mathbb R^n)$ and $z_j\in L^{p+1}(\mathbb R^n)$.
Hence the symmetry of $K_j$ and the Tonelli theorem give
\[
 E_j :=\int_{\mathbb R^n}f_jw_j\,dx=\int_{\mathbb R^n}g_jz_j\,dx=\iint_{\mathbb R^{2n}} f_j(x)K_j(x-y)g_j(y)\,dx\,dy<\infty.
\]

Let $X_T(x)=x\chi_T(x)$.
Arguing as in the proof of Lemma~\ref{lem:system-pohozaev},
we obtain
\[
 \begin{aligned}
 &\int_{\mathbb R^n} X_T\cdot(a_j\nabla w_j+b_j\nabla z_j)\,dx-\int_{\mathbb R^n}\operatorname{div}X_T \left(\frac{w_j^{q+1}}{q+1} +\frac{z_j^{p+1}}{p+1}\right)\,dx\\
 &\quad=\int_{\mathbb R^n} X_T\cdot(f_j\nabla w_j+g_j\nabla z_j)\,dx\\
 &\quad=\iint_{\mathbb R^{2n}}f_j(x)g_j(y) \bigl(X_T(x)-X_T(y)\bigr) \cdot\nabla K_j(x-y)\,dx\,dy.
 \end{aligned}
\]
To justify the last equality, observe that, for fixed $j$,
\[
 |\nabla K_j(h)|\leqslant C_j|h|^{1-n} \quad\text{for }0<|h|\leqslant1\quad\text{and}\quad |\nabla K_j(h)|\leqslant CK_j(h) \quad\text{for }|h|\geqslant1.
\]
Thus $f_j,g_j\in L^\infty_{\rm loc}$ and $E_j<\infty$ ensure absolute convergence,
so the Fubini theorem applies. By $\|\nabla X_T\|_\infty\leqslant C$ and \eqref{eq:scaled-kernels},
\[
 |X_T(x)-X_T(y)|\,|\nabla K_j(x-y)|
 \leqslant C|x-y|\,|\nabla K_j(x-y)|\leqslant CK_j(x-y).
\]
Let $T\to\infty$ by dominated convergence.
Adding $dE_j=\alpha\int_{\R^n}f_jw_j\,dx+\beta\int_{\R^n}g_jz_j\,dx$ to both sides
and recalling $\alpha=\frac{n}{q+1}$, $\beta=\frac{n}{p+1}$, we obtain
\begin{equation}\label{eq:ext-pohozaev}
 \int_{\mathbb R^n}
 \bigl(a_jZ_\alpha w_j+b_jZ_\beta z_j\bigr)\,dx
 =\delta\int_{\mathbb R^n}
 f_j(w_j-\Pi_j*w_j)\,dx.
\end{equation}
Here we have used
\[
 dK_j+rK_j'=\delta(K_j-\Pi_j*K_j)\quad\text{and}\quad (\Pi_j*K_j)*g_j=\Pi_j*w_j.
\]
Both terms on the right hand side of
\eqref{eq:ext-pohozaev} are integrable since
\eqref{eq:scaled-kernels} gives
$\Pi_j*K_j\leqslant CK_j$.

Since $\Pi_j$ is even, positive and of integral one, we have
\[
 \begin{aligned}
 &\int_{\mathbb R^n}w_j^q(w_j-\Pi_j*w_j)\,dx\\
 &\quad=\frac12\iint_{\mathbb R^{2n}}\Pi_j(x-y)
 \bigl(w_j(x)^q-w_j(y)^q\bigr)
 \bigl(w_j(x)-w_j(y)\bigr)\,dx\,dy>0.
 \end{aligned}
\]
The strict inequality follows from the monotonicity of $t^q$
and the fact that $w_j$ is positive and tends to zero at infinity.
Recalling $f_j=w_j^q+a_j$ and $a_j\geqslant0$, we deduce from
\eqref{eq:ext-approx} and \eqref{eq:ext-pohozaev} that
\begin{equation}\label{eq:ext-positive}
 \int_{\mathbb R^n}
 \bigl[a_j(Z_\alpha w_j+e_j)+b_jZ_\beta z_j\bigr]\,dx>0.
\end{equation}

\medskip
\noindent
\emph{Step 3.}
We show that the integral in \eqref{eq:ext-positive}
is nonpositive for $R$ and then $j$ sufficiently large.

Put $A=qU^{q-1}Z_\alpha U$, $B=pV^{p-1}Z_\beta V$ and $\omega_{n-1}=|\partial B_1|$.
Since $A=\operatorname{div}(xU^q)-\alpha U^q$ and
$B=\operatorname{div}(xV^p)-\beta V^p$, the divergence theorem gives
\[
 \begin{aligned}
 \frac{\int_{B_m} A\,dx}{\int_{B_m}U^q\,dx}&=\frac{\omega_{n-1}m^nU(m)^q} {\int_{B_m}U^q\,dx}-\alpha\to-\alpha,\\
 \frac{\int_{B_m} B\,dx}{\int_{B_m}V^p\,dx}&=\frac{\omega_{n-1}m^nV(m)^p} {\int_{B_m}V^p\,dx}-\beta\to(n-pd)_+-\beta=-\min\{\beta,p\alpha\}
 \end{aligned}
\]
as $m\to\infty$.
Indeed, $m^nU(m)^q\leqslant Cm^{-\tau}$ by \eqref{eq:riesz-tail}.
By \eqref{eq:riesz-asymptotics}, $m^nV(m)^p\to0$ for $pd>n$, whereas for $pd\leqslant n$,
\[
 \int_{B_m}V^p\,dx
 \sim\omega_{n-1}c_V^p\int_1^m r^{n-pd-1}\,dr.
\]
By these limits and \eqref{eq:riesz-dilation}, we can fix $m>1$ and $c_0>0$,
independent of $R,j$, such that for $|x|\geqslant m$,
\begin{equation}\label{eq:ext-inner}
 \int_{B_m}A\,dx<-2c_0,\quad \int_{B_m}B\,dx<-2c_0,\quad Z_\alpha U(x)<0,\quad Z_\beta V(x)<0.
\end{equation}

It remains to compare $a_j,b_j$ with the differences $h_j=u_j-w_j$ and $k_j=v_j-z_j$
in $B_m$.
By construction,
\[
 h_j=K_j*\bigl((1-\chi_R)(v_j^p-z_j^p)\bigr) \geqslant0,\quad k_j=K_j*\bigl((1-\chi_R)(u_j^q-w_j^q)\bigr) \geqslant0.
\]
Both right hand sides are potentials of nonnegative functions
vanishing in $B_R$.
For $R>2m$, $|x|\leqslant m$ and $|y|\geqslant R$,
it follows from \eqref{eq:scaled-kernels} that
\[
 \left|\log\frac{K_j(y-x)}{K_j(y)}\right|
 \leqslant\int_0^1\frac{C|x|}{|y-tx|}\,dt
 \leqslant\frac{2Cm}{R}.
\]
Consequently, for $|x|\leqslant m$,
\begin{equation}\label{eq:ext-flat}
 |h_j(x)-h_j(0)| \leqslant C\frac{m}{R}h_j(0),\quad |k_j(x)-k_j(0)| \leqslant C\frac{m}{R}k_j(0).
\end{equation}
Since $\chi_R=1$ in $B_m$, it follows from
\eqref{eq:ext-convergence} and \eqref{eq:ext-approx} that,
uniformly in $B_m$,
\[
 \begin{aligned}
 a_j(Z_\alpha w_j+e_j)&=qh_j(Z_\alpha w_j+e_j) \int_0^1(w_j+th_j)^{q-1}\,dt=h_j\bigl(A+o_j(1)\bigr),\\
 b_jZ_\beta z_j&=pk_jZ_\beta z_j \int_0^1(z_j+tk_j)^{p-1}\,dt=k_j\bigl(B+o_j(1)\bigr).
 \end{aligned}
\]
In particular, when $p<1$, the second expansion is justified by
$z_j+tk_j\geqslant \frac{V}{2}$ in $B_m$.
Integrating over $B_m$ and using \eqref{eq:ext-inner} and \eqref{eq:ext-flat}, we get
\[
 \int_{B_m} \bigl[a_j(Z_\alpha w_j+e_j)+b_jZ_\beta z_j\bigr]\,dx\leqslant \left(-2c_0+\frac{C_m}{R}+o_j(1)\right) \bigl(h_j(0)+k_j(0)\bigr),
\]
where $C_m$ is independent of $R,j$. Fix $R>\max\{R_0,2m\}$ with $\frac{C_m}{R}<c_0$.
For $j$ large the integral over $B_m$ is nonpositive. On $m\leqslant|x|\leqslant2R$,
\eqref{eq:ext-inner}, \eqref{eq:ext-convergence} and
\eqref{eq:ext-approx} give
$Z_\alpha w_j+e_j<0$ and $Z_\beta z_j<0$.
Since $a_j,b_j\geqslant0$ and $a_j=b_j=0$ outside $B_{2R}$,
we contradict \eqref{eq:ext-positive}.
\end{proof}

We next deduce radial symmetry from the vanishing of $\mathcal F_K$ in \eqref{eq:defect}.

\begin{lemma}\label{lem:zero-midpoint-defect}
Let $K=K_\lambda$, $0<\lambda\leqslant\infty$, and let $(U,V)$
be a bounded positive continuous solution of
\[
 U=K*V^p,\quad V=K*U^q
 \quad\text{in }\mathbb R^n.
\]
If $\mathcal F_K(U,V;B_R)=0$ for every $R>0$,
then $U$ and $V$ are radially nonincreasing about a common point.
\end{lemma}

\begin{proof}
We first verify that the intervals in \eqref{eq:defect} are bounded
on almost every line. For $r\geqslant1$, $K(2r)\geqslant c_\lambda r^{-d}$.
Arguing as in Lemma~\ref{lem:ball-estimates}, we obtain
\[
 \int_{B_r}U^q\,dx\leqslant Cr^\alpha,\quad
 \int_{B_r}V^p\,dx\leqslant Cr^\beta.
\]
Thus $\int_{B_r}U^{q+1}\,dx\leqslant\|U\|_\infty\int_{B_r}U^q\,dx\leqslant Cr^\alpha$.
To estimate $\int_{B_r}V^{p+1}\,dy$, notice that, for $|x|>2r$,
\[
 K*(V^p\mathbf1_{B_r})(x) \leqslant C|x|^{-d}\int_{B_r}V^p\,dy\leqslant Cr^\beta|x|^{-d},
\]
and $K*(V^p\mathbf1_{B_r})\leqslant U$ in $\R^n$.
By the Tonelli theorem and $\alpha+\beta=d$,
\[
 \int_{B_r}V^{p+1}\,dy=\int_{\mathbb R^n} U^q\bigl[K*(V^p\mathbf1_{B_r})\bigr]\,dx\leqslant\int_{B_{2r}}U^{q+1}\,dx +Cr^\beta\sum_{j=1}^\infty(2^jr)^{\alpha-d}\leqslant Cr^\alpha.
\]
Put $W=U^{q+1}+V^{p+1}$. For $A\geqslant1$, $|x|>2A$ and $\theta=\angle(x,e)$,
$|x-(x\cdot e)e|=|x|\sin\theta$ and
$\int_0^{\arcsin(\frac{A}{|x|})}\sin^{n-2}\theta\,d\theta\leqslant C(\frac{A}{|x|})^{n-1}$.
Hence for all $x\in\R^n$,
\[
 \av\mathbf1_{\{|x-(x\cdot e)e|<A\}}
 \leqslant C\left(\frac{A}{A+|x|}\right)^{n-1}.
\]
Since $\alpha\leqslant \frac{d}{2}<n-1$, summing over dyadic annuli gives
\[
 \begin{aligned}
 &\av\int_{e^\perp\cap B_A} \int_{\mathbb R}W(z+te)\,dt\,dz\leqslant C\int_{\mathbb R^n} \left(\frac{A}{A+|x|}\right)^{n-1}W(x)\,dx\\
 &\quad\leqslant CA^\alpha \left(1+\sum_{j=0}^\infty 2^{-j(n-1-\alpha)}\right)<\infty.
 \end{aligned}
\]
Taking $A\in\mathbb N$, we obtain, for a.e. $e\in\mathbb S^{n-1}$,
\[
 \int_{\mathbb R}W(z+te)\,dt<\infty\quad\text{for a.e. }z\in e^\perp.
\]
In particular, all positive superlevel intervals on these lines are bounded.
Since $\mathcal F_K(U,V;B_R)=0$ for every $R\in\mathbb N$,
\eqref{eq:defect} and \eqref{eq:midpoint-sign} give
\[
 (m_I-m_{I'})Q_K(I,I')=0,\quad\text{and hence}\quad m_I=m_{I'}
 \quad\text{for }\nu\times\nu'\text{-a.e. }(I,I').
\]
As in Lemma~\ref{lem:sublinear-symmetry}, for $w=U,V$ we have
\[
 w\circ S_e=w,\quad w(z+(c_e+t)e)\leqslant w(z+(c_e+r)e),\quad z\in e^\perp,\quad 0\leqslant r\leqslant t,
\]
where $S_ex=x+2(c_e-x\cdot e)e$. Let $E$ be the full measure set of directions for which these conclusions hold.

For normalized Haar measure $\mu$ on $O(n)$ and surface probability measure $\sigma$,
$\mu\{Q:Qe_i\notin E\}=\sigma(E^c)=0$ for $1\leqslant i\leqslant n$.
Thus some orthonormal basis $\{\xi_i\}_{i=1}^n$ lies in $E$.
For $c=\sum_{i=1}^n c_{\xi_i}\xi_i$ we have
\[
 J_c x:=S_{\xi_1}\cdots S_{\xi_n}x=2c-x,\quad
 (J_cS_e)^2x=x+\tau_e e,\quad \tau_e=4(c\cdot e-c_e).
\]
Thus $W(x+\tau_e e)=W(x)$ for $e\in E$. If $\tau_e\ne0$, the positivity of $W$ gives
\[
 \int_{\mathbb R}W(z+te)\,dt
 =\sum_{k\in\mathbb Z}\int_0^{|\tau_e|}W(z+te)\,dt=\infty,
\]
contrary to the integrability of $W$ on almost every such line.
Hence $c_e=c\cdot e$ for $e\in E$. By density and continuity,
\[
 w\bigl(x-2((x-c)\cdot e)e\bigr)=w(x),\quad w(c+te)\leqslant w(c+re)
\]
for $e\in\mathbb S^{n-1}$ and $0\leqslant r\leqslant t$. This proves the lemma.
\end{proof}

By Lemma~\ref{lem:sublinear-symmetry}, it suffices to find $R_j\to\infty$
with $\mathcal M(B_{R_j})=o(R_j)$. We follow the covering argument in \cite[Section~5]{GHPY}.

\begin{proof}[Proof of Theorem~\ref{thm:critical-nonexistence}]
Suppose to the contrary that $(u,v)$ is a positive classical
solution of \eqref{eq:system}.
For any ball $B$, set
\[
 \mathcal D_B=\frac12\iint_{B\times B}P_1(x-y) \bigl(u^q(x)-u^q(y)\bigr) \bigl(u(x)-u(y)\bigr)\,dx\,dy,\quad \mathcal G(B)=\mathcal F(B)+\mathcal D_B.
\]
Since $P_1>0$, for pairwise disjoint balls $B_i\subset B$ we have
\[
 0\leqslant\sum_i\mathcal G(B_i)\leqslant\mathcal G(B),\quad
 \mathcal D_B=0\ \text{if and only if}\ u\text{ is constant in }B.
\]

\medskip
\noindent
\emph{Step 1.}
We claim that
\begin{equation}\label{eq:small-F}
 \mathcal G(B_R)
 \leqslant C\bigl(1+\mathcal M(B_{2R})\bigr)^{1-\frac{1}{n}},
 \quad R\geqslant1.
\end{equation}
In the proof of \eqref{eq:mix-pressure}, retain
$(m_I-m_{I'})Q_{K_R}(I,I')$ whenever $\overline I,\overline{I'}\subset B_1$.
For these pairs $c_I=c_{I'}=1$. Hence, by \eqref{eq:scale-F},
\[
 \mathcal F(B_R)+\frac{E_u}{q+1}+\frac{E_v}{p+1} \leqslant \frac1n\iint\eta(x)\,d\mu+\mathcal T+2\av(L_f+L_g).
\]
Since $\eta=1$ in $B_1$, $\Pi_R(x)=R^nP_1(Rx)$ and $\alpha(q+1)=\beta(p+1)=n$,
a change of variables yields $\mathcal D_\eta\geqslant\mathcal D_{B_R}$ and
$E\leqslant\mathcal M(B_{2R})$. Moreover, $d=\alpha+\beta$, whence
\[
 dE_u-\frac{nE_u}{q+1}-\frac{nE_v}{p+1}=\beta(E_u-E_v)\leqslant\beta\mathcal T.
\]
It follows from \eqref{eq:positive-local} and
\eqref{eq:pressure-small-error} that, for $0<\tau<1$,
\[
 n\mathcal F(B_R)+(2-2s)\mathcal D_{B_R} \leqslant C\bigl[ \mathcal T+\mathcal P+\av(L_f+L_g)\bigr]\leqslant C\bigl(\tau\mathcal M(B_{2R}) +\tau^{1-n}\bigr).
\]
Choosing $\tau=\frac12\bigl(1+\mathcal M(B_{2R})\bigr)^{-\frac1n}$ gives
\eqref{eq:small-F}.

\medskip
\noindent
\emph{Step 2.}
Let $m=u^{\frac1\alpha}+v^{\frac1\beta}$. Lemma~\ref{prop:critical-bounded}
gives $M:=\|m\|_\infty<\infty$.
We claim that, for some $H,\varepsilon_0>0$,
\begin{equation}\label{eq:local-midpoint-defect}
 rm(x)>H
 \quad\text{implies}\quad
 \mathcal G(B_r(x))\geqslant\varepsilon_0
\end{equation}
for all $x\in\mathbb R^n$ and $r>0$.

Otherwise, for each $j\geqslant1$ there exist $x_j\in\R^n$ and $r_j>0$
such that $r_jm(x_j)>2j$ and $\mathcal G(B_{r_j}(x_j))<\frac1j$.
Put $d_j(x)=r_j-|x-x_j|$ and take $y_j\in B_{r_j}(x_j)$ such that
\[
 d_j(y_j)m(y_j)=\max_{\overline B_{r_j}(x_j)}d_jm\geqslant r_jm(x_j)>2j.
\]
Set $\lambda_j=\frac{1}{m(y_j)}$. Since $d_j(y_j)>2j\lambda_j$, as in Lemma~\ref{prop:critical-bounded},
\[
 B_{j\lambda_j}(y_j)\subset B_{r_j}(x_j),\quad
 \sup_{B_{j\lambda_j}(y_j)}m\leqslant2m(y_j).
\]
Consider the rescaled functions
\[
 U_j(x)=\lambda_j^\alpha u(y_j+\lambda_jx),\quad
 V_j(x)=\lambda_j^\beta v(y_j+\lambda_jx).
\]
We have $U_j=K_{\lambda_j}*V_j^p$, $V_j=K_{\lambda_j}*U_j^q$
and
\[
 U_j(0)^{\frac{1}{\alpha}}+V_j(0)^{\frac{1}{\beta}}=1,\quad U_j^{\frac{1}{\alpha}}+V_j^{\frac{1}{\beta}}\leqslant2 \quad\text{in }B_j.
\]
Up to a subsequence, $\lambda_j\to\lambda_*\in[\frac1M,\infty]$ since $\lambda_j\geqslant\frac1M$.
By \eqref{eq:scaled-kernels} and the dominated convergence theorem,
$K_{\lambda_j}\to K_{\lambda_*}$ in $L^1_{\rm loc}(\R^n)$.
Since $K_{\lambda_*}(x)\asymp|x|^{-d}$ at infinity, $\int_{\R^n}K_{\lambda_*}\,dx=\infty$.
Lemma~\ref{lem:scaled-compactness} then yields, up to a further subsequence,
$(U_j,V_j)\to(U,V)$ in $C^1_{\rm loc}(\R^n)$, with
$0<U=K_{\lambda_*}*V^p\leqslant C$ and $0<V=K_{\lambda_*}*U^q\leqslant C$.

Assume first that $\lambda_*<\infty$. For $A>0$ and $j>A$, a change of variables gives
{\small
\[
 \medmuskip=2.5mu \thickmuskip=3mu
 \frac12\iint_{B_A\times B_A} \Pi_{\lambda_j}(x-y) \bigl(U_j^q(x)-U_j^q(y)\bigr) \bigl(U_j(x)-U_j(y)\bigr)\,dx\,dy=\mathcal D_{B_{\lambda_jA}(y_j)}\leqslant\mathcal G(B_{r_j}(x_j))<\frac1j.
\]
}
Fix $0<a<\lambda_*<b$. For $j$ large, $a<\lambda_j<b$ and
$\inf_{0<|h|\leqslant2A}\Pi_{\lambda_j}(h)\geqslant a^nP_1(2Ab)>0$.
Letting $j\to\infty$, we get
\[
 \iint_{B_A\times B_A}\bigl(U^q(x)-U^q(y)\bigr)\bigl(U(x)-U(y)\bigr)\,dx\,dy=0.
\]
Since $A>0$ is arbitrary, $U\equiv U(0)$ in $\R^n$.
This gives $V(0)=U(0)^q\int_{\R^n}K_{\lambda_*}\,dx=\infty$, a contradiction.

It remains to consider $\lambda_*=\infty$.
For every fixed $A>0$, \eqref{eq:scale-F} gives
\[
 \mathcal F_{K_{\lambda_j}}(U_j,V_j;B_A)=\mathcal F(B_{\lambda_jA}(y_j))\leqslant\mathcal G(B_{r_j}(x_j))<\frac1j,\quad j>A.
\]
For $e\in\mathbb S^{n-1}$ and $z,z'\in e^\perp$, $z\ne z'$, we have
\[
 f_j(t)=U_j^q(z+te),\quad g_j(t)=V_j^p(z'+te),\quad
 (f_j,g_j)\to(f,g)\quad\text{in }C^1_{\rm loc}(\mathbb R).
\]
By the Sard theorem, for a.e. $(a,b)\in(0,\infty)^2$,
\[
 f(t)=a\ \text{implies}\ f'(t)\ne0,\quad g(t)=b\ \text{implies}\ g'(t)\ne0.
\]
For any component $I=(l,r)$ of $\{f>a\}$ with $z+\overline I e\subset B_A$, we have
\[
 f(l)=f(r)=a,\quad f'(l)>0>f'(r),\quad \min_{[l+\varepsilon,r-\varepsilon]} f>a
\]
for $0<\varepsilon<\frac{r-l}{2}$. Fix $\varepsilon$ sufficiently small.
Since $f_j\to f$ in $C^1([l-\varepsilon,r+\varepsilon])$, for $j$ large we have
\[
 \min_{[l-\varepsilon,l+\varepsilon]}f_j'>0>\max_{[r-\varepsilon,r+\varepsilon]}f_j',
 \quad \min_{[l+\varepsilon,r-\varepsilon]}f_j>a.
\]
Thus $\{f_j>a\}$ has a component $I_j=(l_j,r_j)$ with
\[
 f_j(l_j)=f_j(r_j)=a,\quad (l_j,r_j)\to(l,r),\quad z+\overline I_j e\subset B_A.
\]
Likewise, if $I'=(l',r')$ is a component of $\{g>b\}$ with
$z'+\overline{I'}e\subset B_A$, there is a component $I'_j=(l'_j,r'_j)$ of
$\{g_j>b\}$ with $(l'_j,r'_j)\to(l',r')$.
Since $|z-z'+(t-t')e|\geqslant|z-z'|>0$, \eqref{eq:scaled-kernels} gives
\[
 (m_{I_j}-m_{I_j'})Q_{K_{\lambda_j}}(I_j,I_j')
 \to (m_I-m_{I'})Q_{K_\infty}(I,I').
\]
Let $\mathcal A$ be a finite family of such pairs. For $j$ large the corresponding
pairs $(I_j,I'_j)$ are distinct. By nonnegativity,
\[
 \sum_{(I,I')\in\mathcal A}(m_I-m_{I'})Q_{K_\infty}(I,I')
 \leqslant\liminf_{j\to\infty}\sum_{J,J'}(m_J-m_{J'})Q_{K_{\lambda_j}}(J,J'),
\]
where $J,J'$ range over all admissible components of $\{f_j>a\}$ and $\{g_j>b\}$.
Taking the supremum over $\mathcal A$ and using the Fatou lemma with respect to $(e,z,z',a,b)$, we deduce
\[
 0 \leqslant\mathcal F_{K_\infty}(U,V;B_A)\leqslant\liminf_{j\to\infty} \mathcal F_{K_{\lambda_j}}(U_j,V_j;B_A)=0.
\]
By Lemma~\ref{lem:zero-midpoint-defect}, $U,V$ are radially nonincreasing about a common point.
Each $(U_j,V_j)$ is bounded by Lemma~\ref{prop:critical-bounded}.
This contradicts Lemma~\ref{prop:exterior} and proves \eqref{eq:local-midpoint-defect}.

\medskip
\noindent
\emph{Step 3.}
For $\frac{H}{R}\leqslant t\leqslant M$, let $\Omega_t=\{x\in B_R:m(x)>t\}$.
Take a maximal family of pairwise disjoint balls $B_i=B_{\frac{H}{t}}(x_i)$,
$x_i\in\Omega_t$, $1\leqslant i\leqslant k$. By maximality,
\[
 \Omega_t\subset\bigcup_{i=1}^k2B_i,\quad B_i\subset B_{2R},\quad \frac{H}{t}m(x_i)>H.
\]
By \eqref{eq:local-midpoint-defect}, $k\varepsilon_0\leqslant\sum_{i=1}^k\mathcal G(B_i)\leqslant\mathcal G(B_{2R})$.
Consequently,
\[
 |\Omega_t| \leqslant Ckt^{-n}\leqslant Ct^{-n}\sum_i\mathcal G(B_i)\leqslant Ct^{-n}\mathcal G(B_{2R}).
\]
Since $\alpha(q+1)=\beta(p+1)=n$, we have $u^{q+1}+v^{p+1} \leqslant\bigl(u^{\frac{1}{\alpha}}+v^{\frac{1}{\beta}}\bigr)^n=m^n$.
Using the layer cake representation and
$|B_R|\bigl(\frac{H}{R}\bigr)^n\leqslant C$, we obtain, for all sufficiently
large $R$,
\[
 \begin{aligned}
 &\mathcal M(B_R) \leqslant\int_{B_R}m^n\,dx=n\int_0^Mt^{n-1}|\Omega_t|\,dt\leqslant C+n\int_{\frac{H}{R}}^M t^{n-1}|\Omega_t|\,dt\\
 &\quad\leqslant C+C\mathcal G(B_{2R}) \int_{\frac{H}{R}}^M\frac{dt}{t}\leqslant C+C\log R\,\mathcal G(B_{2R})\leqslant C\log R \bigl(1+\mathcal M(B_{4R})\bigr)^{1-\frac{1}{n}},
 \end{aligned}
\]
where the last inequality follows from \eqref{eq:small-F}.

Let $D(R)=1+\mathcal M(B_R)$. By Lemma~\ref{prop:critical-bounded},
$D(R)\leqslant CR^n$ for $R\geqslant1$. We can choose $R_j\to\infty$ with
$D(4R_j)\leqslant4^{n+1}D(R_j)$. Otherwise, iterating at $R_0,4R_0,\ldots$ for $R_0$ large gives
$4^{(n+1)k}D(R_0)<D(4^kR_0)\leqslant CR_0^n4^{nk}$ for all $k\geqslant1$,
a contradiction. Applying the estimate for $\mathcal M(B_R)$ with $R=R_j$ yields
$D(R_j)\leqslant C\log R_j\,D(R_j)^{1-\frac1n}$. Hence
$\frac{\mathcal M(B_{R_j})}{R_j}\leqslant C\frac{(\log R_j)^n}{R_j}\to0$.
By Lemma~\ref{lem:sublinear-symmetry}, $u$ and $v$ are radially
nonincreasing about a common point, contrary to Lemma~\ref{prop:radial-coupled}.
\end{proof}

\section{Existence of positive classical solutions}\label{sec:existence-integrability}
The proof of Theorem~\ref{thm:system-existence} depends on whether $G\in L^m(\R^n)$,
where $m=\frac{(p+1)(q+1)}{p+q+2}$. By Lemma~\ref{lem:heat-representations},
\[
 G\in L^m(\R^n)\quad\text{if and only if}\quad
 \frac{n-2}{n}<\frac1{p+1}+\frac1{q+1}<\frac{n-2s}{n}.
\]
In this range we use \eqref{eq:maximum}. If $m\geqslant \frac{n}{n-2}$, then
$G\notin L^m(B_1)$ and we use the Leray--Schauder degree on expanding balls.

\phantomsection
\newcounter{existencecase}
\begin{proof}[Proof of Theorem~\ref{thm:system-existence}]
Since $\frac{1}{p+1}+\frac{1}{q+1}<\frac{n-2s}{n}<1$, we have $pq>1$. We distinguish two cases.

\medskip\noindent
\refstepcounter{existencecase}\label{prop:strip-all}%
\emph{Case \theexistencecase. $\frac{n-2}{n}<\frac{1}{p+1}+\frac{1}{q+1}<\frac{n-2s}{n}$.}
Rescaling the Euler--Lagrange equations for \eqref{eq:maximum},
we obtain a solution of \eqref{eq:integral-system} satisfying
\begin{equation}\label{eq:solution-integrability}
 \int_{\R^n}u^{q+1}\,dx<\infty,\quad \int_{\R^n}v^{p+1}\,dx<\infty .
\end{equation}
Let $(f,g)$ be the nonnegative, radially nonincreasing maximizing pair
in Lemma~\ref{prop:attainment}.
Varying $f$ in \eqref{eq:maximum} along $\varphi\in L^a(\R^n)$, we obtain
\[
 0=\left.\frac{d}{dt}\frac{\B(f+t\varphi,g)}{\|f+t\varphi\|_a}\right|_{t=0}
 =\B(\varphi,g)-M\int_{\R^n}f^{a-1}\varphi\,dx.
\]
Varying $g$ in the same way, we obtain
\begin{equation}\label{eq:el-identities}
 G*g=Mf^{\frac{1}{q}},\quad G*f=Mg^{\frac{1}{p}}.
\end{equation}
Set $u=M^{-\frac{p+1}{pq-1}} f^{\frac{1}{q}}$ and $v=M^{-\frac{q+1}{pq-1}} g^{\frac{1}{p}}$.
Then \eqref{eq:el-identities} gives
\begin{equation}\label{eq:integral-system}
 u=G*v^p,\quad v=G*u^q .
\end{equation}
By the normalization $\|f\|_a=\|g\|_b=1$,
$\|u\|_{q+1}^{q+1}=\|v\|_{p+1}^{p+1}=M^{-\frac{(p+1)(q+1)}{pq-1}}<\infty$.
Thus \eqref{eq:solution-integrability} holds and
Proposition~\ref{prop:boundedness} yields $u,v\in L^\infty\cap\mathcal L_s$.

Let $h_j\in C_c^\infty(\R^n)$, $h_j\to v^p$ in $L^b$. By the Young inequality,
$\|G*h_j-u\|_{q+1}\leqslant\|G\|_m\|h_j-v^p\|_b\to0$.
For any $\phi\in C_c^\infty(\R^n)$, $\mathcal L\phi=O((1+|x|)^{-n-2s})$.
Since $\mathcal LG=\delta_0$, we have
\[
 \int_{\R^n}u\mathcal L\phi\,dx
 =\lim_j\int_{\R^n}(G*h_j)\mathcal L\phi\,dx
 =\lim_j\int_{\R^n}h_j\phi\,dx=\int_{\R^n}v^p\phi\,dx .
\]
Similarly $\mathcal Lv=u^q$ in distributions.
By \cite[Lemma~2.6]{SWWX}, $u,v\in C^{1,\theta}(\R^n)$ for $0<\theta<1$.
Choose $r>0$ such that $\int_{B_r}v^p\,dx>0$ and $\int_{B_r}u^q\,dx>0$.
By \eqref{eq:integral-system}, for any $R>0$,
\[
 \inf_{B_R}u\geqslant G(R+r)\int_{B_r}v^p\,dx>0,\quad
 \inf_{B_R}v\geqslant G(R+r)\int_{B_r}u^q\,dx>0.
\]
In particular, $u^q,v^p\in C^{0,1}_{\rm loc}(\R^n)$ even if $\min\{p,q\}<1$.

Let $w=u$ or $v$ and choose $\theta\in(0,1)$ with $1+\theta>2s$.
Write $\delta_z^2w(x)=w(x+z)+w(x-z)-2w(x)$.
For $0<h=|x-y|<1$, the mean value theorem and $w\in C^{1,\theta}(\R^n)$ give
$|\delta_z^2w(x)-\delta_z^2w(y)|\leqslant C\min\{|z|^{1+\theta},h|z|^\theta,h\}$.
Integrating over $|z|<h$, $h\leqslant|z|<1$ and $|z|\geqslant1$, we obtain, for $0<\eta<\min\{1,1+\theta-2s\}$,
\[
 |(-\Delta)^sw(x)-(-\Delta)^sw(y)|
 \leqslant C\left(\int_0^h r^{\theta-2s}\,dr
 +h\int_h^1r^{\theta-1-2s}\,dr+h\right)\leqslant C_\eta h^\eta.
\]
The interior Schauder estimates give $u,v\in C^{2,\eta}_{\rm loc}(\R^n)$.
Thus \eqref{eq:system} holds pointwise.
By radial monotonicity and \eqref{eq:solution-integrability},
$u(r)^{q+1}+v(r)^{p+1}\leqslant C|B_r|^{-1}\to0$ as $r\to\infty$.

\Needspace*{5\baselineskip}
\medskip\noindent
\refstepcounter{existencecase}\label{prop:local-all}%
\emph{Case \theexistencecase. $0<\frac{1}{p+1}+\frac{1}{q+1}\leqslant\frac{n-2}{n}$.}
Here $G\notin L^m(B_1)$. In view of the Pohozaev identity
\eqref{eq:ball-cross-pohozaev}, we consider
\[
 \begin{cases}
  \mathcal L u_R=v_R^p+\lambda_R u_R &\text{in } B_R,\\
  \mathcal L v_R=u_R^q+\lambda_R v_R &\text{in } B_R,\\
  u_R=v_R=0 &\text{in } \R^n\setminus B_R,
 \end{cases}
 \quad \max\{u_R(0),v_R(0)\}=1,
\]
with $\lambda_R>0$ to be determined.

Let $D=B_R$, $R\in\mathbb N$, $T=T_R$ and $\lambda_1=\lambda_1(R)$ as in
Section~\ref{sec:dirichlet-inverse}. Set
\[
 \mathcal K=\{g\in C(\bar D):g(x)\geqslant g(y)\geqslant0\text{ whenever }|x|\leqslant |y|\}.
\]
For $g\in\mathcal K$ and $w\in H^1_0(D)$, let $w^*$ denote the Schwarz
rearrangement of $|w|$. By the P\'olya--Szeg\H{o} and Hardy--Littlewood inequalities,
\[
 J_g(w):=\tfrac12\mathcal E(w,w)-\int_Dgw\,dx,\quad
 J_g(w^*)\leqslant J_g(|w|)\leqslant J_g(w).
\]
Since $Tg$ uniquely minimizes $J_g$, we obtain $(Tg)^*=Tg$ and hence
$T(\mathcal K)\subset\mathcal K$.

Suppose $(u,v)\ne(0,0)$ lies in the product cone and
$u=tT(v^p)$, $v=tT(u^q)$ for $0<t\leqslant1$. Then $u,v>0$ in $D$.
Put
\[
 A_1=\int_D\nabla u\cdot\nabla v\,dx,\quad
 A_s=\frac{c_{n,s}}{2}\iint_{\R^n\times\R^n}
 \frac{(u(x)-u(y))(v(x)-v(y))}{|x-y|^{n+2s}}\,dx\,dy .
\]
Since $u,v$ are radially nonincreasing and $u=v=0$ in $D^c$,
\[
 A_1=\int_Du'(|x|)v'(|x|)\,dx\geqslant0,\quad
 A_s\geqslant c_{n,s}\int_D\int_{D^c}\frac{u(x)v(x)}{|x-y|^{n+2s}}\,dy\,dx>0.
\]
Testing the two equations against $v$ and $u$, respectively, gives $t\int_Dv^{p+1}\,dx=t\int_Du^{q+1}\,dx=A_1+A_s$.
Let $\nu$ denote the outward unit normal to $\partial D$. We claim that
\begin{equation}\label{eq:ball-cross-pohozaev}
 \left(\frac{n}{p+1}+\frac{n}{q+1}\right)(A_1+A_s)=(n-2)A_1+(n-2s)A_s
   +R\int_{\partial D}\partial_\nu u\,\partial_\nu v\,dS .
\end{equation}
Let $g_j,h_j\in C^\infty(\bar D)$ be such that
$(g_j,h_j)\to(tv^p,tu^q)$ in $C(\bar D)^2$.
Then $(u_j,v_j):=(Tg_j,Th_j)\to(u,v)$ in $C^1(\bar D)^2$.
By \cite[Theorem~1.5]{SVWZ}, $u_j\pm v_j\in C^2(D)$.
Since $u_j=v_j=0$ on $\partial D$, their zero extensions are Lipschitz.
Put
\[
 M_j^\pm=1+\|g_j\pm h_j\|_{C^{0,1}(\bar D)},\quad
 w_j^\pm=\frac{u_j\pm v_j}{M_j^\pm},\quad
 \mathcal Lw_j^\pm=\frac{g_j\pm h_j}{M_j^\pm}\quad\text{in }D.
\]
Apply \cite[Theorems~2.2 and~2.4]{BiswasPohozaev} to $w_j^\pm$.
After multiplication by $(M_j^\pm)^2$, half the difference of the two identities gives
\[
 \int_D \big[g_j(x\cdot\nabla v_j)+h_j(x\cdot\nabla u_j)\big]\,dx
 =(2-n)A_{1,j}+(2s-n)A_{s,j}
   -R\int_{\partial D}\partial_\nu u_j\,\partial_\nu v_j\,dS .
\]
where $A_{1,j},A_{s,j}$ denote $A_1,A_s$ with $(u,v)$ replaced by $(u_j,v_j)$.
The zero extensions converge in $H^1(\R^n)$ and hence in $H^s(\R^n)$.
Passing to the limit as $j\to\infty$ and observing that
\[
 t\int_D x\cdot\nabla\left(\frac{v^{p+1}}{p+1}+\frac{u^{q+1}}{q+1}\right)\,dx
 =-\left(\frac n{p+1}+\frac n{q+1}\right)(A_1+A_s),
\]
we get \eqref{eq:ball-cross-pohozaev}. As $\partial_\nu u,\partial_\nu v\leqslant0$ on $\partial D$,
\[
 0\geqslant\left(\frac n{p+1}+\frac n{q+1}-(n-2)\right)(A_1+A_s)
 \geqslant(2-2s)A_s>0,
\]
a contradiction.

For $w\in X:=\{w\in X_R:w\text{ is radial}\}$, let
$Pw(r)=\max_{r\leqslant a\leqslant R}w(a)_+$.
Then $P^2=P$, $P(X)=X\cap\mathcal K$ and $\|Pw-Pz\|_\infty\leqslant\|w-z\|_\infty$.
For $\lambda\in[0,\lambda_1]$ define
\[
 F_\lambda(u,v)=\big(T((Pv)^p+\lambda Pu),\ T((Pu)^q+\lambda Pv)\big)
 \quad\text{on }X\times X .
\]
Let $\mathcal U=\{(u,v)\in X^2:\max\{\|u\|_\infty,\|v\|_\infty\}<1\}$.
By the properties of $T$, $F_\lambda$ is compact and $F_\lambda(X^2)\subset(X\cap\mathcal K)^2$.
We have proved that $\operatorname{Fix}(tF_0)=\{(0,0)\}$ for $0\leqslant t\leqslant1$.
By the homotopy invariance of the Leray--Schauder degree,
\[
 \deg_{\mathrm{LS}}(\mathrm{Id}-F_0,\mathcal U,0)=\deg_{\mathrm{LS}}(\mathrm{Id},\mathcal U,0)=1 .
\]
Suppose that $(u,v)=F_{\lambda_1}(u,v)+\tau(T\mathbf1_D,T\mathbf1_D)$ with $0\leqslant\tau\leqslant1$.
Testing the first equation against $\phi_R>0$, we obtain
\[
 0=\mathcal E(u,\phi_R)-\lambda_1\int_Du\phi_R\,dx
 =\int_D(v^p+\tau)\phi_R\,dx.
\]
Hence $\tau=0$, $v\equiv0$ and $u\equiv0$. Consequently,
\[
 \deg_{\mathrm{LS}}(\mathrm{Id}-F_{\lambda_1},\mathcal U,0)
 =\deg_{\mathrm{LS}}(\mathrm{Id}-F_{\lambda_1}-(T\mathbf1_D,T\mathbf1_D),\mathcal U,0)=0 .
\]
Since the two degrees differ, there exist $\lambda_R\in(0,\lambda_1)$ and
$(u_R,v_R)\in\partial\mathcal U$ such that $F_{\lambda_R}(u_R,v_R)=(u_R,v_R)$.
Thus $0\leqslant u_R,v_R\leqslant1$ and $\max\{u_R(0),v_R(0)\}=1$.
For $0\ne\eta\in C_c^\infty(B_1)$, set $\eta_R(x)=\eta\bigl(\frac{x}{R}\bigr)$. Then
\[
 0<\lambda_R<\lambda_1\leqslant\frac{\mathcal E(\eta_R,\eta_R)}{\|\eta_R\|_2^2}
 \leqslant C(R^{-2}+R^{-2s})\to0.
\]
By \cite[Theorem~1.4]{SVWZ} and the Arzel\`a--Ascoli theorem, up to a subsequence,
\[
 (u_R,v_R)\to(u,v)\ \text{in }C_{\rm loc}(\R^n)^2,\quad
 0\leqslant u,v\leqslant1,\quad \max\{u(0),v(0)\}=1.
\]
The radial monotonicity of $u_R,v_R$ passes to the limit.
For any $\phi\in C_c^\infty(\R^n)$, $\supp\phi\subset B_R$ for $R$ large and
$\mathcal L\phi\in L^1(\R^n)$. By the dominated convergence theorem,
\[
 \int_{\R^n}u\mathcal L\phi\,dx
 =\lim_{R\to\infty}\int_{B_R}(v_R^p+\lambda_Ru_R)\phi\,dx
 =\int_{\R^n}v^p\phi\,dx.
\]
In the same way, $\mathcal Lv=u^q$ in the sense of distributions.
By \cite[Lemma~2.6]{SWWX}, $u,v\in C^{1,\theta}(\R^n)$ for $0<\theta<1$.
Since $u^q,v^p\in C_{\rm loc}^{\gamma}(\R^n)$ for $0<\gamma<\min\{1,p,q\}$,
arguing as in Case~\ref{prop:strip-all} we get $u,v\in C^2(\R^n)$.
By \eqref{eq:system}, if either component vanishes identically, so does the other,
contrary to $\max\{u(0),v(0)\}=1$.
If $u(x_0)=0$, then
\[
 0\leqslant v(x_0)^p=\mathcal Lu(x_0)
 \leqslant-c_{n,s}\int_{\R^n}\frac{u(y)}{|x_0-y|^{n+2s}}\,dy<0.
\]
Thus $u>0$ and similarly $v>0$.
\end{proof}

\Needspace*{8\baselineskip}
\section{Finite energy threshold of positive classical solutions}\label{sec:existence-criteria}
By Lemma~\ref{lem:system-representation}, the symmetry of $G$ and
the Tonelli theorem, every positive classical solution $(u,v)$ of \eqref{eq:system} satisfies
\begin{equation}\label{eq:common-mass}
 I:=\int_{\R^n}u^{q+1}\,dx
 =\iint_{\R^n\times\R^n}u^q(x)G(x-y)v^p(y)\,dx\,dy
 =\int_{\R^n}v^{p+1}\,dx.
\end{equation}
We first characterize the pairs $(p,q)$ for which \eqref{eq:system} admits a solution with $I<\infty$
(Theorem~\ref{thm:system-integrability}). For such solutions,
we then prove that
\[
 (u,v)\in\mathcal D\times\mathcal D
 \quad\text{if and only if}\quad
 \min\{p,q\}>\frac{n+2s}{2(n-2s)}
\]
as required in Theorem~\ref{thm:system-energy}.

\phantomsection
\begin{proof}[Proof of Theorem~\ref{thm:system-integrability}]
Let $(u,v)$ be a positive classical solution of \eqref{eq:system}
with $I<\infty$ as in \eqref{eq:common-mass}.
By Theorem~\ref{thm:strict-nonexistence}, $\frac{1}{p+1}+\frac{1}{q+1}\leqslant\frac{n-2s}{n}<1$, so $pq>1$.
In Lemma~\ref{lem:system-pohozaev} take $R=1$ and $X_T(x)=x\chi\bigl(\frac{x}{T}\bigr)$,
where $\chi\in C_c^\infty(\R^n)$ equals one near zero.
For $x\ne y$, we have
\[
 \operatorname{div}X_T(x)\to n,\quad \Phi_{X_T}(x,y)\to1,\quad
 |\operatorname{div}X_T(x)|+|\Phi_{X_T}(x,y)|\leqslant C.
\]
Since $J\leqslant CG$, \eqref{eq:common-mass} and the dominated convergence
theorem allow us to let $T\to\infty$ in \eqref{eq:mixed-vir}.
By \eqref{eq:resolvent-dilation},
\[
 \left(\frac{n}{p+1}+\frac{n}{q+1}\right) I=\iint u(x)^qJ(|x-y|)v(y)^p\,dx\,dy
 =(n-2s)I-(2-2s)(I-J_1),
\]
where $J_1=\int_{\R^n}u^q(P_1*u)\,dx$ and $P_1$ is as in Lemma~\ref{lem:kernel-dilation}.
Since $P_1>0$ by \cite[Lemma~C.1(i)]{FLS} and $\int P_1=1$, we have $0<J_1\leqslant\|u\|_{q+1}^q\|P_1*u\|_{q+1}\leqslant\|u\|_{q+1}^{q+1}=I$.
Since $P_1$ is even and $u$ is nonconstant,
\[
 I-J_1=\frac12\iint_{\R^n\times\R^n}
 P_1(x-y)(u(x)^q-u(y)^q)(u(x)-u(y))\,dx\,dy>0.
\]
Hence
\[
 0<n-2s-\frac{n}{p+1}-\frac{n}{q+1}=(2-2s)\left(1-\frac{J_1}{I}\right)<2-2s,
\]
which is equivalent to $\frac{n-2}{n}<\frac{1}{p+1}+\frac{1}{q+1}<\frac{n-2s}{n}$.

Conversely, let $\frac{n-2}{n}<\frac{1}{p+1}+\frac{1}{q+1}<\frac{n-2s}{n}$.
In Case~\ref{prop:strip-all} of the proof of Theorem~\ref{thm:system-existence}
we obtained a solution satisfying \eqref{eq:solution-integrability}, i.e., $I<\infty$.
\end{proof}

\Needspace*{8\baselineskip}
\phantomsection
For $p\ne q$, an integrable solution need not have finite energy.
To prove sufficiency, we first establish that
\[
 I<\infty\ \text{and}\ \min\{p,q\}>\frac{n+2s}{2(n-2s)}
 \quad\text{imply}\quad v^p,u^q\in L^{\frac{2n}{n+2s}}(\R^n).
\]

\begin{proof}[Proof of Theorem~\ref{thm:system-energy}]
Let $(u,v)$ be a positive classical solution of \eqref{eq:system},
$d=n-2s$ and $2_s^*=\frac{2n}{d}$.
Assume first that $u,v\in\mathcal D$. Take $\phi_j\in C_c^\infty(\R^n)$ such that
$\phi_j\to v$ in $\mathcal D$ and a.e. in $\R^n$.
Approximating $(\phi_j)_+$ in $H^1_0(B_R)$, with $\supp\phi_j\subset B_R$,
we may test the first equation with $(\phi_j)_+$.
Since $\|(\phi_j)_+\|_{\mathcal D}\leqslant\|\phi_j\|_{\mathcal D}$, the Fatou lemma gives
\[
 \int_{\R^n}v^{p+1}\,dx
 \leqslant\liminf_j\mathcal E(u,(\phi_j)_+)
 \leqslant\|u\|_{\mathcal D}\|v\|_{\mathcal D}.
\]
Thus $I<\infty$ by \eqref{eq:common-mass}. For $r=|x|\geqslant4$, Lemma~\ref{lem:system-representation} gives
\[
 v(x)\geqslant\int_{B_1}G(x-y)u(y)^q\,dy\geqslant cr^{-d},\quad
 u(x)\geqslant\int_{2r<|y|<3r}G(x-y)v(y)^p\,dy\geqslant cr^{2s-pd}.
\]
Since $\mathcal D\hookrightarrow L^{2_s^*}$,
\[
 \int_4^\infty r^{n-1-(pd-2s)2_s^*}\,dr
 \leqslant C\int_{|x|\geqslant4}u^{2_s^*}\,dx<\infty.
\]
Together with the analogous estimate for $v$, this gives
\[
 pd-2s>\frac d2,\quad qd-2s>\frac d2,
 \quad\text{and hence}\quad \min\{p,q\}>\frac{n+2s}{2(n-2s)}.
\]

Conversely, suppose $I<\infty$ and $\min\{p,q\}>\frac{n+2s}{2(n-2s)}$.
By Theorem~\ref{thm:system-integrability}, $\frac{n-2}{n}<\frac1{p+1}+\frac1{q+1}<\frac{n-2s}{n}$.
Lemma~\ref{lem:system-representation}, Proposition~\ref{prop:boundedness} and
\cite[Lemma~2.6]{SWWX} give boundedness and uniform continuity. For $w=u,v$ and
$r=q+1,p+1$, respectively, let $\omega_w$ denote the modulus of continuity. For $\rho>0$,
\[
 w(x)\leqslant\omega_w(\rho)+|B_\rho|^{-\frac{1}{r}}\|w\|_{L^r(B_\rho(x))},
 \quad \limsup_{|x|\to\infty}w(x)\leqslant\omega_w(\rho)\to0\quad(\rho\to0^+).
\]
For $j\geqslant0$, define the exponents recursively by
\[
 A_0=\frac{n}{q+1},\quad B_0=\frac{n}{p+1},\quad
 A_{j+1}=\min\{d,pB_j-2s\},\quad B_{j+1}=\min\{d,qA_j-2s\}.
\]
Induction on $j$ gives
\[
 u\in L^{\frac{n}{A}},\quad 0<A<A_j,\quad v\in L^{\frac{n}{B}},\quad 0<B<B_j.
\]
For $j=0$ this follows by interpolation. Given $0<A<A_{j+1}$, choose $B$ such that
\[
 A+2s<pB<\min\{n,A+2,pB_j\},\quad n-2<\frac nh:=n+A-pB<d.
\]
Then $G\in L^h$, $v^p\in L^{\frac{n}{pB}}$ and $1+\frac{A}{n}=\frac{1}{h}+\frac{pB}{n}$. By the Young inequality, $\|u\|_{\frac{n}{A}}\leqslant\|G\|_h\|v\|_{\frac{n}{B}}^p<\infty$.
The same argument applies to $v$.

Notice that $A_0,B_0<d$ and
\[
 pB_0-2s-A_0=qA_0-2s-B_0=n-2s-\frac{n}{p+1}-\frac{n}{q+1}>0.
\]
It follows by induction that $A_j\leqslant A_{j+1}\leqslant d$ and $B_j\leqslant B_{j+1}\leqslant d$.
If $\max\{A_j,B_j\}<d$ for every $j$, the recurrence and $pq>1$ give
\[
 A_{2j+1}-A_{2j}=(pq)^j \left(n-2s-\frac{n}{p+1}-\frac{n}{q+1}\right)\to\infty,
\]
contrary to $A_j\leqslant d$.
Up to interchanging $u$ and $v$, we have $A_j=A_{j+1}=d$ for some $j$.
Setting $t_s=\frac{2n}{n+2s}$, we obtain
\[
 pB_j\geqslant d+2s=n>\frac{n}{t_s},\quad
 qA_j=qd>\frac{n+2s}{2}=\frac{n}{t_s}.
\]
Taking $A=\frac{n}{qt_s}$ and $B=\frac{n}{pt_s}$ gives $v^p,u^q\in L^{t_s}(\R^n)$.

For $\varepsilon>0$, set $z_\varepsilon=(u-\varepsilon)_+$.
As $u(x)\to0$ at infinity, $\supp z_\varepsilon\subset B_R$ for some $R>0$.
Take $\psi_k\in C_c^\infty(B_R)$ with $\psi_k\to z_\varepsilon$ in $H^1_0(B_R)$.
For $x\in B_R$, $|y|\geqslant2R$, we have $|x-y|\geqslant\frac{|y|}{2}$.
Thus $u\in\mathcal L_s$ gives
\[
 \sup_{x\in B_R}\int_{B_{2R}^c}\frac{|u(y)|}{|x-y|^{n+2s}}\,dy
 \leqslant C_R\int_{\R^n}\frac{|u(y)|}{1+|y|^{n+2s}}\,dy<\infty.
\]
Together with $H^1(B_{2R})\hookrightarrow H^s(B_{2R})$, this yields
$|\mathcal E(u,\psi_k-z_\varepsilon)|\leqslant C_{R,u}\|\psi_k-z_\varepsilon\|_{H^1(B_R)}\to0$.
Recall that for all $a,b\in\R$,
\[
 (a-b)((a-\varepsilon)_+-(b-\varepsilon)_+)
 \geqslant |(a-\varepsilon)_+-(b-\varepsilon)_+|^2.
\]
Thus, by the H\"older inequality and the Sobolev embedding,
\[
 \|z_\varepsilon\|_{\mathcal D}^2
 \leqslant\mathcal E(u,z_\varepsilon)
 =\int_{\R^n}v^p z_\varepsilon\,dx
 \leqslant C\|v^p\|_{t_s}\|z_\varepsilon\|_{\mathcal D}.
\]
For some $\varepsilon_j\to0^+$, we have $z_{\varepsilon_j}\rightharpoonup w$ in $\mathcal D$. Since $|z_{\varepsilon_j}-u|\leqslant\varepsilon_j\to0$, we have $u=w\in\mathcal D$.
Likewise $v\in\mathcal D$. We have proved
\begin{equation}\label{eq:energy-equivalence}
 (u,v)\in\mathcal D\times\mathcal D
 \text{ if and only if }
 \int_{\R^n}u^{q+1}\,dx<\infty
 \text{ and }\min\{p,q\}>\frac{n+2s}{2(n-2s)} .
\end{equation}
Combining \eqref{eq:energy-equivalence} with Theorem~\ref{thm:system-integrability},
we obtain the range
\[
 \frac{n-2}{n}<\frac1{p+1}+\frac1{q+1}<\frac{n-2s}{n},\quad
 \min\{p,q\}>\frac{n+2s}{2(n-2s)}.
\]
\end{proof}

\Needspace*{5\baselineskip}
Finally, we show that system \eqref{eq:system} reduces to
the scalar equation \eqref{eq:scalar} when $p=q$.

\begin{proof}[Proof of Theorem~\ref{thm:map}]
Let $(u,v)$ be a positive classical solution of \eqref{eq:system}
with $p=q$. Let $\eta\in C_c^\infty(\R^n)$, $0\leqslant\eta\leqslant1$, $\eta\equiv1$ in $B_1$.
For $R>0$ put $\eta_R(x)=\eta\bigl(\frac{x}{R}\bigr)$ and $u_R=G*(\eta_Rv^p)$.
By Lemmas~\ref{lem:heat-representations} and~\ref{lem:system-representation},
\[
 0\leqslant u_R\leqslant u,\quad
 \lim_{R\to\infty}u_R(x)=u(x),\quad
 \lim_{|x|\to\infty}u_R(x)=0.
\]
As $\eta_Rv^p\in C_c^2(\R^n)$ and $\mathcal LG=\delta_0$, we have
$u_R\in C^2(\R^n)$ and $\mathcal Lu_R=\eta_Rv^p$.
We claim that $u_R\leqslant v$ in $\R^n$. Otherwise, since
$\limsup_{|x|\to\infty}(u_R-v)(x)\leqslant0$, there exists $x_R\in\R^n$ such that
\[
 (u_R-v)(x_R)=\max_{\R^n}(u_R-v)>0,\quad
 u(x_R)\geqslant u_R(x_R)>v(x_R).
\]
At $x_R$, both $-\Delta(u_R-v)$ and $(-\Delta)^s(u_R-v)$ are nonnegative. Hence
\[
 0\leqslant\mathcal L(u_R-v)(x_R)
 =\eta_R(x_R)v(x_R)^p-u(x_R)^p\leqslant v(x_R)^p-u(x_R)^p<0,
\]
a contradiction. Letting $R\to\infty$ gives $u\leqslant v$.
Interchanging $u$ and $v$ yields $v\leqslant u$.
Thus $u=v$ and $\mathcal Lu=u^p$, i.e., $u$ solves \eqref{eq:scalar}.

Conversely, let $u$ be a positive classical solution
of \eqref{eq:scalar} and set $v=u$. Since $p=q$, we have $\mathcal Lu=v^p$ and $\mathcal Lv=u^q$.
Thus $(u,v)$ is a positive classical solution
of \eqref{eq:system}.
\end{proof}

\section*{Statement on the use of AI}
The authors developed the mathematical ideas underlying this work. In preparing the manuscript,
ChatGPT was used to assist with mathematical calculations, verification of the
arguments, and language polishing. The authors take full responsibility for the entire paper,
including all mathematical arguments and results.

\raggedbottom
\hypersetup{urlcolor=red}

\end{document}